\documentclass[11pt]{amsart}
\usepackage{amsfonts}
\usepackage{amssymb}
\usepackage{graphicx}
\usepackage{amsmath}
\usepackage{latexsym}
\usepackage{amscd}
\usepackage{mathrsfs}
\usepackage{enumerate}
\usepackage{braket}
\usepackage[margin=1.4in]{geometry}
\usepackage{bm}
\usepackage{color}
\usepackage{marginnote}
\usepackage{verbatim}
\usepackage{tikz}
\usepackage{imakeidx}
\makeindex[title=Index of Notation]

\usepackage{hyperref}

\allowdisplaybreaks 

\usepackage[backend=biber,maxnames=99,style=alphabetic]{biblatex} 
\newtheorem{theorem}{Theorem}[section]
\newtheorem{corollary}[theorem]{Corollary}
\newtheorem{lemma}[theorem]{Lemma}
\newtheorem{proposition}[theorem]{Proposition}
\theoremstyle{definition}
\newtheorem{definition}[theorem]{Definition}
\newtheorem{example}[theorem]{Example}

\newtheorem{assumption}[theorem]{Assumption}

\newcommand{\R}{\mathbb{R}}
\newcommand{\N}{\mathbb{N}}

\newcommand{\C}{\mathbb{C}}

\begin{document}

\begin{abstract}
This is the first of two papers devoted to proving that
area-minimizing disks spanning smooth regular Jordan curves
in $\mathbb R^3$ have no boundary branch points.
In this paper, we treat the case in which the parameter domain has straight boundary
in a local normal-form coordinate for $X$.
The general case will be treated in the second paper.
\end{abstract}
\title[Boundary regularity of area-minimizing disks I]
{Boundary regularity of area-minimizing disks in $\mathbb{R}^3$.\\
I. The straight-boundary case}
\author{Yifan Guo}
\address{Courant Institute, New York University, 251 Mercer St, New York, NY, USA, 10012}
\email{yg3991@nyu.edu}
\maketitle
\tableofcontents

\section{Introduction}
Given a regular Jordan curve $\Gamma\subset\R^3$, the classical
Plateau problem asks for a disk of least area spanning $\Gamma$.
The independent work of Douglas~\cite{douglas_1931_plateau} and
Rad\'o~\cite{rado_1930_plateau} established the existence of such
a disk, represented by a weakly conformal harmonic map
$X:D\to\R^3$, where $D$ is the unit disk.
The boundary regularity results
\cite{hildebrandt_1966_boundary,hildebrandt_1969_boundary,
heinz_tomi_1969_boundary,nitsche_1969_boundary,
kinderlehrer_1969_boundary_regularity,
warschawski_1970_boundary,lesley_1971_boundary}
show that $X\in C^{k,\alpha}(\overline D)$ whenever $\Gamma$
is a regular $C^{k,\alpha}$ Jordan curve, with $k\ge1$ and
$0<\alpha<1$. This regularity does not, however, exclude branch
points, namely points $p\in\overline D$ at which $dX(p)=0$
and $X$ fails to be an immersion.

Osserman~\cite{osserman_1970_regularity} excluded interior true branch
points for area-minimizing disks in $\R^3$ by a cut-and-paste method. Later
Gulliver~\cite{gulliver_1973_regularity},
Alt~\cite{Alt1972,Alt1973}, and Gulliver, Osserman, and
Royden~\cite{gulliver_osserman_royden_1973} ruled out interior false branch points. In particular, a
Douglas--Rad\'o area-minimizing disk in $\R^3$ has no interior branch
points. 

The corresponding question for boundary branch points is more delicate. For real-analytic boundary curves in $\R^3$, Gulliver and
Lesley~\cite{GulliverLesley1973} proved that area-minimizing disks have no boundary
branch points by adapting the method of Osserman~\cite{osserman_1970_regularity}. Gulliver~\cite{Gulliver1977} also excluded false boundary branch
points for area-minimizing disks spanning smooth Jordan curves.
The exclusion of true boundary branch points for least-area disks
spanning regular $C^\infty$ Jordan curves in $\mathbb R^3$ has long
remained an open problem in classical minimal surface theory;
see \cite[p.~318, footnote~3]{nitsche_1969_boundary},
\cite[\S~6.23, Question~6]{gulliver_osserman_royden_1973},
 \cite[p.~296]{white1997} and
\cite[Open Question~1]{Chodosh2025MinimalSurfaces}.

A difficulty in extending the analytic arguments to the smooth setting
is illustrated by Gulliver's example~\cite{gulliver_s_example}: a minimal
disk spanning a regular $C^\infty$ Jordan curve in $\R^3$ and possessing
a true boundary branch point. The surface cannot be continued as a minimal surface
across the branch point. Its self-intersection arcs
accumulate there, but no self-intersection arc emanates from it.
The separation of its sheets involves nontrivial terms that vanish
to infinite order there.
The construction does not establish that the disk is area-minimizing; indeed, Theorem~\ref{thm:straight-boundary-main} below shows that it is not area-minimizing.
There has nevertheless been partial progress toward excluding boundary
branch points for smooth boundary curves, including exclusion results
under additional or alternative hypotheses, index estimates, and the analysis of
possible blow-up limits
\cite{Gulliver1977,BohmeTromba1981,MeeksYau1982Topology,
MeeksYau1982Uniqueness,MicallefWhite1995,Sauvigny1996,
Wienholtz1998,EkholmWhiteWienholtz2002,BergnerJakob2011,
Tromba2011,GulliverLesley1973,white1997,HildebrandtTromba2009,
white_1996_half_enneper,perez_stable_straight_line}.

Recently, Gao~\cite{gao_2026_boundary_branch_points}
proved the absence of boundary branch points for
Douglas--Rad\'o area-minimizing disks spanning regular
$C^{1,\alpha}$ Jordan curves in $\mathbb R^3$,
where $0<\alpha<1$.
The present two-paper series develops a substantially different
approach in the $C^\infty$ setting. 

We begin by specifying the class of area-minimizing disks
and stating the main theorem of the series.

\begin{definition}
Let $D=\{z\in\mathbb C:|z|<1\}$, and let
$\Gamma\subset\mathbb R^3$ be a regular $C^\infty$ Jordan
curve. Denote by $\mathcal C(\Gamma)$ the class of maps
$Y\in W^{1,2}(D;\mathbb R^3)\cap C^0(\overline D;\mathbb R^3)$
whose boundary restrictions map $\partial D$ monotonically
onto $\Gamma$. Here monotonicity means that the inverse
image of every connected subset of $\Gamma$ is connected.
For $Y\in\mathcal C(\Gamma)$, define its area by
\[
A(Y)=\int_D |Y_u\times Y_v|\,du\,dv.
\]

An \emph{area-minimizing disk spanning $\Gamma$} is a map
$X\in\mathcal C(\Gamma)\cap C^\infty(\overline D;\mathbb R^3)$
that is conformal and harmonic in $D$, namely,
\[
|X_u|^2=|X_v|^2,\qquad X_u\cdot X_v=0,\qquad
\Delta X=0 \quad\text{in }D,
\]
and satisfies
\[
A(X)=\inf_{Y\in\mathcal C(\Gamma)}A(Y).
\]
\end{definition}

The main result to be established in this two-paper series
is the following.

\begin{theorem}\label{thm:boundary-main}
Let $\Gamma\subset\mathbb R^3$ be a regular $C^\infty$
Jordan curve. Every area-minimizing
disk $X$ spanning $\Gamma$ satisfies
\[
dX(p)\ne0
\qquad\text{for every }p\in\partial D.
\]
\end{theorem}

The proof of the main theorem of the series will be completed
in the second paper. In the present paper, we focus on the
case in which the boundary of the domain of the parametrization
is straight in the local normal-form coordinate. This case
contains the main techniques of our approach; the treatment
of the general case requires technical modifications to account for
the curved boundary. We make the straight-boundary
hypothesis precise below.

For $r>0$, write
\[
D_r^+=\{z\in\mathbb C:|z|<r,\ \operatorname{Im}z>0\},
\qquad D^+=D_1^+.
\]

\begin{definition}[Straight boundary in normal-form coordinates]\label{def.normal.form.coordinates}
Let $p\in\partial D$ be a boundary branch point of $X$.
We say that $X$ has a straight boundary in normal-form
coordinates at $p$ if  there exist $\rho>0$, a neighborhood $U_p$ of $p$ in $\mathbb C$
and a smooth coordinate $w$ on $\overline D\cap U_p$,
holomorphic in $D\cap U_p$ satisfying
\[
w(p)=0,\quad w'(p)\ne0, \quad
w(D\cap U_p)\cap D_\rho=D_\rho^+,
\quad
w(\partial D\cap U_p)\cap D_\rho=(-\rho,\rho)
\] such that after a rigid motion of
$\mathbb R^3$,
\[
X(w)=\bigl(w^m+\overline{h(w)},\operatorname{Re}F(w)\bigr)
\in\mathbb C\times\mathbb R,
\]
where $m\ge3$ is odd, $F$ and $h$ are holomorphic in
$D_\rho^+$ and smooth up to the diameter $(-\rho,\rho)$
\[
F(0)=h(0)=0,\qquad F'(w)=O(|w|^m),\qquad
4mw^{m-1}h'(w)=-F'(w)^2.
\]We do not assume that $F$ and $h$ admit holomorphic
extensions to a neighborhood of zero.
\end{definition}

Gulliver's example~\cite{gulliver_s_example} satisfies
our straight-boundary hypothesis.
\begin{example}[Gulliver's example]
After a change of coordinate and an orthogonal
transformation of $\mathbb R^3$, Gulliver's
example~\cite{gulliver_s_example} can be written locally as
\[
X(w)=\bigl(w^3+\overline{h(w)},\operatorname{Re}F(w)\bigr),
\qquad w\in\overline{D_\rho^+},
\]
where, setting $\eta=e^{-9\pi i/14}$,
\[
F(w)=\exp(\eta w^{-3/7}),
\qquad
h(w)=-\frac{3\eta^2}{196}\int_0^w
\zeta^{-34/7}\exp(2\eta\zeta^{-3/7})\,d\zeta.
\]
The fractional powers use the logarithm with
$0<\arg w<\pi$. Thus
\[
-\frac{15\pi}{14}
<\arg(\eta w^{-3/7})
<-\frac{9\pi}{14}.
\]
The functions extend smoothly to the diameter,
with $F(0)=h(0)=0$.
This map has straight boundary in normal-form coordinates
with a boundary branch point at $0$.
\end{example}
The main theorem of the present paper is the following
straight-boundary case of Theorem~\ref{thm:boundary-main}.

\begin{theorem}\label{thm:straight-boundary-main}
Let $\Gamma\subset\mathbb R^3$ be a regular $C^\infty$
Jordan curve, and let $X$ be an area-minimizing disk
spanning $\Gamma$. Suppose that $X$ has a straight boundary
in normal-form coordinates at every point
$p\in\partial D$ where $dX(p)=0$.
Then $X$ has no boundary branch points.
\end{theorem}

\subsection{Sketch of proof}
Suppose $p\in\partial D$ is a boundary branch point where $X$ is in normal-form coordinates in Definition \ref{def.normal.form.coordinates}.
There are two cases. If the formal Taylor series of $h$ and $F$ contain
a nonzero term of degree not divisible by $m$, then
one can find an arc of self-intersection starting from
the branch point. The cut-and-paste technique of
Osserman~\cite{osserman_1970_regularity} and
Gulliver--Lesley~\cite{GulliverLesley1973} rules out
this case.

Thus the formal Taylor series of $h$ and $F$ must contain
only powers of $w^m$. In this case, our main goal is
to show that area minimality implies that $h$ and $F$
factor through $w^m$:
\[
h(w)=\widetilde h(w^m),
\qquad
F(w)=\widetilde F(w^m),
\]
for holomorphic functions $\widetilde h$ and
$\widetilde F$ defined on a full neighborhood of zero.
The exclusion of boundary ramification by
Gulliver, Osserman, and Royden~\cite{gulliver_osserman_royden_1973}
then completes the proof.

To prove the factorization, we construct a family
of harmonic maps $Z_v:D^+\to\mathbb R^3$, parametrized by
$v\in\mathcal C\subset\mathbb C^k$, where $m=2k+1$, whose boundary values are reparametrizations of those of $X$:
\[
\Delta_z Z_v=0\quad\text{in }D^+,
\qquad
Z_v=X\circ\rho_v\quad\text{on }\partial D^+.
\]
Here $\rho_v:\partial D^+\to\partial D^+$ is a
homeomorphism obtained by choosing a continuous $m$-th root
of a suitable degree-$m$ Blaschke product
$\Phi_v:D\to D$ along $\partial D^+$. Area minimality implies that the energy excess
\[
\mathcal D(v)=E(Z_v)-A(X)
\]
is nonnegative. We compute its first and second derivatives
to obtain
\[
\nabla_{v_j}\mathcal D=2\pi B_j\cdot B_j,
\qquad
\Delta\mathcal D
=16\pi\sum_{j=1}^k\kappa_j|B_j|^2,
\]
where $\kappa_j>0$ and for $j=1,\dots,k$
\[
B_j(v)=
\frac{(Z_v)_z(c_j(v))}
{\sqrt{\Phi_v''(c_j(v))}},
\]
with $c_j(v)$ the critical points of $\Phi_v$ in $D^+$. Let $I_F$ and $I_h$ denote weighted $L^2$ integrals
of $B_{3j}$ and $(B_{1j},B_{2j})$, respectively.
Using this $\mathcal D\ge0$ from area minimality, the variation formulas,
and the Taylor series condition, we obtain
\[
I_F\le3I_h.
\]To prove a reverse inequality with a small constant,
we express $B_j$ in terms of jumps across suitable
branch cuts.
After cutting $D^+$ along curves $\mathcal T_v$
joining the zeros and critical points of $\Phi_v$,
we can choose a holomorphic $m$-th root $\chi_v$
of $\Phi_v$ on $D^+\setminus\mathcal T_v$.
We first write $B_j$ as contour integrals on $\partial D^+$
involving the boundary values of $F$ and $h$.
Cauchy's theorem then expresses $B_j$ as integral transforms
of the derivatives of the jumps $j_F$ and $j_h$ across
$\mathcal T_v$. In particular,
\[
(B_{3j}(t\omega))_{j=1}^k
=\mathcal L_\omega f(t),
\qquad
f_\ell(s)=\omega_\ell j_{F,\ell}'(s\omega_\ell).
\]
Here $j_F$ and $j_h$ are the jumps of $F\circ\chi_v$
and $h\circ\chi_v$ across $\mathcal T_v$, parametrized
by $\xi=\Phi_v(z)$.
The integral transform $\mathcal L_\omega$ has the Abel
transform $\mathcal A$ as its principal part.
We establish estimates in a suitable weighted norm:
\[
C^{-1}\|\mathcal A f\|
\le \|\mathcal L_\omega f\|
\le C\|\mathcal A f\|.
\]
Conformality relates the jump derivatives by
$j_{h,\ell}'=\mu_\ell j_{F,\ell}'$.
Using this identity and a weighted multiplier estimate
for $\mathcal A$, we obtain
\[
I_h\le C\delta_r^2I_F,
\qquad \delta_r\to0\quad\text{as }r\to0.
\]
Combined with $I_F\le3I_h$, this forces
$I_F=I_h=0$ for sufficiently small $r$, so every $B_j$
vanishes on the smaller parameter space $\mathcal C$.
The comparison with $\mathcal A$ also implies that
$\mathcal L_\omega$ is injective.
Thus the jump derivatives vanish as well.
As the jumps tend to zero at their initial endpoint,
we conclude that $j_F=j_h=0$.
These identities give the desired factorization
of $F$ and $h$ through $w^m$.

\paragraph{\textbf{Organization}}
The paper is organized as follows.
Section~\ref{sec:preliminaries} establishes the normal form
and reduces the main theorem to the factorization of
$F$ and $h$ through $w\mapsto w^m$.
Section~\ref{sec:comparison-surfaces} constructs the comparison
surfaces $Z_v$, and Section~\ref{sec:energy-variations} derives
the variation formulas for the energy excess $\mathcal D(v)$.
Section~\ref{sec:weighted-estimates} introduces the weighted
integrals $I_F$ and $I_h$ and establishes infinite-order decay
of $\mathcal D$ and $B_j$ at $v=0$.
The first estimate, $I_F\le3I_h$, is proved in
Section~\ref{sec:first-estimate}.
Sections~\ref{sec:cut-construction}--\ref{sec:second-estimate}
construct the branch cuts $\mathcal T_v$, express $B_j$
in terms of the jumps $j_F$ and $j_h$, and estimate the
cut operator $\mathcal L_\omega$ to prove
$I_h\le C\delta_r^2I_F$.
Section~\ref{sec:factorization} completes the factorization
argument. Appendix~\ref{appendix.abel.transform} collects
the required properties of the Abel transform $\mathcal A$.

\paragraph{\textbf{Acknowledgments}}
The author is grateful to his doctoral advisor, Richard Schoen,
for introducing him to this problem and for many enlightening discussions
during his doctoral studies. The author also thanks Chao Li for valuable discussions,
insights, and helpful correspondence.
\paragraph{\textbf{Disclosure of AI assistance}}
The author used OpenAI's GPT-6.1 Sol model through ChatGPT and Codex, together with the Codex
extension described in~\cite{liu2026seekmath}.
These tools are referred to collectively below as ``the AI.'' The author began by using
the AI to help produce numerical plots of Gulliver's
example~\cite{gulliver_s_example} and investigate its stability.
A simple Jacobi field argument was later found to establish
its stability. With the help of the AI, the author then
developed a preliminary cut-and-harmonic-filling argument
showing that the example is not area-minimizing.

The author next sought to extend this argument beyond
Gulliver's example, first treating the case in which $F$
has exponential decay. The author directed the AI to
explore examples for which the preliminary argument might
fail, and posed broader questions about ways of cutting the domain
and constructing surfaces with the same boundary values
and strictly smaller area, without relying on an explicit
formula for $X$. After posing these questions,
the author allowed the AI to work independently on developing
the argument. This led to the family of parametrized
comparison surfaces and the associated computations used
in this paper. Once the argument had been developed, the
author rewrote the proof in the form presented here.

\section{Preliminaries and reduction to the local factorization problem}\label{sec:preliminaries}
We first construct a local holomorphic coordinate near
a boundary branch point in which the parametrization $X$
takes a normal form. In general, the boundary of the
parameter domain is curved in this coordinate.
\begin{lemma}[Normal form at a boundary branch point]
\label{lem.boundary.normal.form}
Let $\Gamma\subset\mathbb R^3$ be a regular $C^\infty$ Jordan
curve, and let
$X\in\mathcal C(\Gamma)\cap C^\infty(\overline D;\mathbb R^3)$
be conformal and harmonic in $D$ so that
$X|_{\partial D}:\partial D\to\Gamma$ is a homeomorphism.
Let $p\in\partial D$ be a boundary branch point of $X$.
Then there exist a neighborhood $U_p$ of $p$ in $\mathbb C$
and a smooth coordinate $w$ on $\overline D\cap U_p$,
holomorphic in $D\cap U_p$, such that
\[
w(p)=0,\qquad w'(p)\ne0.
\]
Set $\Omega=w(D\cap U_p)$. After a translation and an
orthogonal transformation of $\mathbb R^3$, and writing
$X$ in the $w$-coordinate, we have
\[
X(w)=
\bigl(w^m+\overline{h(w)},\operatorname{Re}F(w)\bigr)
\in\mathbb C\times\mathbb R,
\qquad w\in\Omega,
\]
where $m\ge3$ is odd and $F,h$ are holomorphic in $\Omega$
and smooth up to its boundary near zero. Moreover,
\begin{equation}\label{eqn.h.F.identity}
    F(0)=h(0)=0,\qquad
F'(w)=O(|w|^m),\qquad
h'(w)=-\frac{F'(w)^2}{4mw^{m-1}}.
\end{equation}
Near zero, the boundary of $\Omega$ has the form
\[
\operatorname{Im}w=g(\operatorname{Re}w),
\]
where $g$ is smooth, $g(0)=g'(0)=0$, and $\Omega$
lies above this graph.
\end{lemma}
\begin{proof}
Choose a local holomorphic coordinate $z$ with $z(p)=0$
that maps $\partial D$ to the real axis and the interior
of $D$ to the upper half-plane. We construct $w=w(z)$
on a sufficiently small half-disk; its composition with
$z$ gives the coordinate on $D\cap U_p$ asserted in the lemma. After translating
$\mathbb R^3$, assume that $X(p)=0$.
By \cite[Satz~3, p.~385]{heinz_tomi_1969_boundary}
and \cite[Theorem~2, p.~318]{nitsche_1969_boundary}
(see also \cite[Section~2.10, pp.~192--193]{DierkesHildebrandtTromba2010}),
and using the smoothness of $X$ up to the boundary,
after an orthogonal transformation of $\mathbb R^3$ we have
\begin{equation}\label{eqn.expansion.X_z}
    X_z(z)=\frac{ma}{2}(1,-i,0)z^{m-1}+O(|z|^m),
\end{equation}
where $m\ge3$ is odd and $a>0$.

Since $X_1+iX_2$ and $X_3$ are harmonic, on a sufficiently
small half-disk we can write
\[
X(z)=\bigl(G(z)+\overline{H(z)},
\operatorname{Re}F(z)\bigr),
\]
where $G,H,F$ are holomorphic in the half-disk, smooth
up to its boundary, and chosen to vanish at zero.
The expansion \eqref{eqn.expansion.X_z} gives
\[
G(z)=az^m+O(|z|^{m+1}),
\qquad
F'(z)=O(|z|^m).
\]
Conformality of $X$ is equivalent to
\[
4G'(z)H'(z)+F'(z)^2=0.
\]

The function $G(z)/z^m$ extends smoothly to zero,
with value $a>0$, and is holomorphic in the interior.
After shrinking the half-disk, we define
\[
w(z)=z\left(\frac{G(z)}{z^m}\right)^{1/m}.
\]
Then $G(z)=w(z)^m$, $w(0)=0$ and $w'(0)=a^{1/m}>0$. Consequently, after shrinking $U_p$, $w\circ z$ is a smooth
local coordinate on $\overline D\cap U_p$, holomorphic
in $D\cap U_p$.

Let $z=z(w)$ denote the inverse of $w=w(z)$.
Writing $h(w)=H(z(w))$ and retaining the notation $X$
and $F$ for their expressions in the $w$-coordinate,
we obtain
\[
X(w)=\bigl(w^m+\overline{h(w)},
\operatorname{Re}F(w)\bigr).
\]
Both $F$ and $h$ vanish at zero, and
$F'(w)=O(|w|^m)$. The conformality identity becomes
\[
4mw^{m-1}h'(w)+F'(w)^2=0.
\]

Finally, since $w'(0)>0$, the curve
$\{w(x):|x|<\varepsilon\}$ is smooth and tangent to
the real axis at zero. It can therefore be written locally as
\[
\operatorname{Im}w=g(\operatorname{Re}w),
\qquad g(0)=g'(0)=0,
\]
where $g$ is smooth. The domain
$\Omega=(w\circ z)(D\cap U_p)$ lies locally above this graph.
\end{proof}

From now on, we work in the straight-boundary coordinate of
Definition~\ref{def.normal.form.coordinates}.
After an initial rescaling of the form in \eqref{eqn.Xr.Fr.hr}, we may assume that the
domain of $X$ is $D^+$.
For $0<r<1$, define
\begin{equation}\label{eqn.Xr.Fr.hr}
X_r(z)=r^{-m}X(rz),\qquad
F_r(z)=r^{-m}F(rz),\qquad
h_r(z)=r^{-m}h(rz),
\qquad z\in D^+.
\end{equation}
Then
\[
X_r(z)=
\bigl(z^m+\overline{h_r(z)},\operatorname{Re}F_r(z)\bigr)
\in\mathbb C\times\mathbb R,
\qquad
h_r'(z)=-\frac{F_r'(z)^2}{4mz^{m-1}}.
\]
Since $F'(w)=O(|w|^m)$, we have
\[
\delta_r:=
\sup_{z\in D^+}
\left|\frac{F_r'(z)}{z^{m-1}}\right|
=
\sup_{w\in D_r^+}
\left|\frac{F'(w)}{w^{m-1}}\right|
=O(r)\longrightarrow0
\qquad\text{as }r\to0.
\]
We will choose $r$ sufficiently small so that the weighted
estimates in Section~\ref{sec:second-estimate} force the relevant integrals to vanish.

We record the following two assumptions on
$X:D^+\to\mathbb R^3$ for use below.

\begin{assumption}\label{assumption.area.minimality}
For some sufficiently small $r_0\in(0,1)$, we assume that
\[
A(X;D_{r_0}^+)\le A(Y;D_{r_0}^+)
\]
for every Lipschitz map
$Y:\overline{D_{r_0}^+}\to\mathbb R^3$
satisfying $Y=X$ on $\partial D_{r_0}^+$.
\end{assumption}

\begin{assumption}\label{assumption.taylor.series.descend}
We assume that
\[
F^{(n)}(0)=0
\qquad\text{whenever }m\nmid n.
\]
No convergence of the formal Taylor series is assumed.
The identity
\[
h'(w)=-\frac{F'(w)^2}{4mw^{m-1}}
\]
then implies that $h^{(n)}(0)=0$ whenever $m\nmid n$.
\end{assumption}
We first show that Assumption~\ref{assumption.area.minimality}
implies Assumption~\ref{assumption.taylor.series.descend}.
The idea is the same as in Gulliver--Lesley
\cite[Lemma~1]{GulliverLesley1973}, but in our coordinate
we have $X_1+iX_2=w^m+\overline{h(w)}$ rather than $w^m$.
\begin{lemma}
\label{lem.area.min.implies.descend}
Let $X$, $F$, and $h$ be as in Definition~\ref{def.normal.form.coordinates}. If $X$ satisfies Assumption~\ref{assumption.area.minimality},
then it also satisfies
Assumption~\ref{assumption.taylor.series.descend}.
\end{lemma}

\begin{proof}
Suppose that $n$ is the least integer not divisible by $m$
for which $c_n:=\frac{F^{(n)}(0)}{n!}\ne0$.
Since $F'(w)=O(|w|^m)$, we have $n>m$.
Taylor's theorem gives
\begin{equation}\label{eqn.expansion.F}
F(w)=p(w^m)+c_nw^n+R(w),
\qquad
R(w)=O(|w|^{n+1}),\qquad R'(w)=O(|w|^n),
\end{equation}
where $p$ is a polynomial satisfying $p(0)=p'(0)=0$.
Using the $m$-th root near $1$, we set
\[
P(w)
=w\left(1+\frac{\overline{h(w)}}{w^m}\right)^{1/m}
\quad(w\ne0),\qquad P(0)=0.
\]

The conformality identity \eqref{eqn.h.F.identity} and $F'(w)=O(|w|^m)$ give
\[
h(w)=O(|w|^{m+2}),\qquad
h'(w)=O(|w|^{m+1}).
\]
Consequently,
\begin{equation}\label{eqn.expansion.of P}
    P(w)=w+O(|w|^3),\qquad DP(w)=I+O(|w|^2).
\end{equation}
Thus, after restricting the neighborhood, $P$ is a
$C^1$ coordinate up to zero, smooth away from zero,
and
\[
X_1(w)+iX_2(w)=P(w)^m.
\]
Writing $\zeta=P(w)$, define
\[
V(\zeta)=\operatorname{Re}F(P^{-1}(\zeta)).
\]
Then
\[
X\circ P^{-1}(\zeta)
=\bigl(\zeta^m,V(\zeta)\bigr).
\]
Let $\omega=e^{2\pi i/m}$. Choose $\delta>0$ sufficiently small that
$n(\pi/m-2\delta)>\pi$. By \eqref{eqn.expansion.of P}, 
the function
\[
\varphi(\zeta)=V(\zeta)-V(\omega\zeta)
\]
is well defined whenever $|\zeta|$ is sufficiently small
and $\delta<\arg\zeta<\pi/m-\delta$. 

We claim that
\begin{equation}\label{eqn.nondescending.height.difference}
\begin{aligned}
&\varphi(\zeta)
=\operatorname{Re}(A\zeta^n)+O(|\zeta|^{n+1}),\\
&D_\zeta\bigl[\varphi(\zeta)
-\operatorname{Re}(A\zeta^n)\bigr]
=O(|\zeta|^n),
\end{aligned}
\qquad
A=c_n(1-\omega^n)\ne0.
\end{equation}
We set $w_1=P^{-1}(\zeta)$, $w_2=P^{-1}(\omega\zeta)$. By \eqref{eqn.expansion.F} and \eqref{eqn.expansion.of P}, we have
\begin{equation}\label{eqn.first.expansion.vaprhi}
    \varphi(\zeta)
=\operatorname{Re}\!\left[
p(w_1^m)-p(w_2^m)+c_n(1-\omega^n)\zeta^n
\right]+O(|\zeta|^{n+1}).
\end{equation}
We estimate the contribution of
$\operatorname{Re}[p(w_1^m)-p(w_2^m)]$.
Let $H$ be the polynomial determined by
$H(0)=0$ and $H'=-\frac14(p')^2$.
By \eqref{eqn.h.F.identity} and \eqref{eqn.expansion.F},
\[
\begin{aligned}
h'(w)
&=mw^{m-1}H'(w^m)
-\frac{nc_n}{2}w^{n-1}p'(w^m)
-\frac{n^2c_n^2}{4m}w^{2n-m-1}\\
&\quad+O(|w|^{n+m})+O(|w|^{2n-m}).
\end{aligned}
\]
We set $\nu=\min\{n+m,2n-m\}>n$. Since $p'(0)=0$, integration gives 
\begin{equation}\label{eqn.expansion.h}
h(w)=H(w^m)+S(w),\qquad
S(w)=O(|w|^\nu),\qquad
S'(w)=O(|w|^{\nu-1}).
\end{equation}

The map $\Psi(z)=z+\overline{H(z)}$ satisfies
$D\Psi(0)=I$ and therefore admits a smooth local inverse.
By \eqref{eqn.expansion.h},
\[
\Psi(w_j^m)
=P(w_j)^m-\overline{S(w_j)}
=\zeta^m-\overline{S(w_j)},
\qquad j=1,2.
\]
Using $|w_j|\asymp|\zeta|$, $|D_\zeta w_j|\le C$,
and the bounds on the derivatives of
$\Psi^{-1}$, we obtain
\[
w_1^m-w_2^m=O(|\zeta|^\nu),\qquad
D_\zeta(w_1^m-w_2^m)=O(|\zeta|^{\nu-1}).
\]
Since $p'(z)=O(|z|)$,
$w_j^m=O(|\zeta|^m)$, and
$D_\zeta(w_j^m)=O(|\zeta|^{m-1})$, it follows that
\[
p(w_1^m)-p(w_2^m)
=O(|\zeta|^{\nu+m}),\quad 
D_\zeta[p(w_1^m)-p(w_2^m)]
=O(|\zeta|^{\nu+m-1}).
\] Combining \eqref{eqn.expansion.F}, \eqref{eqn.expansion.of P} and \eqref{eqn.first.expansion.vaprhi}, we get \eqref{eqn.nondescending.height.difference}.

By \eqref{eqn.nondescending.height.difference} and $n>m$,
the construction of
\cite[Lemma~1]{GulliverLesley1973}
gives two arcs from zero with identical images and
distinct tangent planes along their common image.
Their cut-and-paste argument
\cite[p.~24]{GulliverLesley1973} gives a competitor
with the same boundary values and smaller area,
contradicting Assumption~\ref{assumption.area.minimality}. Thus $F^{(n)}(0)=0$ whenever $m\nmid n$.
\end{proof}

The following theorem shows that area minimality turns
the Taylor series condition into a local factorization
of $F$ and $h$ through $w\mapsto w^m$.

\begin{theorem}[Local factorization]
\label{thm.local.factorization}
Let $X$, $F$, and $h$ be as in Definition~\ref{def.normal.form.coordinates}.
Under Assumptions~\ref{assumption.area.minimality}
and~\ref{assumption.taylor.series.descend}, there exist
$\varepsilon>0$ and holomorphic functions
$\widetilde F,\widetilde h$ on $D_{\varepsilon^m}$ such that
\[
F(w)=\widetilde F(w^m),
\qquad
h(w)=\widetilde h(w^m),
\qquad w\in D_\varepsilon^+.
\]
\end{theorem}

We explain how this theorem completes the proof of the
main theorem.

\begin{proof}[Proof of Theorem~\ref{thm:straight-boundary-main} assuming
Theorem~\ref{thm.local.factorization}]
The map $X$ satisfies Assumption~\ref{assumption.area.minimality}. Suppose that $p$ is a boundary branch point.
Lemma~\ref{lem.area.min.implies.descend} gives
Assumption~\ref{assumption.taylor.series.descend}. Theorem~\ref{thm.local.factorization} gives $X(w)=\widetilde X(w^m)$,
where
\[
\widetilde X(\xi)=
\bigl(\xi+\overline{\widetilde h(\xi)},
\operatorname{Re}\widetilde F(\xi)
\bigr).
\]
The conformality identity implies
\[
\widetilde h'=-\frac14(\widetilde F')^2.
\]
Moreover, $F'(w)=O(|w|^m)$ gives
$\widetilde F'(0)=0$, and hence $\widetilde h'(0)=0$.
Therefore $\widetilde X$ is a conformal harmonic
immersion near zero.
This factorization gives distinct interior points
$w$ and $e^{2\pi i/m}w$, arbitrarily close to zero,
whose neighborhoods parametrize the same surface patch
with the same orientation. Thus $0$ is a ramified boundary
point in the sense of
\cite[Definition~6.21]{gulliver_osserman_royden_1973}.

We now check that $X$ satisfies the hypotheses of
\cite[Theorem~6.16]{gulliver_osserman_royden_1973}.
It is an immersion in the interior by
\cite{osserman_1970_regularity,gulliver_1973_regularity,Alt1972,Alt1973}.
Since minimal surfaces are real analytic in the interior,
$X$ has the unique continuation property.
Harmonicity of $X$ gives the convex-hull property.
Finally the restriction $X|_{\partial D}$ is a homeomorphism onto $\Gamma$ by \cite[Lemma~7.4]{osserman_1986_survey}.
Theorem~6.16 and Remark~6.22(2) of
\cite{gulliver_osserman_royden_1973} therefore exclude
boundary ramification. This contradiction proves the
main theorem.
\end{proof}

The remainder of the paper is devoted to proving
Theorem~\ref{thm.local.factorization}.

\section{Construction of comparison surfaces}\label{sec:comparison-surfaces}
Write $m=2k+1$, where $k\ge 1$. We construct a family of comparison surfaces
parametrized by an open cone in $\mathbb C^k$.  We first state the properties of the comparison surfaces,
then construct the Blaschke products used to define them.
\begin{proposition}\label{prop.comparison.surfaces}
Under Assumption~\ref{assumption.taylor.series.descend},
the construction in this section gives the following.
There exist $t_0>0$ and a nonempty open set
$\mathcal U\subset S^{2k-1}$ with the properties below.
Set
\[
\mathcal C:=\{t\omega:0<t<t_0,\ \omega\in\mathcal U\}.
\]
For every $v\in\mathcal C$, there are
orientation-preserving homeomorphisms
\[
\rho_v:\partial D^+\to\partial D^+,
\qquad
R_v:\overline{D^+}\to\overline{D^+},
\]
where $R_v$ is Lipschitz and
\[
R_v|_{\partial D^+}=\rho_v^{-1}.
\]
For each $r>0$ for which $X_r$ is defined and smooth on
$\overline{D^+}$, the harmonic extension $Z_v$ of
$X_r\circ\rho_v$ is Lipschitz on $\overline{D^+}$, and
\[
Y_v:=Z_v\circ R_v
\]
satisfies
\[
Y_v=X_r\quad\text{on }\partial D^+,
\qquad
A(Y_v)=A(Z_v).
\]
\end{proposition}
Throughout the rest of the paper, $\rho_v$, $R_v$ and $Z_v$
denote the maps constructed in the proof of
Proposition~\ref{prop.comparison.surfaces}.

For a map $Z:D^+\to\mathbb R^3$, write
\[
E(Z)=\frac12\int_{D^+}
\bigl(|\partial_xZ|^2+|\partial_yZ|^2\bigr)\,dx\,dy.
\]
\begin{definition}\label{def.energy.excess}
For fixed $r>0$ as above, define the energy excess by
\[
\mathcal D(v):=E(Z_v)-A(X_r),
\qquad v\in\mathcal C.
\]
\end{definition}

By Proposition~\ref{prop.comparison.surfaces} and
Assumption~\ref{assumption.area.minimality},
\[
A(X_r)\le A(Y_v)=A(Z_v)\le E(Z_v).
\]
Thus $\mathcal D\ge0$ on $\mathcal C$.

\subsection{The Blaschke family} We begin by constructing a family of Blaschke products
$\Phi_v$ with prescribed critical values $v_1,\ldots,v_k$.
\begin{definition}
    For nonnegative functions $f$ and $g$, we write $f\asymp g$
if there exists a constant $C\ge1$, independent of the variables, such that
\[
C^{-1}g\le f\le Cg.
\]
\end{definition}
\begin{lemma}\label{lem.blaschke.family}
There exist $t_0>0$, a nonempty open set
$\mathcal U\subset S^{2k-1}$, and a smooth family of degree-$m$
finite Blaschke products
\[
\Phi_v(z)
=
\frac{z^m+\sum_{\ell=0}^{m-2}A_\ell(v)z^\ell}
{1+\sum_{\ell=0}^{m-2}A_\ell(v)z^{m-\ell}},
\qquad
v\in\mathcal C
:=
\{t\omega:0<t<t_0,\ \omega\in\mathcal U\},
\]
where the coefficients $A_\ell(v)$ are real, with the following
properties:
\begin{enumerate}[(i)]
\item
Each $\Phi_v$ is holomorphic on a neighborhood of $\overline D$ and satisfies
\[
\Phi_v(\bar z)=\overline{\Phi_v(z)},
\qquad
\Phi_v(\pm1)=\pm1,
\qquad
\Phi_v'(x)>0\quad(-1\le x\le1).
\]

\item
The continuous argument $\vartheta_v$ defined by
\[
\Phi_v(e^{i\theta})=e^{i\vartheta_v(\theta)},
\qquad \vartheta_v(0)=0,
\]
satisfies
\[
\vartheta_v'(\theta)>0,
\qquad
\vartheta_v(\pi)=m\pi.
\]

\item
The zeros of $\Phi_v$ in the unit disk are simple and are precisely
\[
\widehat r_0(v),\widehat r_1(v),\ldots,\widehat r_k(v),
\overline{\widehat r_1(v)},\ldots,\overline{\widehat r_k(v)},
\]
where $\widehat r_0(v)\in\mathbb R$ and
$\operatorname{Im}\widehat r_j(v)>0$ for $1\le j\le k$.
Its critical points in the unit disk are simple and are precisely
\[
c_1(v),\ldots,c_k(v),
\overline{c_1(v)},\ldots,\overline{c_k(v)},
\qquad \operatorname{Im}c_j(v)>0,
\]
with
\[
\Phi_v(c_j(v))=v_j,
\qquad
\Phi_v(\overline{c_j(v)})=\bar v_j.
\]
These $2k$ critical values are nonzero and pairwise distinct.
\item
The critical points $c_j(v)$ depend smoothly on $v$. For $v=t\omega\in\mathcal C$, the following estimates hold
with constants independent of $t$ and $\omega$:
\[
|c_j(v)|\asymp\operatorname{Im} c_j(v)\asymp t^{1/m},
\qquad
|\Phi_v''(c_j(v))|\asymp t^{(m-2)/m},
\]
and distinct critical points $c,c'$ satisfy
\[
|c-c'|\ge C^{-1}t^{1/m}.
\]

\item
As $t\to0$,
\[
\Phi_{t\omega}(z)\longrightarrow z^m
\]
with all spatial derivatives on the closed unit disk,
uniformly for $\omega\in\mathcal U$.
\end{enumerate}
\end{lemma}
\begin{proof}
Let $0<b_1<\cdots<b_k$. Define the seed polynomial
\begin{equation}\label{eqn.P.star}
P_*(z)=z\prod_{\ell=1}^k(z^2+b_\ell^2),
\qquad z\in\C.
\end{equation}
Applying Rolle's theorem to the real polynomial $P_*(iy)/i$ shows
that the critical points of $P_*$ are simple and are precisely
\[
\pm ia_1,\ldots,\pm ia_k,
\qquad
b_{j-1}<a_j<b_j,\quad b_0=0.
\]
In particular,
the critical values $P_*(\pm ia_j)$ are nonzero. We choose the $b_j$ so that the $2k$ critical values
\[
\{P_*(ia_j),P_*(-ia_j):1\le j\le k\}
\]
are pairwise distinct.  For example, the choice $b_j=j$ has this property.
Replacing $P_*$ by the rescaling
\[
s^mP_*(z/s)=z\prod_{\ell=1}^k(z^2+(sb_\ell)^2)
\]
for a suitable $s>0$, we may further
assume that
\[
\sum_{j=1}^k |P_*(ia_j)|^2=1.
\]

Let $\alpha=(\alpha_0,\ldots,\alpha_{m-2})\in\mathbb R^{m-1}$.
Consider the family of real-coefficient polynomials
\begin{equation}\label{eqn.P.alpha.real}
P_\alpha(z)=z^m+\sum_{\ell=0}^{m-2}\alpha_\ell z^\ell.
\end{equation}
Let $\alpha_*$ be the coefficient vector corresponding to $P_*$,
so that $P_{\alpha_*}=P_*$.
Denote the roots of $P_\alpha$ by $r_h(\alpha)$, $h=1,\ldots,m$.
For $\lambda>0$, introduce the rescaled polynomial
\[
P_{\lambda,\alpha}(z)
=\lambda^mP_\alpha(z/\lambda)
=z^m+\sum_{\ell=0}^{m-2}
\lambda^{m-\ell}\alpha_\ell z^\ell
=\prod_{h=1}^m\bigl(z-\lambda r_h(\alpha)\bigr).
\]
We define the corresponding Blaschke product by
\begin{equation}\label{eqn.phi.lambda.alpha}
\Phi_{\lambda,\alpha}(z)
=
\prod_{h=1}^m
\frac{z-\lambda r_h(\alpha)}
{1-\lambda\overline{r_h(\alpha)}z}
=
\frac{
z^m+\sum_{\ell=0}^{m-2}
\lambda^{m-\ell}\alpha_\ell z^\ell
}{
1+\sum_{\ell=0}^{m-2}
\lambda^{m-\ell}\alpha_\ell z^{m-\ell}
}.
\end{equation}
For $\alpha$ in a sufficiently small neighborhood of $\alpha_*$
and  $\lambda>0$ sufficiently small, all $\lambda r_h(\alpha)$
lie in the unit disk. Thus $\Phi_{\lambda,\alpha}$ is a
degree-$m$ finite Blaschke product, holomorphic on a neighborhood
of $\overline{D}$.

We scale back $\Phi_{\lambda,\alpha}$ to get
\begin{equation}\label{eqn.B.lambda.alpha}
\mathcal B_{\lambda,\alpha}(\zeta)
:=
\lambda^{-m}\Phi_{\lambda,\alpha}(\lambda\zeta)
=
\frac{
P_\alpha(\zeta)
}{
1+\sum_{\ell=0}^{m-2}
\lambda^{2(m-\ell)}\alpha_\ell\zeta^{m-\ell}
}.    
\end{equation}
The last expression extends smoothly to $\lambda=0$ and to small
negative $\lambda$, with $\mathcal B_{0,\alpha}=P_\alpha$.
For $|\lambda|$ small and $\alpha$ near $\alpha_*$, the critical
points of $\mathcal B_{\lambda,\alpha}$ near $ia_1,\ldots,ia_k$
remain simple and vary smoothly. Denote them by
$\gamma_j(\lambda,\alpha)$, with
$\gamma_j(0,\alpha_*)=ia_j$. We define the critical value map
\begin{equation}\label{eqn.w.lambda.alpha}
    \mathcal W(\lambda,\alpha)
=
\bigl(
\mathcal B_{\lambda,\alpha}(\gamma_1(\lambda,\alpha)),
\ldots,
\mathcal B_{\lambda,\alpha}(\gamma_k(\lambda,\alpha))
\bigr)
\in\mathbb C^k.
\end{equation}
Since $\mathcal B_{0,\alpha}=P_\alpha$ and
$\mathcal B_{\lambda,\alpha}'(\gamma_j(\lambda,\alpha))=0$,
the chain rule gives
\[
D_\alpha\mathcal W(0,\alpha_*)[\dot\alpha]=\left.\frac{d}{d\tau} \right|_{\tau=0}\mathcal W(0,\alpha_*+\tau \dot\alpha)
=
\bigl(H(ia_1),\ldots,H(ia_k)\bigr),
\qquad
H(z)=\sum_{\ell=0}^{m-2}\dot\alpha_\ell z^\ell.
\]
If $D_\alpha\mathcal W(0,\alpha_*)[\dot\alpha]=0$, then $H$ vanishes at $ia_1,\ldots,ia_k$
and since $H$ has real coefficients, it also vanishes at $-ia_1,\ldots,-ia_k$.
Thus $H$ has $m-1$ distinct zeros, while $\deg H\le m-2$,
so $H=0$. Hence $D_\alpha\mathcal W(0,\alpha_*)$ is invertible
as a real linear map.
Then the augmented map
\[
\mathscr F(\lambda,\alpha)
=
\bigl(\lambda,\mathcal W(\lambda,\alpha)\bigr)
\]
has invertible derivative
\[
D\mathscr F(0,\alpha_*)
=
\begin{pmatrix}
1 & 0\\
0 & D_\alpha\mathcal W(0,\alpha_*)
\end{pmatrix}.
\]
Writing
\[
\omega_*=\mathcal W(0,\alpha_*)
=\bigl(P_*(ia_1),\ldots,P_*(ia_k)\bigr),
\]
the inverse function theorem gives a smooth function
$\alpha=\alpha(\lambda,\omega)$, defined for small $\lambda$
and $\omega$ near $\omega_*$, such that
\begin{equation}\label{eqn.w.inverse.function}
    \mathcal W\bigl(\lambda,\alpha(\lambda,\omega)\bigr)=\omega.
\end{equation}

Let $\mathcal U\subset S^{2k-1}$ be a sufficiently small open neighborhood of $\omega_*$
whose closure lies in the inverse-function neighborhood, and let
\[
\mathcal C=\{v=t\omega:0<t<t_0,\ \omega\in\mathcal U\}
\]
for sufficiently small $t_0>0$. For $v=t\omega\in\mathcal C$,
set $\lambda=t^{1/m}$ and define
\begin{equation}\label{eqn.def.Phi.v}
\Phi_v=\Phi_{\lambda,\alpha(\lambda,\omega)},
\qquad
c_j(v)=\lambda\gamma_j\bigl(\lambda,\alpha(\lambda,\omega)\bigr).
\end{equation}
Equations~\eqref{eqn.phi.lambda.alpha}--\eqref{eqn.def.Phi.v} give
\begin{equation}\label{eqn.phi.v.critical.points}
\Phi_v(c_j(v))=v_j,
\qquad
\Phi_v'(c_j(v))=0.
\end{equation}
We also have
\begin{equation}\label{eqn.phi.v.coefficients}
\Phi_v(z)=
\frac{
z^m+\sum_{\ell=0}^{m-2}A_\ell(v)z^\ell
}{
1+\sum_{\ell=0}^{m-2}A_\ell(v)z^{m-\ell}
},
\qquad
A_\ell(v)=\lambda^{m-\ell}\alpha_\ell(\lambda,\omega).
\end{equation}

Property (i) follows from \eqref{eqn.P.star},
\eqref{eqn.phi.lambda.alpha}, and \eqref{eqn.B.lambda.alpha}.
Direct computation of $\vartheta_v'$ using \eqref{eqn.phi.lambda.alpha} shows $\vartheta_v'>0$. Since $\Phi_v(1)=1$, we choose $\vartheta_v(0)=0$.
The identity $\Phi_v(\bar z)=\overline{\Phi_v(z)}$
and the fact that $\Phi_v$ has degree $m$ then give
$\vartheta_v(\pi)=m\pi$, proving (ii). The zeros and critical points of $\Phi_v$ are obtained
by perturbing those of $P_*$ in \eqref{eqn.P.star}
and rescaling, so they remain simple.
Property (i) and equation \eqref{eqn.phi.v.critical.points} give the prescribed
critical values. This proves (iii).
Equations \eqref{eqn.B.lambda.alpha} and
\eqref{eqn.def.Phi.v} give (iv).
Finally, \eqref{eqn.phi.v.coefficients} gives (v).
\end{proof}

\subsection{Harmonic extensions and the energy excess} We next use $\Phi_v$ to construct the boundary
homeomorphisms $\rho_v$ and their inverse extensions $R_v$.

\begin{lemma}\label{lem.boundary.homeomorphisms}
For each $v\in\mathcal C$, there exist an orientation-preserving
homeomorphism
\[
\rho_v:\partial D^+\to\partial D^+
\]
and a Lipschitz homeomorphism
\[
R_v:\overline{D^+}\to\overline{D^+}
\]
such that
\[
\rho_v(z)^m=\Phi_v(z)
\quad\text{on }\partial D^+,
\qquad
R_v|_{\partial D^+}=\rho_v^{-1}.
\]
\end{lemma}
\begin{proof}
    
We construct a homeomorphism $\rho_v:\partial D^+\to\partial D^+$.
Since $m$ is odd and $\Phi_v$ is strictly
increasing on $[-1,1]$ and fixes $\pm1$, we define
\begin{equation}\label{eqn.rho.v.on.[-1,1]}
    \rho_v(x)=\sqrt[m]{\Phi_v(x)},\qquad -1\le x\le1.
\end{equation}
On the upper semicircle, we define
\begin{equation}\label{eqn.rho.v.on.upper.semicircle}
    \rho_v(e^{i\theta})=e^{i\vartheta_v(\theta)/m}.
\end{equation}
Since $\vartheta_v$ increases strictly from $0$ to $m\pi$,
this maps the upper semicircle homeomorphically onto itself.
Thus we get an
orientation-preserving homeomorphism of $\partial D^+$
satisfying $\rho_v(z)^m=\Phi_v(z)$ for $z\in\partial D^+$.

We now show that $\rho_v^{-1}$ is Lipschitz.
On $[-1,1]$,
\[
\rho_v^{-1}(x)
=\bigl(\Phi_v|_{[-1,1]}\bigr)^{-1}(x^m),
\]
and hence
\[
\frac{d}{dx}\rho_v^{-1}(x)
=\frac{mx^{m-1}}{\Phi_v'(\rho_v^{-1}(x))}.
\]
Since $\Phi_v'>0$
on $[-1,1]$, the derivative $\frac{d}{dx}\rho_v^{-1}$ is bounded. On the upper semicircle, we have
\[
\rho_v^{-1}(e^{i\theta})
=e^{i\vartheta_v^{-1}(m\theta)}.
\]
Since $\vartheta_v'>0$
on $[0,\pi]$, the derivative $\frac{d}{d\theta}(\rho_v^{-1}(e^{i\theta}))$ is bounded. Thus $\rho_v^{-1}$ is Lipschitz on $\partial D^+$.

Since $D^+$ is convex, radial extension from an interior point
extends $\rho_v^{-1}$ to a Lipschitz homeomorphism
$R_v:\overline{D^+}\to\overline{D^+}$ satisfying
$R_v|_{\partial D^+}=\rho_v^{-1}$.
\end{proof}

We define $Z_v:\overline{D^+}\to\mathbb R^3$ to be the harmonic extension
of $X_r\circ\rho_v$, so that
\[
\Delta_z Z_v=0\quad\text{in }D^+,
\qquad
Z_v=X_r\circ\rho_v\quad\text{on }\partial D^+.
\]
Set
\[
Y_v=Z_v\circ R_v.
\]
Since $R_v=\rho_v^{-1}$ on $\partial D^+$, we have
\[
Y_v=X_r\quad\text{on }\partial D^+.
\]
\begin{lemma}\label{lem.harmonic.filling.regularity}
Under Assumption~\ref{assumption.taylor.series.descend},
the following hold.
\begin{enumerate}[(i)]
\item The boundary data $X_r\circ\rho_v$ are Lipschitz
on $\partial D^+$ and depend smoothly on $v$ in
the Lipschitz norm.

\item Their harmonic extension $Z_v$ is Lipschitz
on $\overline{D^+}$ and depends smoothly on $v$ in
$W^{1,2}(D^+;\mathbb R^3)$ and in
$C^1(\overline{D_\varepsilon^+};\mathbb R^3)$
for a fixed sufficiently small $\varepsilon>0$.
\end{enumerate}
Consequently, the energy excess $\mathcal D$ is
smooth on $\mathcal C$.
\end{lemma}
\begin{proof}
   (i) Define
\[
\widetilde F_r(s)=F_r(\sqrt[m]{s}),
\qquad
\widetilde h_r(s)=h_r(\sqrt[m]{s}),
\qquad -1\le s\le1.
\]
By Assumption~\ref{assumption.taylor.series.descend},
for each sufficiently large integer $L$, write
\[
F_r(w)=p_L(w^m)+R_L(w),
\qquad
|R_L^{(a)}(w)|\le C_{L,a}|w|^{L-a},
\quad 0\le a\le L,
\]
where $p_L$ is a polynomial. Then
\[
\widetilde F_r(s)=p_L(s)+R_L(\sqrt[m]{s}),
\]
and, for $s\ne0$, the chain rule gives
\[
\left|
\frac{d^q}{ds^q}R_L(\sqrt[m]{s})
\right|
\le C_{L,q}|s|^{L/m-q},
\qquad 0\le q\le L.
\]
For each fixed $q$, choosing $L>mq$ shows that
the remainder extends as a $C^q$ function across zero,
with all derivatives through order $q$ vanishing there.
Thus $\widetilde F_r$ is smooth.
The same argument applies to $\widetilde h_r$.

Since $\rho_v(x)=\sqrt[m]{\Phi_v(x)}$ on $[-1,1]$,
\begin{equation}\label{eqn.boundary.data.diameter}
X_r(\rho_v(x))
=
\bigl(
\Phi_v(x)+\overline{\widetilde h_r(\Phi_v(x))},
\operatorname{Re}\widetilde F_r(\Phi_v(x))
\bigr).
\end{equation}
Thus $X_r\circ\rho_v$ is smooth on $[-1,1]$.
On the upper semicircle, $\rho_v$ is smooth and
\begin{equation}\label{eqn.boundary.data.semicircle}
X_r(\rho_v(e^{i\theta}))
=
X_r\!\left(e^{i\vartheta_v(\theta)/m}\right),
\qquad 0\le\theta\le\pi.
\end{equation}
Equations~\eqref{eqn.boundary.data.diameter}
and~\eqref{eqn.boundary.data.semicircle} show that
$X_r\circ\rho_v$ is Lipschitz across both corners
and depends smoothly on $v$ in the Lipschitz norm.

(ii) 
We now show that $Z_v$ is Lipschitz on the
$\overline{D^+}$. Away from the corners $\pm 1$, this follows
from local elliptic boundary regularity \cite{GilbargTrudinger2001}.
 We give the corner argument for any interior angle
$\alpha<\pi$, so that it also applies to the curved
boundary case. 

Let $p=\pm1$ be a corner. Since $\Phi_v(p)\ne0$ and
$\Phi_v'(p)\ne0$, choose a local holomorphic $m$-th
root $q$ of $\Phi_v$ agreeing with $\rho_v$ on
$\partial D^+\cap D_\varepsilon(p)$, for sufficiently
small $\varepsilon>0$. Then $|q(z)|=|\Phi_v(z)|^{1/m}<1$ for
$z\in D^+\cap D_\varepsilon(p)$.
On $[-1,1]\cap D_\varepsilon(p)$,
$q'(x)=\rho_v'(x)>0$. The Cauchy--Riemann equations
therefore imply, after decreasing $\varepsilon$
if necessary, that
$q(D^+\cap D_\varepsilon(p))\subset D^+$.
Set $V=X_r\circ q$ and $U=Z_v-V$. Since $q$ is
holomorphic, we have $V$ is harmonic, and
\[
\begin{cases}
\Delta_z U=0 & \text{in }D^+\cap D_\varepsilon(p),\\
U=0 & \text{on }\partial D^+\cap D_\varepsilon(p).
\end{cases}
\]
Let $\alpha<\pi$ be the corner angle and choose
$\alpha<\alpha'<\pi$. Choose a sector
\[
L=\{p+\varrho e^{i\vartheta}:
\varrho>0,\ \vartheta_0<\vartheta<\vartheta_0+\alpha'\},
\qquad \alpha<\alpha'<\pi,
\]
containing $D^+\cap D_\varepsilon(p)$, with
$\partial L\cap\overline{D^+\cap D_\varepsilon(p)}
=\{p\}$. In these polar coordinates, define
\[
B(\varrho,\vartheta)
=\varrho^a\sin\!\bigl(a(\vartheta-\vartheta_0)\bigr),
\qquad a=\frac{\pi}{\alpha'}>1.
\]
This function is positive and harmonic in the sector
$0<\vartheta<\alpha'$, and $B(z)\asymp|z-p|^a$
on $D^+\cap D_\varepsilon(p)$.
Choose $C$ sufficiently large that
\[
CB\ge |U|
\quad\text{on }D^+\cap\partial D_\varepsilon(p).
\]
Since $U=0$ on $\partial D^+\cap D_\varepsilon(p)$,
the maximum principle gives
\[
|U(z)|\le CB(z)\le C|z-p|^a,
\qquad z\in D^+\cap D_\varepsilon(p).
\]
Interior and boundary gradient estimates \cite{GilbargTrudinger2001} give
\[
|\nabla_zU(z)|\le C|z-p|^{a-1},
\qquad z\in D^+\cap D_{\varepsilon/4}(p).
\]
Thus $U$, and hence $Z_v=U+V$, has bounded gradient
near the corner.

Since $X_r\circ \rho_v$ depends smoothly on $v$ in the Lipschitz norm, its
harmonic extension $Z_v$ depends smoothly on $v$ in
$W^{1,2}(D^+;\mathbb R^3)$. Local elliptic boundary regularity near zero gives smooth
dependence of $Z_v$ on $v$ in
$C^1(\overline{D_\varepsilon^+})$ for a fixed sufficiently
small $\varepsilon>0$.
\end{proof} 

\begin{proof}[Proof of Proposition~\ref{prop.comparison.surfaces}]
Lemma~\ref{lem.blaschke.family} provides the family $\Phi_v$
on $\mathcal C$, and Lemma~\ref{lem.boundary.homeomorphisms}
gives $\rho_v$ and $R_v$ with $R_v|_{\partial D^+}=\rho_v^{-1}$.
Let $Z_v$ be the harmonic extension of $X_r\circ\rho_v$.
By Lemma~\ref{lem.harmonic.filling.regularity}, $Z_v$ is
Lipschitz on $\overline{D^+}$. Thus $Y_v:=Z_v\circ R_v$
is Lipschitz and satisfies
\[
Y_v=X_r\circ\rho_v\circ\rho_v^{-1}=X_r
\qquad\text{on }\partial D^+.
\]
The area formula gives $A(Y_v)=A(Z_v)$, completing the proof.
\end{proof}

\section{Variations of the energy}\label{sec:energy-variations}

We compute the first and second derivatives of $\mathcal D$.
In particular, we obtain a formula for its Laplacian.

We use $\partial$, primes, or subscripts for derivatives
in $z\in D^+$, for example $\partial_z f=f'=f_z$,
and $\nabla$ for derivatives in the parameter
$v\in\mathcal C$. Writing $v_j=x_j+iy_j$, we set
\[
\begin{aligned}
\nabla_{v_j}
&=\frac12(\nabla_{x_j}-i\nabla_{y_j}),
&\qquad
\nabla_{\bar v_j}
&=\frac12(\nabla_{x_j}+i\nabla_{y_j}),\\
\Delta
&=\sum_{j=1}^k(\nabla_{x_j}^2+\nabla_{y_j}^2),
&\qquad
\nabla f_v
&=(\nabla_{x_1}f_v,\nabla_{y_1}f_v,\ldots,
\nabla_{x_k}f_v,\nabla_{y_k}f_v).
\end{aligned}
\]
For $e\in\mathbb C^k$, we write
\[
\nabla_e f_v
:=
\left.\frac{d}{d\tau}\right|_{\tau=0} f_{v+\tau e}.
\]
For $j=1,\dots,k$, set $J_j(v)=\Phi_v''(c_j(v))$.
Choose a smooth square root $s_j(v)$ satisfying $s_j(v)^2=J_j(v)$.
Such a choice is possible since by \eqref{eqn.B.lambda.alpha} and \eqref{eqn.def.Phi.v}
\[
J_j(v)=\lambda^{m-2}
\mathcal B_{\lambda,\alpha(\lambda,\omega)}''
\bigl(\gamma_j(\lambda,\alpha(\lambda,\omega))\bigr),
\]
and $\mathcal B_{\lambda,\alpha(\lambda,\omega)}''
\bigl(\gamma_j(\lambda,\alpha(\lambda,\omega))\bigr)$ remains close to $P_*''(ia_j)\ne0$.
Define
\begin{equation}\label{eqn.Bj}
    B_j(v)=\frac{(Z_v)_z(c_j(v))}{s_j(v)}\in\mathbb C^3.
\end{equation}

The main result of this section is as follows.
\begin{proposition}\label{prop.energy.variation}
For every $v\in\mathcal C$ and $j=1,\ldots,k$,
\begin{equation}\label{eqn.nabla.vj.D}
\nabla_{v_j}\mathcal D
=
2\pi B_j\cdot B_j
\end{equation}
where the dot product is complex bilinear, without conjugation.
Moreover, there are positive smooth functions $\kappa_j=\kappa_j(v)$
satisfying $\kappa_j\asymp t^{-1}$ where $v=t\omega$ such that
\begin{equation}\label{eqn.nabla.bar.vj.Bj}
\nabla_{\bar v_j}B_j=\kappa_j\overline{B_j}.
\end{equation}
Consequently,
\begin{equation}\label{eqn.Delta.D.Equation}
    \Delta\mathcal D
=
16\pi\sum_{j=1}^k\kappa_j|B_j|^2
\ge0.
\end{equation}
\end{proposition}

We complete the proof of Proposition~\ref{prop.energy.variation}
by computing the first and second derivatives of $\mathcal D$ in the following
two subsections. 

\subsection{Computing $\nabla_{v_j}\mathcal D$}
Set $v(\tau)=v+\tau e$ and, for $z\in\partial D^+$, define
\[
z(\tau)=\rho_v^{-1}(\rho_{v(\tau)}(z)).
\]
Then $z(0)=z$ and
\[
\Phi_v(z(\tau))=\Phi_{v(\tau)}(z).
\]
Differentiating at $\tau=0$ gives
\[
\Phi_v'(z)z'(0)=\nabla_e\Phi_v(z).
\]
Thus
\[
V_e(z):=z'(0)=\frac{\nabla_e\Phi_v(z)}{\Phi_v'(z)}.
\]
Since $Z_{v(\tau)}(z)=Z_v(z(\tau))$ on $\partial D^+$, we obtain
\begin{equation}\label{eqn.nabla.e.Z.v}
    \nabla_e Z_v
=(Z_v)_zV_e+(Z_v)_{\bar z}\overline{V_e}
\qquad\text{on }\partial D^+.
\end{equation}

Write $Z_v=(u_{1,v},u_{2,v},u_{3,v})$. Since $A(X_r)$ is independent
of $v$, differentiation and integration by parts give
\[
\begin{aligned}
\nabla_{v_j}\mathcal D
&=\nabla_{v_j}E(Z_v)\\
&=\sum_{a=1}^3\int_{D^+}
\left(
\partial_xu_{a,v}\,\partial_x(\nabla_{v_j}u_{a,v})
+\partial_yu_{a,v}\,\partial_y(\nabla_{v_j}u_{a,v})
\right)\,dA\\
&=\int_{\partial D^+}
\nabla_{v_j}Z_v\cdot\partial_\eta Z_v\,ds,
\end{aligned}
\]
where $\eta$ is the outward unit normal of $\partial D^+$.
The same computation applies to any directional derivative
$\nabla_e$.

Let $T$ be the positively oriented unit tangent of $\partial D^+$,
so that $\eta=-iT$. Write $A=(Z_v)_z$. Then
\[
\partial_\eta Z_v
=-i(Z_v)_zT+i(Z_v)_{\bar z}\bar T
=-iAT+i\bar A\,\bar T.
\]
Since $V_e$ is tangent to the boundary, write $V_e=bT$ for some
$b\in\mathbb R$. Equation \eqref{eqn.nabla.e.Z.v} gives
\[
\nabla_e Z_v=b(AT+\bar A\,\bar T).
\]
Then we have
\[
\begin{aligned}
\nabla_e Z_v\cdot\partial_\eta Z_v
&=b\left(-i(A\cdot A)T^2
+i\overline{A\cdot A}\,\bar T^{\,2}\right)\\
&=2b\,\operatorname{Im}\bigl((A\cdot A)T^2\bigr).
\end{aligned}
\]
Since $dz=T\,ds$ and $V_e=bT$, we obtain
\[
\begin{aligned}
\nabla_e\mathcal D(v)
&=\int_{\partial D^+}
\nabla_e Z_v\cdot\partial_\eta Z_v\,ds\\
&=2\operatorname{Im}\int_{\partial D^+}(A\cdot A)V_e\,dz\\
&=2\operatorname{Im}\int_{\partial D^+}
\bigl((Z_v)_z\cdot(Z_v)_z\bigr)
\frac{\nabla_e\Phi_v}{\Phi_v'}\,dz.
\end{aligned}
\]

By harmonicity of $Z_v$, the function $(Z_v)_z\cdot(Z_v)_z$ is holomorphic in $D^+$. Since $\Phi_v'(c_j(v))=0$, the function $\nabla_e\Phi_v/\Phi_v'$ is meromorphic in $D^+$ with simple poles at $c_j(v)$ for  $j=1,\dots,k$.
Writing $e=(e_1,\ldots,e_k)$, differentiation of
$\Phi_v(c_j(v))=v_j$ gives
\[
e_j=\nabla_e\Phi_v(c_j(v))
+\Phi_v'(c_j(v))\,\nabla_e c_j(v)=\nabla_e\Phi_v(c_j(v)).
\]
Thus the quotient
$\nabla_e\Phi_v/\Phi_v'$ has residue
$e_j/\Phi_v''(c_j(v))$ at $c_j(v)$.
The residue theorem therefore gives
\[
\nabla_e\mathcal D(v)
=
4\pi\operatorname{Re}\sum_{j=1}^k
e_j\,
\frac{(Z_v)_z(c_j(v))\cdot(Z_v)_z(c_j(v))}
{\Phi_v''(c_j(v))}.
\]
Equivalently,
\[
\nabla_{v_j}\mathcal D(v)
=
2\pi
\frac{(Z_v)_z(c_j(v))\cdot(Z_v)_z(c_j(v))}
{\Phi_v''(c_j(v))}.
\]
Using \eqref{eqn.Bj}, this becomes \eqref{eqn.nabla.vj.D}
\[
\nabla_{v_j}\mathcal D(v)=2\pi B_j(v)\cdot B_j(v).
\]

\subsection{Computing $\Delta \mathcal D$}
Fix $j$ and write
\begin{equation}\label{eqn.abbr.cJsAB}
    \begin{aligned}
c=c(v)&=c_j(v),&
J=J(v)&=\Phi_v''(c_j(v)),&
s=s(v)&=\sqrt{J(v)}\\
A=A(v)&=(Z_v)_z(c_j(v)),&
B=B(v)&=B_j(v)=\frac{A(v)}{s(v)}.
\end{aligned}
\end{equation}
\begin{lemma}
Set
\[
V_j(z)=\frac{\nabla_{v_j}\Phi_v(z)}{\Phi_v'(z)},
\qquad
V_{\bar j}(z)=\frac{\nabla_{\bar v_j}\Phi_v(z)}{\Phi_v'(z)}.
\]
Then $V_j$ is meromorphic in $D^+$ with a single simple
pole at $c$, of residue $1/J$, while $V_{\bar j}$
is holomorphic in $D^+$ and satisfies
\begin{equation}\label{eqn.V_barj.(c).Vbarj'(c)}
V_{\bar j}(c)=-\nabla_{\bar v_j}c,
\qquad
V_{\bar j}'(c)=\frac{\nabla_{\bar v_j}J}{2J}.
\end{equation}
\end{lemma}
\begin{proof}
Differentiating $\Phi_v(c_\ell(v))=v_\ell$ and using
$\Phi_v'(c_\ell)=0$, we obtain
\[
\nabla_{v_j}\Phi_v(c_\ell)=\delta_{j\ell},
\qquad
\nabla_{\bar v_j}\Phi_v(c_\ell)=0.
\]
Since all critical points of $\Phi_v$ are simple, $V_j$ has a single
simple pole at $c$, with residue $1/J$, and $V_{\bar j}$
is holomorphic in $D^+$.
To get \eqref{eqn.V_barj.(c).Vbarj'(c)}, we
set $L=L(v)=\Phi_v'''(c_j(v))$. We have the Taylor expansion
\[
\Phi_v(z)
=
v_j+\frac J2(z-c)^2+\frac L6(z-c)^3+O(|z-c|^4).
\]
Differentiating with respect to $\bar v_j$
at fixed $z$, we get
\[
\nabla_{\bar v_j}\Phi_v(z)
=
-J(\nabla_{\bar v_j}c)(z-c)
+\frac{\nabla_{\bar v_j}J-L\nabla_{\bar v_j}c}{2}(z-c)^2
+O(|z-c|^3).
\]
Dividing by
\[
\Phi_v'(z)
=
J(z-c)+\frac L2(z-c)^2+O(|z-c|^3),
\]
we obtain
\[
V_{\bar j}(z)
=
-\nabla_{\bar v_j}c
+\frac{\nabla_{\bar v_j}J}{2J}(z-c)
+O(|z-c|^2),
\]
which proves \eqref{eqn.V_barj.(c).Vbarj'(c)}.
\end{proof}
Let $\mathcal G(z,\zeta)$ be the Dirichlet Green function
of $D^+$, normalized to have singularity $-\log|z-\zeta|$.
Explicitly,
\begin{equation}\label{eqn.G(z,zeta)}
\mathcal G(z,\zeta)
=
-\log|\psi(z)-\psi(\zeta)|
+\log|\psi(z)-\overline{\psi(\zeta)}|,
\qquad
\psi(z)=-(z+z^{-1}).
\end{equation}
\begin{lemma}
With the notation in \eqref{eqn.abbr.cJsAB}, we have
\begin{equation}\label{eqn.nabla.var.vj.A.result}
\nabla_{\bar v_j}A
=
\frac{A}{2J}\nabla_{\bar v_j}J
-2\frac{\overline{ A}}{\overline{J}}\,
\left.
\partial_z\partial_{\bar\zeta}\mathcal G(z,\zeta)
\right|_{z=\zeta=c}.
\end{equation}
\end{lemma}
\begin{proof}
Equation \eqref{eqn.nabla.e.Z.v} gives
\begin{equation}\label{eqn.nabla.bar.vj.Zv}
\nabla_{\bar v_j}Z_v
=(Z_v)_zV_{\bar j}
+(Z_v)_{\bar z}\overline{V_j}
\qquad\text{on }\partial D^+.
\end{equation}
The first term on the right is holomorphic in $D^+$.
The second is antiholomorphic away from $c$, with principal
part $\overline A/(\overline J(\bar z-\bar c))$.

Near $z=\zeta$,
\[
\partial_{\bar\zeta}\mathcal G(z,\zeta)
=
\frac{1}{2(\bar z-\bar\zeta)}
+\text{a smooth function}.
\]
Subtracting
$2(\overline A/\overline J)
\left.\partial_{\bar\zeta}\mathcal G(z,\zeta)\right|_{\zeta=c}$
cancels this pole without changing the boundary values.
Uniqueness of harmonic extension therefore gives
\[
\nabla_{\bar v_j}Z_v
=
(Z_v)_zV_{\bar j}
+(Z_v)_{\bar z}\overline{V_j}
-2\frac{\overline A}{\overline J}\,
\left.
\partial_{\bar\zeta}\mathcal G(z,\zeta)
\right|_{\zeta=c},
\]
where the right-hand side is understood by continuous
extension at $z=c$.

Differentiating in $z$ for $z\ne c$, using the harmonicity
of $Z_v$ and the holomorphicity of $V_j$ away from $c$, gives
\begin{equation}\label{eqn.nabla.bar.vj.Zv.z}
(\nabla_{\bar v_j}Z_v)_z
=
(Z_v)_{zz}V_{\bar j}
+(Z_v)_zV_{\bar j}'
-2\frac{\overline A}{\overline J}\,
\left.
\partial_z\partial_{\bar\zeta}\mathcal G(z,\zeta)
\right|_{\zeta=c}.
\end{equation}
The mixed derivative
$\partial_z\partial_{\bar\zeta}\mathcal G$ extends smoothly
to $z=\zeta$: the singular term $-\log|z-\zeta|$ has
zero mixed derivative off the diagonal, and the remainder
is smooth. Thus \eqref{eqn.nabla.bar.vj.Zv.z} extends
to $z=c$.

Using the chain rule, harmonicity of $Z_v$, together with
\eqref{eqn.V_barj.(c).Vbarj'(c)} and
\eqref{eqn.nabla.bar.vj.Zv.z}, we obtain
\[
\begin{aligned}
\nabla_{\bar v_j}A
&=
(\nabla_{\bar v_j}Z_v)_z(c)
+(Z_v)_{zz}(c)\nabla_{\bar v_j}c\\
&=
(Z_v)_{zz}(c)
\bigl(V_{\bar j}(c)+\nabla_{\bar v_j}c\bigr)
+A V_{\bar j}'(c)
-2\frac{\overline A}{\overline J}\,
\left.
\partial_z\partial_{\bar\zeta}\mathcal G(z,\zeta)
\right|_{z=\zeta=c}\\
&=
\frac{A}{2J}\nabla_{\bar v_j}J
-2\frac{\overline A}{\overline J}\,
\left.
\partial_z\partial_{\bar\zeta}\mathcal G(z,\zeta)
\right|_{z=\zeta=c},
\end{aligned}
\]
which proves \eqref{eqn.nabla.var.vj.A.result}.
\end{proof}

\begin{proof}[Completion of the proof of
Proposition~\ref{prop.energy.variation}]
We now prove \eqref{eqn.nabla.bar.vj.Bj} and
\eqref{eqn.Delta.D.Equation}.

Since $B=A/s$ and $s^2=J$, equation
\eqref{eqn.nabla.var.vj.A.result} gives
\[
\begin{aligned}
\nabla_{\bar v_j}B
&=
\frac{\nabla_{\bar v_j}A}{s}
-\frac{A}{2sJ}\nabla_{\bar v_j}J=
-\frac{2\overline A}{s\overline J}\,
\left.
\partial_z\partial_{\bar\zeta}\mathcal G(z,\zeta)
\right|_{z=\zeta=c}\\
&=
-\frac{2}{|J|}
\left.
\partial_z\partial_{\bar\zeta}\mathcal G(z,\zeta)
\right|_{z=\zeta=c}
\,\overline B.
\end{aligned}
\]
The explicit Green function \eqref{eqn.G(z,zeta)} gives
\[
\kappa_j
:=
-\frac{2}{|\Phi_v''(c_j(v))|}
\left.
\partial_z\partial_{\bar\zeta}\mathcal G(z,\zeta)
\right|_{z=\zeta=c_j(v)}
=
\frac{|\psi'(c_j(v))|^2}
{4(\operatorname{Im}\psi(c_j(v)))^2
|\Phi_v''(c_j(v))|}
>0.
\]
Thus $\nabla_{\bar v_j}B_j=\kappa_j\overline{B_j}$,
and \eqref{eqn.nabla.vj.D} gives
\[
\Delta\mathcal D
=
4\sum_{j=1}^k\nabla_{\bar v_j}\nabla_{v_j}\mathcal D
=
16\pi\sum_{j=1}^k
B_j\cdot\nabla_{\bar v_j}B_j
=
16\pi\sum_{j=1}^k\kappa_j|B_j|^2
\ge0.
\]
Finally, to estimate $\kappa_j$, we use
\[
\psi'(c_j)=c_j^{-2}-1,\qquad
\operatorname{Im}\psi(c_j)
=
\operatorname{Im}c_j\bigl(|c_j|^{-2}-1\bigr).
\]
The estimates
$|c_j|\asymp\operatorname{Im}c_j\asymp\lambda$
and $|\Phi_v''(c_j)|\asymp\lambda^{m-2}$
from Lemma~\ref{lem.blaschke.family}(iv) give
\[
|\psi'(c_j)|\asymp\lambda^{-2},
\qquad
\operatorname{Im}\psi(c_j)\asymp\lambda^{-1}.
\]
Consequently,
\[
\kappa_j
=
\frac{|\psi'(c_j)|^2}
{4(\operatorname{Im}\psi(c_j))^2|\Phi_v''(c_j)|}
\asymp
\frac{\lambda^{-4}}{\lambda^{-2}\lambda^{m-2}}
=\lambda^{-m}=t^{-1},
\]
uniformly for $\omega\in\mathcal U$.
This completes the proof of
Proposition~\ref{prop.energy.variation}.
\end{proof}

\section{Weighted estimates}\label{sec:weighted-estimates}
Recall that
\[
B_j(v)=\frac{(Z_v)_z(c_j(v))}{s_j(v)}\in\mathbb C^3,
\]
and write $B_j=(B_{1j},B_{2j},B_{3j})$. By
\eqref{eqn.nabla.vj.D}, $B_{1j},B_{2j}$ encode the
planar energy variations associated with $h_r$, while
$B_{3j}$ encodes the height energy variation associated
with $F_r$. We compare their weighted $L^2$ norms over the parameter
space. We begin by choosing the weight.

Let $U\Subset\mathcal U$ be a small spherical cap, and let $g$ be
a positive first Dirichlet eigenfunction with eigenvalue
$\Lambda>0$:
\[
-\Delta_{S^{2k-1}}g=\Lambda g\quad\text{in }U,
\qquad
g=0\quad\text{on }\partial U.
\]
For a sufficiently large integer $q$, on $\mathcal C_U=\{v=t\omega:0<t<t_0,\ \omega\in U\}$, define
\[
p=2q-2k+2,\qquad
\phi(t)=t^{-q}\left[1-\left(\frac{t}{t_0}\right)^p\right], \qquad 
W(t,\omega)=\bigl(\phi(t)g(\omega)\bigr)^4.
\]
Set
\[
I_F
:=
\int_{\mathcal C_U}
W\sum_{j=1}^k\kappa_j|B_{3j}|^2\,dv,
\qquad
I_h
:=
\int_{\mathcal C_U}
W\sum_{j=1}^k\kappa_j
\bigl(|B_{1j}|^2+|B_{2j}|^2\bigr)\,dv.
\]

\begin{proposition}\label{prop.weighted.estimates}
Under Assumption~\ref{assumption.taylor.series.descend},
after decreasing $t_0$ if necessary, for every sufficiently
large integer $q$, the integrals $I_F$ and $I_h$ are finite.
Moreover:
\begin{enumerate}[(i)]
\item
If Assumption~\ref{assumption.area.minimality} also holds, then
\[
I_F\le3I_h.
\]

\item
We have
\[
I_h\le C\delta_r^2I_F,
\]
where $C$ is independent of $q$ and $r$.
\end{enumerate}
Consequently, under both assumptions, $I_F=I_h=0$ for
sufficiently small $r$.
\end{proposition}
We first establish infinite-order decay of $\mathcal D$ at $v=0$, which ensures that
the weighted integrals are finite. We then prove (i) in Section~\ref{sec:first-estimate} and
(ii) in Sections~\ref{sec:cut-construction}--\ref{sec:second-estimate}.

\subsection{Infinite-order decay of $\mathcal D$ at the origin}
\begin{lemma}\label{lem.infinite.order.decay}
Under Assumption~\ref{assumption.taylor.series.descend},
for every integer $M\ge0$,
\[
|\mathcal D(t\omega)|
+
|\nabla\mathcal D(t\omega)|
+
\sum_{j=1}^k|B_j(t\omega)|
=
O(t^M)
\qquad\text{as }t\to0,
\]
uniformly for $\omega\in\overline U$.
\end{lemma}\begin{proof}
Write $A=(A_0,\ldots,A_{m-2})\in\mathbb R^{m-1}$ and
\begin{equation}\label{eqn.Phi.A}
    \Phi_A(z)
=
\frac{z^m+\sum_{\ell=0}^{m-2}A_\ell z^\ell}
{1+\sum_{\ell=0}^{m-2}A_\ell z^{m-\ell}}.
\end{equation}
We regard $A$ as an independent parameter near zero
and take Taylor expansions at $A=0$.
By \eqref{eqn.phi.v.coefficients} and
Lemma~\ref{lem.blaschke.family},
\[
|A(v)|=O(\lambda^2),\qquad
|c_j(v)|=O(\lambda),\qquad
|s_j(v)|\asymp\lambda^{(m-2)/2},
\qquad \lambda=t^{1/m},
\]
uniformly for $\omega\in\overline U$.

We first show that $(Z_v)_z(c_j(v))$ vanishes to infinite order at $v=0$.
We work with one component of $(Z_v)_z(c_j(v))$ at a time.
Let $Q$ be one of the fixed holomorphic functions
$z^m+h_r(z), -i(z^m-h_r(z)), F_r(z)$
and let $u_v$ be the corresponding component of $Z_v$ so that  $u_v=\operatorname{Re}(Q\circ\rho_v)$ on $\partial D^+$.
For $A$ near zero, define the continuous map
$\rho_A:\partial D^+\to\partial D^+$ by the same formulas
as in \eqref{eqn.rho.v.on.[-1,1]} and
\eqref{eqn.rho.v.on.upper.semicircle}, so that
\[
\rho_A^m=\Phi_A,\qquad \rho_0(z)=z.
\]
These auxiliary maps need not be homeomorphisms.
Let $u_A$ be the harmonic extension of $\operatorname{Re}(Q\circ\rho_A)$.
In particular, $u_{A(v)}=u_v$.

The same argument as in the proof of
Lemma~\ref{lem.harmonic.filling.regularity} shows that
$u_A$ depends smoothly on $A$ near zero in
$W^{1,2}(D^+)$ and in
$C^1(\overline{D_\varepsilon^+})$ for a fixed
sufficiently small $\varepsilon>0$.
At $A=0$, uniqueness of harmonic extension gives
$u_0=\operatorname{Re} Q$.

By Assumption~\ref{assumption.taylor.series.descend},
for an integer $K$ to be chosen sufficiently large, we can
choose a polynomial $P$ and write
\[
Q(w)=P(w^m)+R(w)
\qquad\text{on }D^+,
\]
where Taylor's theorem gives
\[
|R^{(a)}(w)|\le C_K|w|^{K+1-a},
\qquad 0\le a\le K,
\]
near zero.
Linearity of harmonic extension gives
\[
u_A(z)=\operatorname{Re}P(\Phi_A(z))+U_A(z),
\]
where $U_A$ is the harmonic extension of
$\operatorname{Re}(R\circ\rho_A)$.
At $A=A(v)$,
\[
\partial_z\operatorname{Re}P(\Phi_v)(c_j(v))
=
\frac12P'(\Phi_v(c_j(v)))\Phi_v'(c_j(v))
=0.
\]
Consequently,
\begin{equation}\label{eqn.uA=UA}
(u_{A(v)})_z(c_j(v))
=
(U_{A(v)})_z(c_j(v)).
\end{equation}

We Taylor-expand $U_A$ in $A$ at zero, keeping $z$ fixed.
For any integer $L\ge0$, by smooth dependence on $A$ in $C^1(\overline {D_\varepsilon^+})$, we have
\begin{equation}\label{eqn.UAz.expansion}
(U_A)_z(z)
=
\sum_{|\beta|\le L}
\frac{A^\beta}{\beta!}
\left.\partial_A^\beta(U_A)_z(z)\right|_{A=0}
+O(|A|^{L+1}),
\end{equation}
uniformly for $z\in \overline {D_\varepsilon^+}$.
We next estimate the coefficients in this expansion.

At $A=0$, we have $U_0=\operatorname{Re} R$, so that $(U_0)_z=\frac12R'$. For $z\in\partial D^+\setminus\{0\}$, differentiating
$\rho_A(z)^m=\Phi_A(z)$ at $A=0$ using \eqref{eqn.Phi.A} gives
\[
\left.\partial_{A_\ell}\rho_A(z)\right|_{A=0}
=
\frac{z^\ell-z^{2m-\ell}}{mz^{m-1}}.
\]
Hence we get
\[
\left.
\partial_{A_\ell}\operatorname{Re} (R(\rho_A(z)))
\right|_{A=0}
=
\operatorname{Re} \left[
R'(z)\frac{z^\ell-z^{2m-\ell}}{mz^{m-1}}
\right].
\]
For $K$ sufficiently large, the vanishing of $R$ at zero
cancels the negative powers of $z$ in this expression.
The function inside the real part is therefore holomorphic
in $D^+$ and smooth up to zero. Since $\left.\partial_{A_\ell}U_A(z)\right|_{A=0}=\left.\partial_{A_\ell}\operatorname{Re} (R(\rho_A(z)))
\right|_{A=0}$ on $\partial D^+$, uniqueness of harmonic extension gives, for $z\in D^+$,
\[
\left.\partial_{A_\ell}U_A(z)\right|_{A=0}
=
\operatorname{Re} \left[
R'(z)\frac{z^\ell-z^{2m-\ell}}{mz^{m-1}}
\right].
\]

Applying the same argument to
$\left.\partial_A^\beta U_A(z)\right|_{A=0}$ for $\beta\in \N^{m-1}$
and then differentiating in $z$, we obtain, for $K$
sufficiently large,
\[
\left.\partial_A^\beta(U_A)_z(z)\right|_{A=0}
=
\sum_{b=1}^{|\beta|+1}
R^{(b)}(z)\frac{P_{\beta,b}(z)}{z^{d_{\beta,b}}},
\qquad z\in D^+,
\]
where $P_{\beta,b}$ are polynomials and $d_{\beta,b}$
are nonnegative integers.

Fix integers $N,L\ge0$. Choosing $K=K(N,L)$ sufficiently large, we get
\[
\left|
\left.\partial_A^\beta(U_A)_z(z)\right|_{A=0}
\right|
\le C_{N,L}|z|^N,
\qquad |\beta|\le L.
\]

Substituting $A=A(v)$ and $z=c_j(v)$ into \eqref{eqn.uA=UA} and \eqref{eqn.UAz.expansion}, we get
\[
|(u_{A(v)})_z(c_j(v))|
\le
C_{N,L}\bigl(|c_j(v)|^N+|A(v)|^{L+1}\bigr).
\]
Applying this to all three components of $Z_v$  yields
\[
|(Z_v)_z(c_j(v))|
\le C_{N,L}\bigl(\lambda^N+\lambda^{2L+2}\bigr).
\]
Therefore
\[
|B_j(v)|
\le
C_{N,L}\lambda^{-(m-2)/2}
\bigl(\lambda^N+\lambda^{2L+2}\bigr).
\]
Since $N$ and $L$ can be chosen arbitrarily large and
$t=\lambda^m$, this proves
\[
|B_j(t\omega)|=O(t^M)
\]
for every $M$, uniformly for $\omega\in\overline U$.

Equation \eqref{eqn.nabla.vj.D}
then gives the same infinite-order decay for
$\nabla\mathcal D$.
Moreover, $Z_{A(v)}\to Z_0=X_r$ in $W^{1,2}$ as $v\to 0$, so $\mathcal D(v)\to E(X_r)-A(X_r)=0$.
Using $\mathcal D(t\omega)
=
\int_0^t\nabla\mathcal D(s\omega)\cdot\omega\,ds$, we get the asserted decay of $\mathcal D$.
\end{proof}
\begin{proof}[Proof of the finiteness assertion in
Proposition~\ref{prop.weighted.estimates}]
By Lemma~\ref{lem.infinite.order.decay}, for every $M\ge0$, $|B_j(t\omega)|\le C_Mt^M$
uniformly for $\omega\in\overline U$ and small $t$.
Since $W\le Ct^{-4q}$, $\kappa_j\le C/t$, and
$dv=t^{2k-1}\,dt\,d\omega$, the contributions near zero
to both $I_F$ and $I_h$ are bounded by
\[
C_M\int_0^\varepsilon t^{2M+2k-2-4q}\,dt.
\]
For fixed $q$, choose $M$ so that
$2M+2k-2-4q>-1$. This integral is then finite.
Away from zero, the integrands are bounded. Thus $I_F,I_h<\infty$.
\end{proof}
\section{The estimate \texorpdfstring{$I_F\le3I_h$}{IF <= 3 Ih}}\label{sec:first-estimate}
\begin{lemma}\label{lem.differential.inequality}
On $\mathcal C$, we have
\begin{equation}\label{eqn.differential.inequality.Delta.D}
    0\le\Delta\mathcal D
\le\frac Ct|\nabla\mathcal D|
+32\pi\sum_{j=1}^k\kappa_j
\bigl(|B_{1j}|^2+|B_{2j}|^2\bigr).
\end{equation}
\end{lemma}

\begin{proof}
    
The triangle inequalities give
\[
0\le |B_j|^2-|B_j\cdot B_j|
\le2\bigl(|B_{1j}|^2+|B_{2j}|^2\bigr).
\]
The above inequalities and \eqref{eqn.Delta.D.Equation} give
\[
0\le\Delta \mathcal D
\le16\pi\sum_{j=1}^k\kappa_j|B_j\cdot B_j|
+32\pi\sum_{j=1}^k\kappa_j
\bigl(|B_{1j}|^2+|B_{2j}|^2\bigr).
\]
Equation \eqref{eqn.nabla.vj.D} gives
\[
|\nabla\mathcal D|^2
=4\sum_{j=1}^k|\nabla_{v_j}\mathcal D|^2
=16\pi^2\sum_{j=1}^k|B_j\cdot B_j|^2.
\]
Since $\kappa_j\asymp t^{-1}$, we get
\[
0\le\Delta \mathcal D
\le\frac Ct|\nabla\mathcal D|
+32\pi\sum_{j=1}^k\kappa_j
\bigl(|B_{1j}|^2+|B_{2j}|^2\bigr).\qedhere
\]
\end{proof}

To integrate the preceding differential inequality against $W$,
we first record the properties of the weight $W$ needed for
Green's identity and the gradient estimate.
Direct differentiation gives
\begin{equation}\label{eqn.delta.W}
\Delta W
=
4\bigl[q(q-2k+2)-\Lambda\bigr]\frac{W}{t^2}
+12W\left[
\left(\frac{\phi'}{\phi}\right)^2
+\frac{|\nabla_{S^{2k-1}}g|^2}{t^2g^2}
\right]>0.
\end{equation}
for sufficiently large $q$.
Both $W$ and its normal derivative vanish where $t=t_0$
and where $\omega\in\partial U$ with $0<t<t_0$.

\begin{lemma}\label{lem.weighted.gradient.estimate}
Under Assumptions~\ref{assumption.area.minimality}
and~\ref{assumption.taylor.series.descend}, there exist
constants $q_0\ge1$ and $C>0$, depending only on $k$ and $U$,
such that for every integer $q\ge q_0$,
\[
\int_{\mathcal C_U}\frac Wt|\nabla\mathcal D|\,dv
\le\frac Cq
\int_{\mathcal C_U}\mathcal D\,\Delta W\,dv.
\]
\end{lemma}
\begin{proof}
    Since $\mathcal D$ is nonnegative and subharmonic, for any
$B_{4\ell}\subset\mathcal C_U$, we have
\begin{equation}\label{eqn.local.gradient.estimate}
\begin{aligned}
\int_{B_\ell}|\nabla\mathcal D|\,dv
&\le |B_\ell|^{1/2}
\left(\int_{B_\ell}|\nabla\mathcal D|^2\,dv\right)^{1/2}\\
&\le C\ell^{k-1}
\left(\int_{B_{2\ell}}\mathcal D^2\,dv\right)^{1/2}\\
&\le C\ell^{k-1}
\left(\sup_{B_{2\ell}}\mathcal D
\int_{B_{2\ell}}\mathcal D\,dv\right)^{1/2}\\
&\le \frac C\ell\int_{B_{4\ell}}\mathcal D\,dv.
\end{aligned}
\end{equation}
Here, the inequalities follow from the Cauchy--Schwarz
inequality, the Caccioppoli inequality, $\mathcal D\ge0$ and  the local boundedness estimate obtained by Moser iteration
\cite[Theorem~8.17]{GilbargTrudinger2001}.

For $v=t\omega\in\mathcal C_U$, write
\[
\delta(\omega)
=\operatorname{dist}_{S^{2k-1}}(\omega,\partial U).
\]
Since $U$ is a small spherical cap, elementary geometry gives
\[
\operatorname{dist}(v,\partial\mathcal C_U)
=
\min\{t,t_0-t,t\sin \delta(\omega)\}\ge \min\{t,t_0-t,\frac{2}{\pi}t \delta(\omega)\}.
\]
For $v\in \mathcal C_U$ we define
\[
\ell(v)=\varepsilon
\min\left\{\frac tq,t_0-t,t\delta(\omega)\right\}.
\]
We choose $\varepsilon>0$ sufficiently small so that $B(v,4\ell(v))\subset\mathcal C_U$.
Choose a maximal pairwise disjoint family $\{B(v_i,\ell(v_i)/5)\}$.
Then the balls $B_i=B(v_i,\ell(v_i))$ cover $\mathcal C_U$,
and $4B_i=B(v_i,4\ell(v_i))\subset\mathcal C_U$.
Write $t_i=|v_i|$, $\delta_i=\delta(\omega_i)$,
$\ell_i=\ell(v_i)$, and $W_i=W(v_i)$.
For $v=t\omega\in4B_i$,
\[
|t-t_i|\le4\ell_i\le4\varepsilon t_i/q.
\]
Similarly,
\[
|(t_0-t)-(t_0-t_i)|\le4\varepsilon(t_0-t_i),
\qquad
|\delta(\omega)-\delta_i|\le C\varepsilon\delta_i.
\]
For sufficiently small $\varepsilon$, it follows that
\[
t\asymp t_i,\qquad
t_0-t\asymp t_0-t_i,\qquad
t\delta(\omega)\asymp t_i\delta_i.
\]

By the Hopf boundary lemma \cite[Lemma~3.4]{GilbargTrudinger2001}, we have $g(\omega)\asymp\delta(\omega)$ near
$\partial U$. Since both functions are positive away from
$\partial U$, we have $g(\omega)\asymp\delta(\omega)$ on $U$.
Together with $W=(\phi g)^4$ and the explicit formula
for $\phi$, this gives
\[
|\nabla\log W|
\le C\left(
\frac qt+\frac1{t_0-t}+\frac1{t\delta(\omega)}
\right).
\]
On $4B_i$, the right-hand side is bounded by
$C\varepsilon/\ell_i$. Integrating along the segment from $v_i$
to $v$ therefore gives
\[
|\log W(v)-\log W_i|\le C\varepsilon,
\]
and hence $W(v)\asymp W_i$, uniformly in $q$.

Finally, the formula \eqref{eqn.delta.W} for $\Delta W$ gives
\[
\Delta W\asymp
W\left(
\frac{q^2}{t^2}
+\frac1{(t_0-t)^2}
+\frac1{t^2\delta(\omega)^2}
\right).
\]
Indeed,
\[
\left|\frac{\phi'}{\phi}\right|
=
\frac qt+
\frac{p\,t^{p-1}}{t_0^p-t^p}
\asymp\frac qt+\frac1{t_0-t}.
\]
Moreover, $g\asymp\delta$ on $U$, and the Hopf boundary lemma
gives $|\nabla_{S^{2k-1}}g|\asymp1$ near $\partial U$. Thus
\[
\frac{|\nabla_{S^{2k-1}}g|^2}{t^2g^2}
\asymp\frac1{t^2\delta^2}
\]
near $\partial U$. Away from $\partial U$, this quotient
is bounded by $C/t^2$ and is therefore controlled by $q^2/t^2$.

The definition of $\ell_i$ and the preceding comparisons now yield
\begin{equation}\label{eqn.weight.comparison}
    W\asymp W_i,\qquad
t\asymp t_i,\qquad
\Delta W\asymp\frac{W_i}{\ell_i^2}
\quad\text{on }4B_i.
\end{equation}
The comparison constants are independent of $q$.

If $4B_i\cap4B_j\ne\varnothing$, then
\[
|v_i-v_j|\le4(\ell_i+\ell_j),
\qquad
|\ell_i-\ell_j|
\le4\operatorname{Lip}(\ell)(\ell_i+\ell_j).
\]
Choose $\varepsilon$ so that $\operatorname{Lip}(\ell)\le1/12$.
Then $\ell_i/2\le\ell_j\le2\ell_i$. Fix $v\in4B_{i_0}$. For all $i$ with $v\in4B_i$, the disjoint
balls $B(v_i,\ell_i/5)$ have radii at least $\ell_{i_0}/10$
and lie in $B(v,9\ell_{i_0})$. Volume comparison gives
\[
\sum_i\mathbf1_{4B_i}\le90^{2k}=:N
\quad\text{on }\mathcal C_U.
\]

On each $4B_i$, \eqref{eqn.local.gradient.estimate} and \eqref{eqn.weight.comparison} give
\[
\begin{aligned}
\int_{B_i}\frac Wt|\nabla\mathcal D|\,dv
&\le\frac{CW_i}{t_i\ell_i}
\int_{4B_i}\mathcal D\,dv\le\frac Cq
\int_{4B_i}\mathcal D\,\Delta W\,dv,
\end{aligned}
\]
where we used $\ell_i/t_i\le C/q$.
Since the $B_i$ cover $\mathcal C_U$ and each point belongs
to at most $N$ of the balls $4B_i$, it follows that
\[
\begin{aligned}
\int_{\mathcal C_U}\frac Wt|\nabla\mathcal D|\,dv
&\le\sum_i\int_{B_i}\frac Wt|\nabla\mathcal D|\,dv\\
&\le\frac Cq\sum_i
\int_{4B_i}\mathcal D\,\Delta W\,dv\\
&=\frac Cq\int_{\mathcal C_U}
\mathcal D\,\Delta W\sum_i\mathbf1_{4B_i}\,dv\\
&\le\frac{CN}{q}
\int_{\mathcal C_U}\mathcal D\,\Delta W\,dv.
\end{aligned}
\]
Absorbing $N$ into $C$, we obtain
\[
\int_{\mathcal C_U}\frac Wt|\nabla\mathcal D|\,dv
\le\frac Cq
\int_{\mathcal C_U}\mathcal D\,\Delta W\,dv.\qedhere
\]
\end{proof}

\begin{proof}[Proof of Proposition~{\ref{prop.weighted.estimates}}(i)]
For $0<\varepsilon<t_0$, set $\mathcal C_{U,\varepsilon}
=\{t\omega:\varepsilon<t<t_0,\ \omega\in U\}$.
Since $W$ and its normal derivative vanish on $t=t_0$
and on $\omega\in\partial U$, Green's identity gives
\begin{equation}\label{eqn.green.identity.before.limit}
\int_{\mathcal C_{U,\varepsilon}}
\bigl(W\Delta\mathcal D-\mathcal D\Delta W\bigr)\,dv
=
\varepsilon^{2k-1}\int_U
\left(
\mathcal D\,\frac{dW}{dt}
-W\,\frac{d\mathcal D}{dt}
\right)_{t=\varepsilon}\,d\omega.
\end{equation}

By Lemma~\ref{lem.infinite.order.decay}, $|\mathcal D(t\omega)|+|\nabla\mathcal D(t\omega)|=O(t^M)$ holds uniformly for $\omega\in\overline U$.
Since $W=O(t^{-4q})$ and $\left|\frac{dW}{dt}\right|=O(t^{-4q-1})$,
the right-hand side of \eqref{eqn.green.identity.before.limit} is $O\!\left(\varepsilon^{M+2k-4q-2}\right)$.
For fixed $q$, taking $M$ sufficiently large and letting
$\varepsilon\to0$ therefore gives
\begin{equation}\label{eqn.green.identity.after.limit}
    \int_{\mathcal C_U}W\Delta\mathcal D\,dv
=
\int_{\mathcal C_U}\mathcal D\,\Delta W\,dv.
\end{equation}

Multiplying \eqref{eqn.differential.inequality.Delta.D} by $W$
and using Lemma~\ref{lem.weighted.gradient.estimate}, we obtain
\[
\begin{aligned}
\int_{\mathcal C_U}W\Delta\mathcal D\,dv
&\le
C\int_{\mathcal C_U}\frac Wt|\nabla\mathcal D|\,dv+
32\pi\int_{\mathcal C_U}W\sum_{j=1}^k\kappa_j
\bigl(|B_{1j}|^2+|B_{2j}|^2\bigr)\,dv\\
&\le
\frac Cq\int_{\mathcal C_U}\mathcal D\,\Delta W\,dv+
32\pi\int_{\mathcal C_U}W\sum_{j=1}^k\kappa_j
\bigl(|B_{1j}|^2+|B_{2j}|^2\bigr)\,dv.
\end{aligned}
\]
Choose $q$ sufficiently large that $C/q\le1/2$.
Equation \eqref{eqn.green.identity.after.limit} gives
\[
\int_{\mathcal C_U}W\Delta\mathcal D\,dv
\le
64\pi\int_{\mathcal C_U}W\sum_{j=1}^k\kappa_j
\bigl(|B_{1j}|^2+|B_{2j}|^2\bigr)\,dv.
\]
Substituting the formula \eqref{eqn.Delta.D.Equation} for $\Delta\mathcal D$ and collecting terms gives
\[
\int_{\mathcal C_U}W\sum_{j=1}^k\kappa_j|B_{3j}|^2\,dv
\le
3\int_{\mathcal C_U}W\sum_{j=1}^k\kappa_j
\bigl(|B_{1j}|^2+|B_{2j}|^2\bigr)\,dv.
\]
Thus we get $I_F\le 3I_h$.
\end{proof}

\section{Construction of the branch cuts}\label{sec:cut-construction}
We now turn to the estimate $I_h\le C\delta_r^2I_F$.
We first construct branch cuts in $D^+$. In
Section~\ref{sec:cut-representation}, we express $B_j$
as integral transforms of the derivatives of the jumps
across these cuts. We estimate these transforms in
Section~\ref{sec:cut-operator-estimates} and complete
the proof in Section~\ref{sec:second-estimate}.

Recall from Lemma~\ref{lem.blaschke.family}(iii) that $\widehat r_0(v)$ is the real zero of $\Phi_v$, and
$\widehat r_1(v),\ldots,\widehat r_k(v)$ are its zeros in $D^+$.
For each $\ell=1,\ldots,k$, let
\[
\Gamma_\ell(v)=[0,v_\ell]
\]
be the line segment in $\mathbb C$ oriented from $0$ to $v_\ell$.
\begin{lemma}\label{lem.selection.of.cuts}
After shrinking $\mathcal U$ and decreasing $t_0$ if necessary,
for each $v\in\mathcal C$ and $\ell=1,\ldots,k$, there are
continuous curves
\[
z_{\ell,1}(\,\cdot\,;v),\,
z_{\ell,2}(\,\cdot\,;v):
\Gamma_\ell(v)\to\overline{D^+}
\]
satisfying
\[
\Phi_v(z_{\ell,a}(\xi;v))=\xi,
\qquad a=1,2,
\]
with endpoints
\[
\begin{aligned}
z_{\ell,1}(0;v)&=\widehat r_{\ell-1}(v),&
z_{\ell,1}(v_\ell;v)&=c_\ell(v),\\
z_{\ell,2}(0;v)&=\widehat r_\ell(v),&
z_{\ell,2}(v_\ell;v)&=c_\ell(v).
\end{aligned}
\]
Each curve is mapped homeomorphically onto $\Gamma_\ell(v)$
by $\Phi_v$. Together, these curves form a simple arc
\[
\mathcal T_v
=
\bigcup_{\ell=1}^k\bigcup_{a=1}^2
z_{\ell,a}(\Gamma_\ell(v);v),
\]
with no self-intersections, joining $\widehat r_0(v)$
to $\widehat r_k(v)$ through
$c_1(v),\widehat r_1(v),\ldots,c_k(v)$ in this order.
The arc lies in $D^+$ except at $\widehat r_0(v)$.
There is a holomorphic function $\chi_v$ on
$D^+\setminus\mathcal T_v$ satisfying
\begin{equation}\label{eqn.chi.v}
\chi_v^m=\Phi_v
\quad\text{in }D^+\setminus\mathcal T_v,
\qquad
\chi_v=\rho_v
\quad\text{on }\partial D^+\setminus\{\widehat r_0(v)\}.
\end{equation}
\end{lemma}
\begin{figure}[ht]
\centering
\resizebox{\textwidth}{!}{%
\begin{tikzpicture}[
    scale=1.05,
    zero/.style={circle,fill=black,inner sep=1.8pt},
    critical/.style={
        circle,draw=blue!70!black,fill=white,
        line width=.8pt,inner sep=2pt
    },
    cut/.style={blue!70!black,thick}
]
\draw[thick] (-3,0) -- (3,0)
    arc[start angle=0,end angle=180,radius=3];
\node[below] at (-3,0) {$-1$};
\node[below] at (3,0) {$1$};
\node at (2,1.4) {$D^+$};

\coordinate (r0) at (0.12,0);
\coordinate (c1) at (-0.06,0.60);
\coordinate (r1) at (0.08,1.20);
\coordinate (c2) at (-0.08,1.80);
\coordinate (r2) at (0.04,2.35);

\draw[cut] (r0)
    .. controls (0.10,0.22) and (-0.04,0.40) .. (c1)
    node[midway,left=5pt] {$z_{1,1}$};
\draw[cut] (c1)
    .. controls (-0.08,0.80) and (0.06,1.00) .. (r1)
    node[midway,left=5pt] {$z_{1,2}$};
\draw[cut] (r1)
    .. controls (0.10,1.40) and (-0.06,1.60) .. (c2)
    node[midway,left=5pt] {$z_{2,1}$};
\draw[cut] (c2)
    .. controls (-0.10,2.00) and (0.02,2.18) .. (r2)
    node[midway,left=5pt] {$z_{2,2}$};

\node[zero,label=below:{$\widehat r_0(v)$}] at (r0) {};
\node[zero,label=right:{$\widehat r_1(v)$}] at (r1) {};
\node[zero,label=right:{$\widehat r_2(v)$}] at (r2) {};
\node[critical,label=right:{$c_1(v)$}] at (c1) {};
\node[critical,label=right:{$c_2(v)$}] at (c2) {};

\draw[->,thick] (3.3,1.35) -- (4.9,1.35)
    node[midway,above] {$\Phi_v$};

\coordinate (O) at (6.5,1.20);
\coordinate (v1) at (6.85,2.75);
\coordinate (v2) at (6.65,-0.45);

\draw[cut,->] (O) -- (v1)
    node[midway,right=5pt] {$\Gamma_1(v)$};
\draw[cut,->] (O) -- (v2)
    node[midway,right=5pt] {$\Gamma_2(v)$};

\node[zero,label=left:{$0$}] at (O) {};
\node[critical,label=above:{$v_1$}] at (v1) {};
\node[critical,label=below:{$v_2$}] at (v2) {};
\node at (7.6,1.4) {$\mathbb C$};

\end{tikzpicture}%
}
\caption{The cut $\mathcal T_v$ and its image under $\Phi_v$
for $k=2$, shown schematically. Each curve $z_{\ell,a}$
maps homeomorphically onto $\Gamma_\ell(v)=[0,v_\ell]$.
The zeros map to $0$, and $c_\ell(v)$ maps to $v_\ell$.}
\label{fig.selected.cut}
\end{figure}
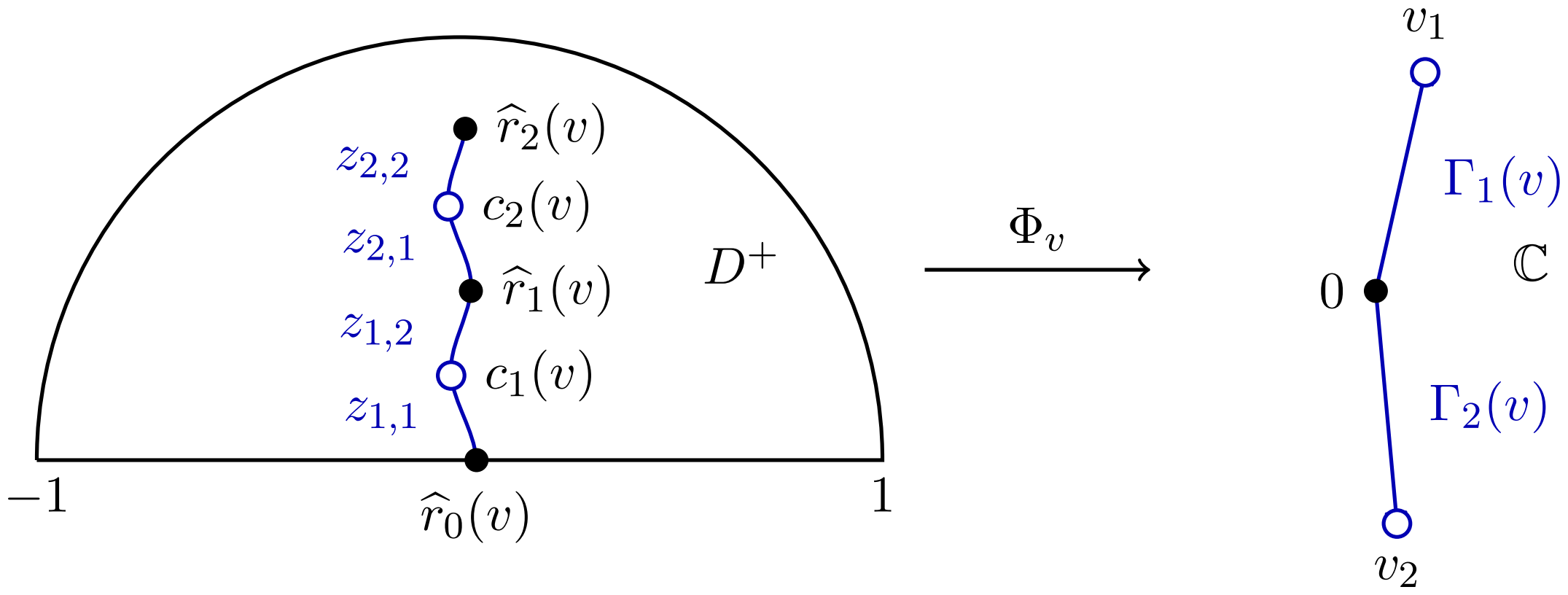

\begin{proof}
\noindent\textbf{Step 1. Construction of the cuts $\mathcal T_v$.}
We first describe the cuts for the seed polynomial $P_*$.
The real polynomial $Q(y)=P_*(iy)/i$ has consecutive zeros $b_{\ell-1},b_\ell$ and exactly one
critical point $a_\ell$ between them. It is strictly monotone
on each of
$[b_{\ell-1},a_\ell]$, $[a_\ell,b_\ell]$.
Thus $P_*$ maps each of the segments $[ib_{\ell-1},ia_\ell]$, $[ia_\ell,ib_\ell]$
homeomorphically onto $[0,P_*(ia_\ell)]$. Their union over $\ell$ is the simple arc $[0,ib_k]$.

We now perturb this picture in the scaled coordinates.
The maps
$\mathcal B_{\lambda,\alpha(\lambda,\omega)}$
are close to $P_*$ when $\lambda$ is small and $\omega$
is near $\omega_*$. Parametrize $[0,\omega_\ell]$ by $s\omega_\ell$,
$0\le s\le1$. Fix $0\le s_0<1$, and let $\zeta_{0,1}$ and $\zeta_{0,2}$
be the two distinct points in $[ib_{\ell-1},ib_\ell]$
satisfying
\[
P_*(\zeta_{0,a})=s_0\omega_{*,\ell},
\qquad a=1,2.
\]
Consider the equation
\begin{equation}\label{eqn.B.lambda.alpha=s.omega}
\mathcal B_{\lambda,\alpha(\lambda,\omega)}(\zeta)
=s\omega_\ell.
\end{equation}
At $(\lambda,\omega,s,\zeta)
=(0,\omega_*,s_0,\zeta_{0,a})$, the derivative with respect
to $\zeta$ is $P_*'(\zeta_{0,a})\ne0$.
The implicit function theorem therefore gives an interval
$I_{s_0}$ containing $s_0$ and a neighborhood of
$(0,\omega_*)$ such that, for each $a=1,2$,
\eqref{eqn.B.lambda.alpha=s.omega} has a unique solution
$\zeta_a(s;\lambda,\omega)$ near $\zeta_{0,a}$,
depending smoothly on $(\lambda,\omega,s)$ for
$s\in I_{s_0}$. For any $0<\eta<1$, finitely many intervals $I_{s_0}$
cover $[0,1-\eta]$. The local solutions agree on overlaps
by uniqueness. After restricting to a common neighborhood
of $(0,\omega_*)$, they define two solutions
\[
\zeta_a(s;\lambda,\omega),
\qquad 0\le s\le1-\eta,\quad a=1,2.
\]

Near the simple critical point
$\gamma_\ell(\lambda,\alpha(\lambda,\omega))$,
there is a local holomorphic coordinate $H$, depending
smoothly on $(\lambda,\omega)$, such that
\begin{equation}\label{eqn.local.quadratic.coordinate}
    H\bigl(\gamma_\ell(\lambda,\alpha(\lambda,\omega))\bigr)=0,
\qquad
\mathcal B_{\lambda,\alpha(\lambda,\omega)}(\zeta)
=\omega_\ell+H(\zeta)^2.
\end{equation}
By continuity, we may choose $\eta>0$ sufficiently small
and then restrict to $\lambda>0$ sufficiently small and
$\omega$ sufficiently close to $\omega_*$ so that both
$\zeta_a(1-\eta;\lambda,\omega)$ lie in the domain of $H$
and $\pm\sqrt{(s-1)\omega_\ell}$ lie in its range for every
$1-\eta\le s\le1$. By \eqref{eqn.B.lambda.alpha=s.omega}, they satisfy
\[
H\bigl(\zeta_a(1-\eta;\lambda,\omega)\bigr)^2
=-\eta\omega_\ell.
\]
Since $\zeta_1(1-\eta;\lambda,\omega)$ and
$\zeta_2(1-\eta;\lambda,\omega)$ are distinct and $H$
is injective, we have
$H(\zeta_1(1-\eta;\lambda,\omega))
=-H(\zeta_2(1-\eta;\lambda,\omega))$.
Choosing the sign of $\pm\sqrt{(s-1)\omega_\ell}$ for each $a$ to agree at $s=1-\eta$,
we extend $\zeta_a$ by
\begin{equation}\label{eqn.zeta.square.root.parametrization}
    \zeta_a(s;\lambda,\omega)
=H^{-1}\!\left(\pm\sqrt{(s-1)\omega_\ell}\right),
\qquad 1-\eta\le s\le1.
\end{equation}
This defines both curves on $[0,1]$, with
\[
\zeta_1(1;\lambda,\omega)
=\zeta_2(1;\lambda,\omega)
=\gamma_\ell(\lambda,\alpha(\lambda,\omega)).
\]
For $v=\lambda^m\omega$, define
\begin{equation}\label{eqn.relation.z.zeta}
z_{\ell,a}(sv_\ell;v)
=\lambda\zeta_a(s;\lambda,\omega),
\qquad 0\le s\le1,\quad a=1,2.    
\end{equation}
In particular,
\[
z_{\ell,1}(v_\ell;v)
=z_{\ell,2}(v_\ell;v)=c_\ell(v).
\]
\noindent\textbf{Step 2. $\mathcal T_v$ is a simple arc contained in $D^+$
except at $\widehat r_0(v)$.}
We now show that $\mathcal T_v$ is a simple arc, that is,
it has no self-intersections. Set
$I_\ell=[ib_{\ell-1},ib_\ell]$. The two curves
$\zeta_{\ell,1}$ and $\zeta_{\ell,2}$ together form
a perturbation of $I_\ell$.

If $s\ne s'$, then
$\zeta_a(s;\lambda,\omega)\ne\zeta_b(s';\lambda,\omega)$
for any $a,b\in\{1,2\}$, since their images under
$\mathcal B_{\lambda,\alpha(\lambda,\omega)}$ are
$s\omega_\ell$ and $s'\omega_\ell$, respectively,
and $\omega_\ell\ne0$. For each $\ell$, the points $\zeta_{\ell,1}(s;\lambda,\omega)$ and
$\zeta_{\ell,2}(s;\lambda,\omega)$ are distinct for $0\le s\le1-\eta$
by their construction. For $1-\eta\le s<1$, we have
$H(\zeta_1(s;\lambda,\omega))
=-H(\zeta_2(s;\lambda,\omega))\ne0$,
so the two curves remain distinct and meet only at $s=1$. Thus each pair $\zeta_{\ell,1}$ and $\zeta_{\ell,2}$ forms a simple arc.

If $|\ell-j|>1$, the segments $I_\ell$ and $I_j$
have positive distance, so their perturbed arcs remain
disjoint. 

The curve $\zeta_{\ell,1}$ is a perturbation of
$[ib_{\ell-1},ia_\ell]$, which is disjoint from
$I_{\ell+1}$, while $\zeta_{\ell+1,2}$ is a perturbation
of $[ia_{\ell+1},ib_{\ell+1}]$, which is disjoint from
$I_\ell$. These compact segments have positive separation,
so the corresponding curves remain disjoint under
sufficiently small perturbations. Thus only
$\zeta_{\ell,2}$ and $\zeta_{\ell+1,1}$ can intersect.

If
$\zeta_{\ell,2}(s;\lambda,\omega)
=\zeta_{\ell+1,1}(s';\lambda,\omega)$
for some $s,s'\in[0,1]$, then
\begin{equation}\label{eqn.consecutive.arcs.intersection}
s\omega_\ell
=
\mathcal B_{\lambda,\alpha(\lambda,\omega)}
\bigl(\zeta_{\ell,2}(s;\lambda,\omega)\bigr)
=
\mathcal B_{\lambda,\alpha(\lambda,\omega)}
\bigl(\zeta_{\ell+1,1}(s';\lambda,\omega)\bigr)
=
s'\omega_{\ell+1}.
\end{equation}Since
\[
\omega_{*,\ell}=P_*(ia_\ell)
=ia_\ell\prod_{j=1}^k(b_j^2-a_\ell^2),
\]
and exactly $\ell-1$ factors are negative,
$\omega_{*,\ell}$ and $\omega_{*,\ell+1}$ lie on opposite
imaginary rays. Thus $\omega_\ell$ and $\omega_{\ell+1}$
remain on different rays for $\omega$ sufficiently close
to $\omega_*$. Thus \eqref{eqn.consecutive.arcs.intersection} forces $s=s'=0$. Since $P_*'(ib_\ell)\ne0$, the inverse function theorem
gives a disk about $ib_\ell$ on which
$\mathcal B_{\lambda,\alpha(\lambda,\omega)}$ is injective
for sufficiently small perturbations. Thus consecutive
arcs meet only at their common zero.

Scaling by $\lambda>0$ preserves these intersection
properties. Therefore $\mathcal T_v$ is a simple arc.

We also show that $\mathcal T_v$ lies in $D^+$ except
at $\widehat r_0(v)$. Differentiating the identity
\[
\mathcal B_{\lambda,\alpha(\lambda,\omega)}
(\zeta_{1,1}(s;\lambda,\omega))=s\omega_1
\]
at $s=0$ gives
\[
\left.\frac{d}{ds}\zeta_{1,1}(s;\lambda,\omega)\right|_{s=0}
=
\frac{\omega_1}{
\mathcal B_{\lambda,\alpha(\lambda,\omega)}'
(\zeta_{1,1}(0;\lambda,\omega))}.
\]
Since $P_*'(0)>0$ and $\operatorname{Im}\omega_{*,1}>0$,
this derivative has positive imaginary part for sufficiently
small perturbations. Thus $\zeta_{1,1}$ enters the upper
half-plane from its real endpoint. Away from $s=0$, $\zeta_{1,1}$ remains in the upper
half-plane by continuity from $[0,ia_1]\subset I_1$.
All other curves remain there by continuity from their
corresponding segments. Scaling by
$\lambda>0$ preserves this property, and decreasing $t_0$
places $\mathcal T_v$ inside the unit disk.

\noindent\textbf{Step 3. Construction of $\chi_v$.}
The domain $D^+\setminus\mathcal T_v$ is simply connected
and contains no zero of $\Phi_v$. Hence $\Phi_v$ admits
a holomorphic $m$-th root $\chi_v$ there. Choose the root
that agrees with $\rho_v$ on the diameter to the right
of $\widehat r_0(v)$. Continuation along the connected
boundary
$\partial D^+\setminus\{\widehat r_0(v)\}$
then gives agreement with $\rho_v$ throughout that boundary.
\end{proof}
\begin{definition}[One-sided limits along the cut]
\label{def.cut.side.limits}
Orient $\mathcal T_v$ from $\widehat r_0(v)$ to
$\widehat r_k(v)$. For $a=1,2$ and
$\xi\in\Gamma_\ell(v)\setminus\{0\}$, define
\[
w_{\ell,a,+}(\xi)
:=
\lim_{\substack{z\to z_{\ell,a}(\xi;v)\\
z\text{ on the left of }\mathcal T_v}}\chi_v(z),
\qquad
w_{\ell,a,-}(\xi)
:=
\lim_{\substack{z\to z_{\ell,a}(\xi;v)\\
z\text{ on the right of }\mathcal T_v}}\chi_v(z),
\]
where both limits are taken within $D^+\setminus\mathcal T_v$.
At $\xi=0$, set $w_{\ell,a,\pm}(0)=0$. These limits depend on $v$ and are more fully denoted by
$w_{\ell,a,\pm}(\xi;v)$.
We suppress this dependence unless it needs to be explicit.

We write
\[
w_{\ell,\pm}(\xi):=w_{\ell,a,\pm}(\xi),
\qquad \xi\in\Gamma_\ell(v),\quad a=1,2.
\]
Lemma~\ref{lem.cut.side.limits}(i) below shows that
the one-sided limits exist and that this definition is
independent of the choice of $a$.
\end{definition}
\begin{lemma}\label{lem.cut.side.limits}
For each $\ell=1,\ldots,k$ and $\xi\in\Gamma_\ell(v)$,
the following hold.
\begin{enumerate}[(i)]
\item If $\xi\ne0$, the one-sided limits in
Definition~\ref{def.cut.side.limits} exist and satisfy
\[
w_{\ell,1,+}(\xi)=w_{\ell,2,+}(\xi),
\qquad
w_{\ell,1,-}(\xi)=w_{\ell,2,-}(\xi).
\]

\item The functions $w_{\ell,\pm}$ are continuous on
$\Gamma_\ell(v)$ and satisfy
\begin{equation}\label{eqn.wm=xi}
    w_{\ell,\pm}(\xi)^m=\xi.
\end{equation}
For fixed $\omega\in\mathcal U$ and $s>0$,
$w_{\ell,\pm}(s\omega_\ell;t\omega)$ is independent of
$t\in(s,t_0)$.

\item We have
\[
w_{\ell,+}(\xi)
=e^{2\pi i(k-\ell+1)/m}w_{\ell,-}(\xi).
\]
\item After shrinking $\mathcal U$ and decreasing $t_0$
if necessary, there exists $\theta_0>0$ such that
\begin{equation}\label{eqn.w.pm.argument.bound}
\theta_0\le\arg w_{\ell,\pm}(\xi)\le\pi-\theta_0
\qquad
\text{for }\xi\in\Gamma_\ell(v)\setminus\{0\}.
\end{equation}
Moreover,
\[
\chi_v(D^+\setminus\mathcal T_v)\subset D^+.
\]
\end{enumerate}
\end{lemma}

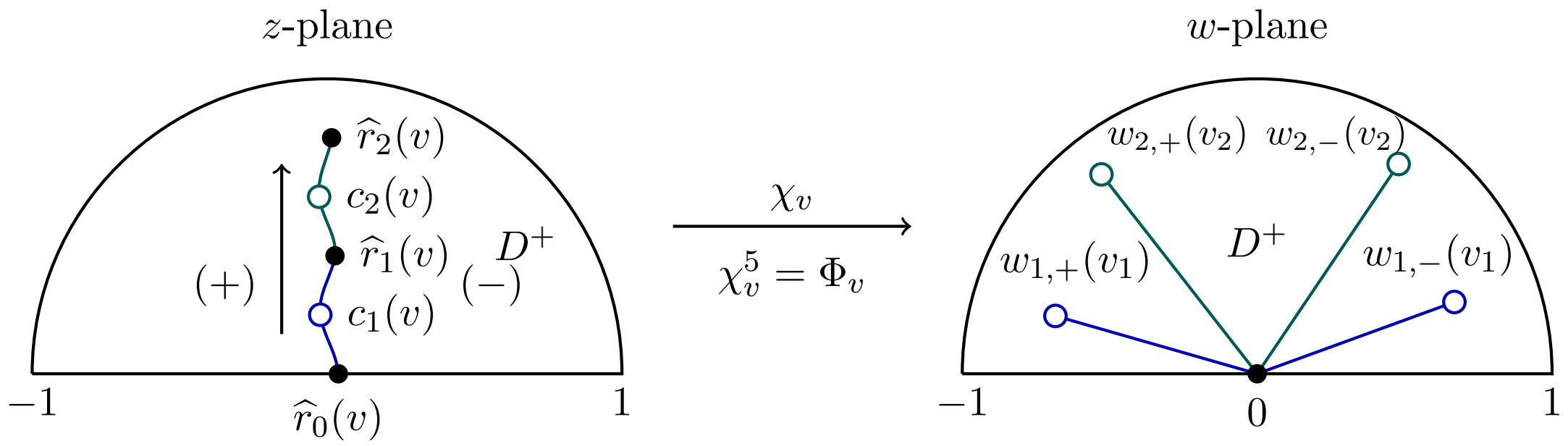
\begin{figure}[ht]
\centering
\resizebox{\textwidth}{!}{%
\begin{tikzpicture}[
    scale=1.05,
    zero/.style={circle,fill=black,inner sep=1.8pt},
    critical/.style={circle,draw=blue!70!black,fill=white,
        line width=.8pt,inner sep=2pt},
    cut/.style={blue!70!black,thick},
    uppercut/.style={teal!70!black,thick}
]
\draw[thick] (-2.6,0) -- (2.6,0)
    arc[start angle=0,end angle=180,radius=2.6];
\node[below] at (-2.6,0) {$-1$};
\node[below] at (2.6,0) {$1$};
\node at (1.75,1.15) {$D^+$};
\node at (0,3.05) {$z$-plane};
\coordinate (r0) at (0.10,0);
\coordinate (c1) at (-0.06,0.52);
\coordinate (r1) at (0.07,1.04);
\coordinate (c2) at (-0.07,1.56);
\coordinate (r2) at (0.04,2.08);
\draw[cut] (r0)
    .. controls (0.08,0.20) and (-0.04,0.35) .. (c1)
    .. controls (-0.08,0.72) and (0.05,0.88) .. (r1);
\draw[uppercut] (r1)
    .. controls (0.09,1.22) and (-0.05,1.38) .. (c2)
    .. controls (-0.09,1.76) and (0.02,1.92) .. (r2);
\draw[->,thick] (-0.40,0.35) -- (-0.40,1.85);
\node at (-0.90,0.78) {$(+)$};
\node at (1.45,0.78) {$(-)$};
\node[zero,label=below:{$\widehat r_0(v)$}] at (r0) {};
\node[critical,label=right:{$c_1(v)$}] at (c1) {};
\node[zero,label=right:{$\widehat r_1(v)$}] at (r1) {};
\node[critical,draw=teal!70!black,label=right:{$c_2(v)$}] at (c2) {};
\node[zero,label=right:{$\widehat r_2(v)$}] at (r2) {};
\draw[->,thick] (3.05,1.30) -- (5.15,1.30)
    node[midway,above] {$\chi_v$};
\node at (4.10,0.88) {$\chi_v^5=\Phi_v$};
\begin{scope}[xshift=8.2cm]
\draw[thick] (-2.6,0) -- (2.6,0)
    arc[start angle=0,end angle=180,radius=2.6];
\node[below] at (-2.6,0) {$-1$};
\node[below] at (2.6,0) {$1$};
\node at (0,1.18) {$D^+$};
\node at (0,3.05) {$w$-plane};
\coordinate (O) at (0,0);
\coordinate (p1) at (164:1.85);
\coordinate (m1) at (20:1.85);
\coordinate (p2) at (128:2.23);
\coordinate (m2) at (56:2.23);
\draw[cut] (O) -- (p1);
\draw[cut] (O) -- (m1);
\draw[uppercut] (O) -- (p2);
\draw[uppercut] (O) -- (m2);
\node[zero,label=below:{$0$}] at (O) {};
\node[critical] at (p1) {};
\node[critical] at (m1) {};
\node[critical,draw=teal!70!black] at (p2) {};
\node[critical,draw=teal!70!black] at (m2) {};
\node at (-1.60,0.98) {$w_{1,+}(v_1)$};
\node at (1.60,1.04) {$w_{1,-}(v_1)$};
\node[font=\small] at (-0.70,2.10) {$w_{2,+}(v_2)$};
\node[font=\small] at (0.70,2.10) {$w_{2,-}(v_2)$};
\end{scope}
\end{tikzpicture}%
}
\caption{Schematic figure of $\chi_v$ for $k=2$ ($m=5$).
The signs mark the left and right sides of the upward-oriented cut;
matching colors identify their images.}
\label{fig.chi.cut.banks}
\end{figure}

\begin{proof}
(i) At every point $p=z_{\ell,a}(\xi;v)$ with $\xi\ne0$,
we have $\Phi_v(p)=\xi\ne0$. Choose a local holomorphic
$m$-th root $g$ of $\Phi_v$ near $p$.
On each side of the cut, $\chi_v/g$ is a constant
$m$-th root of unity. Thus the one-sided limits exist
and depend continuously on $\xi$.

To show that they are independent of $a$, choose such
a root $g$ on a small disk about $c_\ell(v)$.
On the component to the left of $\mathcal T_v$,
write $\chi_v/g=\zeta_+$, where $\zeta_+^m=1$.
For $\xi$ sufficiently close to $v_\ell$ and $a=1,2$
\[
w_{\ell,a,+}(\xi)
=\zeta_+g(z_{\ell,a}(\xi;v)).
\]
Since
\[
g(z_{\ell,1}(\xi;v))^m
=\xi
=g(z_{\ell,2}(\xi;v))^m,
\]
both values approach $g(c_\ell(v))\ne0$, and
$q\mapsto q^m$ is injective near $g(c_\ell(v))$,
they agree. Hence
$w_{\ell,1,+}=w_{\ell,2,+}$ near $v_\ell$,
including at $v_\ell$.

On $\Gamma_\ell(v)\setminus\{0\}$, the ratio
$w_{\ell,1,+}/w_{\ell,2,+}$ is continuous and takes
values among the $m$-th roots of unity. It is therefore
constant and equals $1$. The same argument on the
right side gives $w_{\ell,1,-}=w_{\ell,2,-}$.

(ii) Taking one-sided limits in $\chi_v^m=\Phi_v$ and using
$\Phi_v(z_{\ell,a}(\xi;v))=\xi$ gives
$w_{\ell,\pm}(\xi)^m=\xi$ for $\xi\ne0$.
Consequently, $|w_{\ell,\pm}(\xi)|=|\xi|^{1/m}\to0$
as $\xi\to0$, proving continuity at zero.

For fixed $\omega$ and $s>0$, the functions
$t\mapsto w_{\ell,\pm}(s\omega_\ell;t\omega)$ are continuous
on $(s,t_0)$ and satisfy
\[
w_{\ell,\pm}(s\omega_\ell;t\omega)^m=s\omega_\ell.
\]
They take values in the finite set of $m$-th roots of
$s\omega_\ell$, which is independent of $t$.
By continuity, they are therefore constant in $t$.

(iii) Fix $\xi\in\Gamma_\ell(v)\setminus\{0\}$.
Choose a path starting and ending at $z_{\ell,2}(\xi;v)$,
departing on the right side of the cut and returning
on the left, and otherwise lying in
$D^+\setminus\mathcal T_v$. Choose it positively oriented
and enclosing precisely the zeros
$\widehat r_\ell(v),\ldots,\widehat r_k(v)$.
By the argument principle, the change in the
argument of $\Phi_v$ along this path is $2\pi(k-\ell+1)$.
Since $\chi_v^m=\Phi_v$, the corresponding change in
the argument of $\chi_v$ is
$2\pi(k-\ell+1)/m$.
Combining this with (ii), which gives
$|w_{\ell,+}(\xi)|=|w_{\ell,-}(\xi)|$, we obtain
\[
w_{\ell,+}(\xi)
=e^{2\pi i(k-\ell+1)/m}w_{\ell,-}(\xi).
\]
At $\xi=0$, both sides are zero.

(iv)
For $v=t\omega$ and $\lambda=t^{1/m}$, set
\[
q_{\ell,\pm}(\sigma;\lambda,\omega)
:=
\lambda^{-1}w_{\ell,\pm}(\sigma t\omega_\ell;t\omega),
\qquad 0<\sigma\le1.
\]
Recall from \eqref{eqn.B.lambda.alpha} and \eqref{eqn.chi.v} that
\[
\mathcal B_{\lambda,\alpha(\lambda,\omega)}(\zeta)
=\lambda^{-m}\Phi_v(\lambda\zeta)
=\left(\lambda^{-1}\chi_v(\lambda\zeta)\right)^m,
\qquad
\zeta\in\lambda^{-1}(D^+\setminus\mathcal T_v).
\]
Thus \[
q_{\ell,\pm}(\sigma;\lambda,\omega)
=
\lim_{\substack{\zeta\to\zeta_{\ell,a}(\sigma;\lambda,\omega)\\
\zeta\text{ on the left/right of }\lambda^{-1}\mathcal T_v}}
\lambda^{-1}\chi_v(\lambda\zeta),
\qquad a=1,2.
\]

If $(\lambda,\omega)=(0,\omega_*)$, then $\mathcal B_{0,\alpha(0,\omega_*)}(\zeta)=P_*(\zeta)$ which is defined in \eqref{eqn.P.star}. We use
$q_{\ell,\pm}(\sigma;0,\omega_*)$ to denote the
corresponding one-sided limits of the $m$-th
root of $P_*$ on the cut for $P_*$. We first show that
\begin{equation}\label{eqn.arg.q.at.0.omega*}
\arg q_{\ell,-}(\sigma;0,\omega_*)
=\frac{(2\ell-1)\pi}{2m},
\qquad
\arg q_{\ell,+}(\sigma;0,\omega_*)
=\pi-\frac{(2\ell-1)\pi}{2m}.
\end{equation}
Note that the cut for $P_*$ is $[0,ib_k]$. 
For $z=x+iy$ with $x\downarrow0$
and $b_{\ell-1}<y<b_\ell$, the factor $z$ has argument
tending to $\pi/2$. Exactly $\ell-1$ factors $z^2+b_j^2$
approach the negative real axis from above, while the
others approach the positive real axis from above. Thus the
argument of $P_*$ from the right of the cut tends to
\[
\frac{\pi}{2}+(\ell-1)\pi
=\frac{(2\ell-1)\pi}{2}.
\]
The limit of its $m$-th root at such $z=x+iy$ from the right has argument
$(2\ell-1)\pi/(2m)$. By a similar argument, the limit of its $m$-th root from the left has argument
$\pi-(2\ell-1)\pi/(2m)$. Thus we get \eqref{eqn.arg.q.at.0.omega*}.

We show that $q_{\ell,\pm}(\sigma;\lambda,\omega)$
depend continuously on $(\lambda,\omega)$ for every
$0<\sigma\le1$.
Choose a fixed $x_0>0$ and decrease $t_0$ if necessary
so that, for every $v=\lambda^m\omega\in\mathcal C$,
\[
\lambda^{-1}\chi_v(\lambda x_0)
=
\mathcal B_{\lambda,\alpha(\lambda,\omega)}(x_0)^{1/m}>0.
\]
Since $P_*(ia_\ell)=\omega_{*,\ell}\ne0$, choose a disk
$D_\varepsilon(ia_\ell)$ on which
$\mathcal B_{\lambda,\alpha(\lambda,\omega)}$ is nonzero
for $(\lambda,\omega)$ close to $(0,\omega_*)$. For each choice of side of $\lambda^{-1}\mathcal T_v$,  choose a fixed $z_0\in D_\varepsilon(ia_\ell)$ on that side
 and a fixed path $\gamma$ from $x_0$ to $z_0$
avoiding the scaled cuts $\lambda^{-1}\mathcal T_v$ for all $(\lambda,\omega)$ close to $(0,\omega_*)$. Since
\[
\lambda^{-1}\chi_v(\lambda z_0)
=
\mathcal B_{\lambda,\alpha(\lambda,\omega)}(x_0)^{1/m}
\exp\left(
\frac1m\int_\gamma
\frac{\mathcal B_{\lambda,\alpha(\lambda,\omega)}'(\zeta)}
{\mathcal B_{\lambda,\alpha(\lambda,\omega)}(\zeta)}
\,d\zeta
\right),
\]
the right-hand side depends continuously on
$(\lambda,\omega)$, including at $\lambda=0$.
Let $g_{\lambda,\omega}$
be the holomorphic $m$-th root of
$\mathcal B_{\lambda,\alpha(\lambda,\omega)}$
on $D_\varepsilon(ia_\ell)$ satisfying $g_{\lambda,\omega}(z_0)
=\lambda^{-1}\chi_v(\lambda z_0)$.
Thus $g_{\lambda,\omega}$ depends continuously on $(\lambda,\omega)$ and agrees
with $\lambda^{-1}\chi_v(\lambda\zeta)$ on the chosen side.
Consequently,
\[
\begin{aligned}
q_{\ell,\pm}(1;\lambda,\omega)
&=
\lim_{\substack{
\zeta\to\gamma_\ell(\lambda,\alpha(\lambda,\omega))\\
\zeta\text{ on the chosen side of }\lambda^{-1}\mathcal T_v}}
\lambda^{-1}\chi_v(\lambda\zeta)=
g_{\lambda,\omega}
\bigl(\gamma_\ell(\lambda,\alpha(\lambda,\omega))\bigr).
\end{aligned}
\]
Equation \eqref{eqn.wm=xi} and continuity in $\sigma>0$ give
\[
q_{\ell,\pm}(\sigma;\lambda,\omega)
=\sigma^{1/m}q_{\ell,\pm}(1;\lambda,\omega),
\]
which shows that $q_{\ell,\pm}(\sigma;\lambda,\omega)$
depend continuously on $(\lambda,\omega)$ and have
arguments independent of $\sigma>0$.

By \eqref{eqn.arg.q.at.0.omega*}, the arguments at
$(0,\omega_*)$ are at least $\pi/(2m)$ from both
$0$ and $\pi$. Since $\lambda>0$, $w_{\ell,\pm}$ and the corresponding
$q_{\ell,\pm}$ have the same argument. Decreasing $t_0$ and shrinking $\mathcal U$,
we therefore obtain
\[
\theta_0
\le \arg w_{\ell,\pm}(\xi;v)
\le \pi-\theta_0,
\qquad
\xi\in\Gamma_\ell(v)\setminus\{0\},
\]
for some uniform $\theta_0>0$.

To prove the last claim, note that $\Phi_v(D)\subset D$
and $\chi_v^m=\Phi_v$, so $|\chi_v|<1$ in
$D^+\setminus\mathcal T_v$.
On $\partial D^+\setminus\{\widehat r_0(v)\}$,
the boundary values satisfy
$\operatorname{Im}\chi_v=\operatorname{Im}\rho_v\ge0$.
By \eqref{eqn.w.pm.argument.bound}, the one-sided limits
of $\chi_v$ on both sides of $\mathcal T_v$ have positive
imaginary part except at the zeros of $\Phi_v$,
where $\chi_v$ tends to zero.
Thus $\operatorname{Im}\chi_v$ has nonnegative boundary
limits everywhere on $\partial(D^+\setminus\mathcal T_v)$.
The maximum principle gives $\operatorname{Im}\chi_v\ge0$
in $D^+\setminus\mathcal T_v$, and the strong maximum
principle gives $\operatorname{Im}\chi_v>0$ because
$\chi_v$ is nonconstant.
Together with $|\chi_v|<1$, this proves the asserted inclusion.
\end{proof}

\section{Integral representation along the branch cuts}\label{sec:cut-representation}
We now derive an integral representation for $B_j$ along
the branch cuts constructed in the preceding section.
We begin by defining the jump of $Q\circ\chi_v$ across
each branch cut.
\begin{definition}[Jumps across the cut]\label{def.cut.jumps}
For a continuous function $Q$ on $\overline{D^+}$,
define the jump of $Q\circ\chi_v$ across the $\ell$-th
piece of the cut by
\[
j_{Q,\ell}(\xi)
=
Q(w_{\ell,+}(\xi))-Q(w_{\ell,-}(\xi)),
\qquad \xi\in\Gamma_\ell(v).
\]
In particular, for $F_r$ and $h_r$ defined in
\eqref{eqn.Xr.Fr.hr}, we write
\begin{equation}\label{eqn.j.F_r}
\begin{aligned}
j_{F_r,\ell}(\xi)
&=F_r(w_{\ell,+}(\xi))-F_r(w_{\ell,-}(\xi)),\\
j_{h_r,\ell}(\xi)
&=h_r(w_{\ell,+}(\xi))-h_r(w_{\ell,-}(\xi)).
\end{aligned}
\end{equation}
\end{definition}
By Lemma~\ref{lem.cut.side.limits}(iv), the composition
$Q\circ\chi_v$ is well defined on
$D^+\setminus\mathcal T_v$ for every continuous function
$Q$ on $\overline{D^+}$. By Lemma~\ref{lem.cut.side.limits}(ii), for fixed $\omega$,
the jumps $j_{Q,\ell}(s\omega_\ell)$ are independent of
the choice of $v=t\omega$ with $s<t<t_0$.

We write $j_{Q,\ell}'=\frac{d}{d\xi}j_{Q,\ell}$.
We now apply \eqref{eqn.h.F.identity} to $F_r$ and $h_r$
to relate $j_{F_r,\ell}'$ and $j_{h_r,\ell}'$.
\begin{lemma}\label{lem.jump.multiplier}
After decreasing $t_0$ if necessary, the following hold.
\begin{enumerate}[(i)]
\item Both jumps extend continuously to $\xi=0$, with
\[
j_{F_r,\ell}(0)=j_{h_r,\ell}(0)=0.
\]

\item For $v=t\omega\in\mathcal C_U$ and
$\xi\in\Gamma_\ell(v)\setminus\{0\}$,
\[
j_{h_r,\ell}'(\xi)
=\mu_\ell(\xi)j_{F_r,\ell}'(\xi),
\]
where
\[
\mu_\ell(\xi)
=
-\frac1{4m}
\left(
\frac{F_r'(w_{\ell,+}(\xi))}
     {w_{\ell,+}(\xi)^{m-1}}
+
\frac{F_r'(w_{\ell,-}(\xi))}
     {w_{\ell,-}(\xi)^{m-1}}
\right).
\]
Moreover,
\[
|\mu_\ell(s\omega_\ell)|
+s\left|\frac{d}{ds}\mu_\ell(s\omega_\ell)\right|
\le C\delta_r,
\qquad 0<s\le t,
\]
where $C$ is independent of $v$ and $r$.

\item Under Assumption~\ref{assumption.taylor.series.descend},
for each fixed $\omega\in\overline U$, the functions
\[
s\longmapsto\omega_\ell j_{F_r,\ell}'(s\omega_\ell),
\qquad
s\longmapsto\omega_\ell j_{h_r,\ell}'(s\omega_\ell)
\]
extend smoothly to $[0,t_0]$ and vanish to infinite order
at $s=0$. Moreover, the function
\[
s\longmapsto\mu_\ell(s\omega_\ell)
\]
extends smoothly to $[0,t_0]$.
\end{enumerate}
\end{lemma}

\begin{proof}
(i) Since $w_{\ell,\pm}(0)=0$, we have
$j_{Q,\ell}(0)=Q(0)-Q(0)=0$ for any $Q$.

(ii) \noindent\textbf{Step 1. The identity
$j_{h_r,\ell}'=\mu_\ell j_{F_r,\ell}'$.}
Fix $\xi\in\Gamma_\ell(v)\setminus\{0\}$.
For either choice $w=w_{\ell,\pm}(\xi)$, differentiating
$w(\xi)^m=\xi$ gives $w'(\xi)=m^{-1}w(\xi)^{1-m}$.
The chain rule and
$h_r'(w)=-F_r'(w)^2/(4mw^{m-1})$ yield
\[
\frac{d}{d\xi}F_r(w(\xi))
=
\frac{F_r'(w)}{mw^{m-1}},
\qquad
\frac{d}{d\xi}h_r(w(\xi))
=
-\frac14
\left(\frac{d}{d\xi}F_r(w(\xi))\right)^2.
\]
Thus
\[
\begin{aligned}
j_{h_r,\ell}'(\xi)
&=\frac{d}{d\xi}h_r(w_{\ell,+}(\xi))
-\frac{d}{d\xi}h_r(w_{\ell,-}(\xi))\\
&=-\frac14\left[
\left(\frac{d}{d\xi}F_r(w_{\ell,+}(\xi))\right)^2
-\left(\frac{d}{d\xi}F_r(w_{\ell,-}(\xi))\right)^2
\right]\\
&=-\frac14\left[
\frac{d}{d\xi}F_r(w_{\ell,+}(\xi))
+\frac{d}{d\xi}F_r(w_{\ell,-}(\xi))
\right]j_{F_r,\ell}'(\xi)\\
&=\mu_\ell(\xi)j_{F_r,\ell}'(\xi),
\end{aligned}
\]
with $\mu_\ell$ as stated.

\noindent\textbf{Step 2. The estimate
$|\mu_\ell|\le C\delta_r$.}
Recall that
\[
\delta_r
=
\sup_{\substack{w\in\overline{D^+}\\0<|w|\le r}}
\left|\frac{F'(w)}{w^{m-1}}\right|
\longrightarrow0
\qquad\text{as }r\to0.
\]
Since
\[
\frac{F_r'(w)}{w^{m-1}}
=
\frac{F'(rw)}{(rw)^{m-1}},
\]
we obtain $|\mu_\ell|\le C\delta_r$.

\noindent\textbf{Step 3. The derivative estimate.}
We show that
\[
s\left|\frac{d}{ds}\mu_\ell(s\omega_\ell)\right|
\le C\delta_r,
\qquad 0<s\le t.
\]
For $\xi=s\omega_\ell$ with $0<s\le t<t_0$,
choosing $t_0\le2^{-m}$ gives
\[
|w_{\ell,\pm}(\xi)|
=|\xi|^{1/m}\le t_0^{1/m}\le\frac12.
\]
By Lemma~\ref{lem.cut.side.limits}(iv), for either $w=w_{\ell,\pm}(s\omega_\ell)$, there exists $c>0$ such that $B(rw,cr|w|)\subset D_r^+$ for all $0<r<1$. Applying Cauchy's estimate to $F'(\zeta)/\zeta^{m-1}$ on $B(rw,cr|w|)$, we get
\[
\left|
\left.
\frac{d}{d\zeta}
\left(\frac{F'(\zeta)}{\zeta^{m-1}}\right)
\right|_{\zeta=rw}
\right|
\le
\frac{1}{cr|w|}
\sup_{\zeta\in\partial B(rw,cr|w|)}
\left|\frac{F'(\zeta)}{\zeta^{m-1}}\right|
\le\frac{C\delta_r}{r|w|}.
\]
Since $w^m=s\omega_\ell$, we have $s\,dw/ds=w/m$.
The chain rule therefore gives
\[
\begin{aligned}
s\left|\frac{d}{ds}
\left(\frac{F'(rw)}{(rw)^{m-1}}\right)\right|
&=
\left|
\left.\frac{d}{d\zeta}
\left(\frac{F'(\zeta)}{\zeta^{m-1}}\right)
\right|_{\zeta=rw}
\right|
r\left|s\frac{dw}{ds}\right|\\
&\le
\frac{C\delta_r}{r|w|}\frac{r|w|}{m}
\le C\delta_r.
\end{aligned}
\]
Applying this to both terms defining $\mu_\ell$ yields
\[
s\left|\frac{d}{ds}\mu_\ell(s\omega_\ell)\right|
\le C\delta_r.
\]

(iii) By Assumption~\ref{assumption.taylor.series.descend},
for each sufficiently large integer $L$, write
\[
F_r(w)
=
\sum_{mj\le L}
\frac{F_r^{(mj)}(0)}{(mj)!}w^{mj}
+R_L(w).
\]
Since $w_{\ell,+}(\xi)^m=w_{\ell,-}(\xi)^m=\xi$,
the polynomial terms cancel, giving
\[
j_{F_r,\ell}(\xi)
=
R_L(w_{\ell,+}(\xi))-R_L(w_{\ell,-}(\xi)).
\]
Taylor's theorem and
$|w_{\ell,\pm}(s\omega_\ell)|\le s^{1/m}$ imply
\[
\left|
\frac{d^q}{ds^q}j_{F_r,\ell}(s\omega_\ell)
\right|
\le C_{L,q}s^{(L+1)/m-q}.
\]
Since
\[
\omega_\ell j_{F_r,\ell}'(s\omega_\ell)
=\frac{d}{ds}j_{F_r,\ell}(s\omega_\ell),
\]
for every pair of integers $M,q\ge0$, choosing $L$
sufficiently large gives
\[
\left|
\frac{d^q}{ds^q}
\left[\omega_\ell j_{F_r,\ell}'(s\omega_\ell)\right]
\right|
\le C_{M,q}s^M.
\]
Thus this function is smooth and vanishes to infinite
order at $s=0$. A similar argument, expanding $F_r'(w)/w^{m-1}$ in
a Taylor polynomial, substituting
$w=w_{\ell,\pm}(s\omega_\ell)$, and estimating the
differentiated remainder, shows that
$s\mapsto\mu_\ell(s\omega_\ell)$ is smooth on $[0,t_0]$.
\end{proof}

We next express $B_j$ in terms of the jump derivatives.
Recall that $\psi(z)=-(z+z^{-1})$ maps $D^+$ conformally
onto the upper half-plane
$\mathbb H=\{z\in\mathbb C:\operatorname{Im}z>0\}$.
Set
\begin{equation}\label{eqn.C.j}
C_j(v)=\frac{\psi'(c_j(v))}{4\pi i\,s_j(v)},
\end{equation}
and
\[
K_{j,+}(z;v)=\frac1{\psi(z)-\psi(c_j(v))},
\qquad
K_{j,-}(z;v)=\frac1{\psi(z)-\overline{\psi(c_j(v))}}.
\]
Let $z_{\ell,1}$ and $z_{\ell,2}$ be as in
Lemma~\ref{lem.selection.of.cuts}. Define
\begin{equation}\label{eqn.D.jl.pm}
D_{j\ell,\pm}(\xi;v)
=
K_{j,\pm}(z_{\ell,2}(\xi;v);v)
-
K_{j,\pm}(z_{\ell,1}(\xi;v);v).
\end{equation}

\begin{lemma}\label{lem.cut.representation}
Let $Q$ be holomorphic in $D^+$ and smooth on $\overline{D^+}$,
with
\[
Q^{(n)}(0)=0
\qquad\text{whenever }m\nmid n.
\]
Let $u_v[Q]$ be the harmonic extension of
$\operatorname{Re}(Q\circ\rho_v)$, and set
\[
B_j[Q](v)
=
\frac{\partial_z u_v[Q](c_j(v))}{s_j(v)}.
\]
With $j_{Q,\ell}$ as in Definition~\ref{def.cut.jumps}, we have
\begin{equation}\label{eqn.Bj[Q]}
    B_j[Q](v)
=C_j(v)\sum_{\ell=1}^k\bigg[
\int_{\Gamma_\ell}
j_{Q,\ell}'(\xi)D_{j\ell,+}(\xi;v)\,d\xi+
\overline{
\int_{\Gamma_\ell}
j_{Q,\ell}'(\xi)D_{j\ell,-}(\xi;v)\,d\xi}
\bigg].
\end{equation}
\end{lemma}
\begin{proof}
Fix $v$, write $u=u_v[Q]$, and suppress the dependence
on $v$ throughout the proof. Set $U=u\circ\psi^{-1}$
and let $f=U|_{\partial\mathbb H}$.
The Poisson formula gives
\[
U(\zeta)
=\frac1{2\pi i}\int_{\mathbb R}
f(x)\left(\frac1{x-\zeta}-\frac1{x-\bar\zeta}\right)\,dx.
\]
Differentiating in $\zeta$ and integrating by parts yields
\[
U_\zeta(\zeta)
=\frac1{2\pi i}\int_{\mathbb R}\frac{f(x)}{(x-\zeta)^2}\,dx
=\frac1{2\pi i}\int_{\mathbb R}\frac{df(x)}{x-\zeta},
\]
where the boundary term vanishes because $f$ is bounded.
The chain rule and the boundary substitution $x=\psi(z)$
therefore give
\[
u_z(c_j)
=
\frac{\psi'(c_j)}{2\pi i}
\int_{\partial D^+}\frac{du(z)}{\psi(z)-\psi(c_j)}.
\]
On $\partial D^+$,
\[
du=\frac12\left(
d(Q\circ\rho_v)+\overline{d(Q\circ\rho_v)}
\right).
\]
Define
\[
I_{j,\pm}
=
\int_{\partial D^+}
K_{j,\pm}(z)\,d(Q\circ\rho_v)(z).
\]
Since $\psi$ is real on the boundary, we obtain
\[
B_j[Q]=C_j\bigl(I_{j,+}+\overline{I_{j,-}}\bigr).
\]

By Lemma~\ref{lem.cut.side.limits}(iv), $Q\circ\chi_v$
is holomorphic on $D^+\setminus\mathcal T_v$.
Consequently, the differential
$K_{j,\pm}(z)\,d(Q\circ\chi_v)(z)$ is holomorphic there
and agrees with the integrand defining $I_{j,\pm}$
on $\partial D^+$. Remove disks of radius $\varepsilon$ about
the points $c_1,\ldots,c_k$ and
$\widehat r_0,\ldots,\widehat r_k$, and let
\[
\Omega_\varepsilon
=
(D^+\setminus\mathcal T_v)
\setminus
\left(
\bigcup_{\ell=1}^k\overline{D_\varepsilon(c_\ell)}
\cup
\bigcup_{a=0}^k\overline{D_\varepsilon(\widehat r_a)}
\right).
\]
For each deleted disk, let $A_\varepsilon(p)$ denote
the portions of its boundary belonging to
$\partial\Omega_\varepsilon$, with their induced
clockwise orientation.
Applying Cauchy's theorem on $\Omega_\varepsilon$
and letting $\varepsilon\to0$, we obtain
\[
\begin{aligned}
0={}&I_{j,\pm}
+\int_{\mathcal T_v^+}K_{j,\pm}\,d(Q\circ\chi_v)
+\int_{\mathcal T_v^-}K_{j,\pm}\,d(Q\circ\chi_v)\\
&+\sum_p\lim_{\varepsilon\to0}
\int_{A_\varepsilon(p)}
K_{j,\pm}\,d(Q\circ\chi_v).
\end{aligned}
\]
Here $\mathcal T_v^\pm$ denote the two sides of the cut
with their induced boundary orientations.

Parametrizing the two sides of $\mathcal T_v$ by
$\xi=\Phi_v(z)$ and combining the four contributions
from the two sides $\mathcal T_v^\pm$ and the two curves $z_{\ell,1}$,
$z_{\ell,2}$ for each $\ell$, we obtain
\[
\begin{aligned}
&\int_{\mathcal T_v^+}K_{j,\pm}\,d(Q\circ\chi_v)
+\int_{\mathcal T_v^-}K_{j,\pm}\,d(Q\circ\chi_v)\\
&\quad=
\sum_{\ell=1}^k\int_{\Gamma_\ell}
\bigl(K_{j,\pm}(z_{\ell,1}(\xi))
-K_{j,\pm}(z_{\ell,2}(\xi))\bigr)
\frac{d}{d\xi}
\bigl[Q(w_{\ell,+}(\xi))-Q(w_{\ell,-}(\xi))\bigr]
\,d\xi\\
&\quad=
-\sum_{\ell=1}^k\int_{\Gamma_\ell}
D_{j\ell,\pm}(\xi)j_{Q,\ell}'(\xi)\,d\xi.
\end{aligned}
\]

We now show that
the limits of the integrals on $A_\varepsilon(p)$ vanish.

Near $p=c_\ell$, the kernel $K_{j,+}$ has at most
a simple pole, while $K_{j,-}$ is bounded.
Since $c_\ell$ is a simple critical point of $\Phi_v$
and $\Phi_v(c_\ell)\ne0$, the identity
$\chi_v'=\Phi_v'/(m\chi_v^{m-1})$ shows that
$\chi_v'$ vanishes to first order at $c_\ell$ on each
side of the cut. Hence $K_{j,\pm}Q'(\chi_v)\chi_v'$
is bounded near $p$, and the corresponding integrals
over $A_\varepsilon(p)$ tend to zero.

Near $p=\widehat r_a$, by the Taylor series condition on $Q$, write
\[
Q(w)=P(w^m)+R(w),
\qquad
R(w)=O(|w|^{L+1}),
\qquad
R'(w)=O(|w|^L),
\]
where $P$ is a polynomial and $L\ge m-1$. Then
\[
d(Q\circ\chi_v)
=
\bigl(P'(\Phi_v)\Phi_v'
+R'(\chi_v)\chi_v'\bigr)\,dz.
\]
The first term is bounded near $p$. Since $p$ is
a simple zero of $\Phi_v$,
\[
|\chi_v(z)|\asymp|z-p|^{1/m},
\qquad
|\chi_v'(z)|=O(|z-p|^{1/m-1}).
\]
Consequently,
\[
|R'(\chi_v(z))\chi_v'(z)|
\le C|z-p|^{(L+1)/m-1},
\]
which is bounded.
Since $K_{j,\pm}$ are also bounded near $p$, the corresponding integrals
over $A_\varepsilon(p)$ tend to zero.

These estimates also justify convergence of the integrals
along the cut. Letting $\varepsilon\to0$, we obtain \eqref{eqn.Bj[Q]}.
\end{proof}

\section{Estimates for the cut operator}\label{sec:cut-operator-estimates}
We now estimate the integral operator appearing in the
representation of $B_j$ in \eqref{eqn.Bj[Q]}.
We begin with its definition.
\begin{definition}\label{def.Lomega.|f|Np.Ft0k}
Fix $\omega\in\overline U$. For a function
$f=(f_1,\ldots,f_k):[0,t_0]\to\mathbb C^k$, define
the cut operator $\mathcal L_\omega$ componentwise,
for $j=1,\ldots,k$, by
\begin{equation}\label{eqn.L.omega.f.definition}
(\mathcal L_\omega f)_j(t)
:=C_j(t\omega)\sum_{\ell=1}^k\int_0^t
\bigg[
D_{j\ell,+}(s\omega_\ell;t\omega)f_\ell(s)+\overline{D_{j\ell,-}(s\omega_\ell;t\omega)}
\,\overline{f_\ell(s)}
\bigg]\,ds,
\end{equation}
whenever the integrals converge. Here $C_j$ and $D_{j\ell,\pm}$ are defined in
\eqref{eqn.C.j} and \eqref{eqn.D.jl.pm}, respectively.
For $N,p>0$, set
\[
\|f\|_{N,p}^2
:=
\int_0^{t_0}
|f(t)|^2t^{-N-1}
\left[1-(t/t_0)^p\right]^4\,dt.
\]
Let $\mathcal F_{t_0}^k$ denote the space of smooth functions
$f:[0,t_0]\to\mathbb C^k$ that vanish to infinite order at zero:
\[
\mathcal F_{t_0}^k
=
\left\{
f\in C^\infty([0,t_0];\mathbb C^k):
f^{(n)}(0)=0 \text{ for every } n\ge0
\right\}.
\]
\end{definition}
We now define $f:[0,t_0]\to\mathbb C^k$ by
\begin{equation}\label{eqn.f=j'Fr}
f_\ell(s)=\omega_\ell j_{F_r,\ell}'(s\omega_\ell),
\qquad \ell=1,\ldots,k,
\end{equation}
and $\mu f:[0,t_0]\to\mathbb C^k$ by
\begin{equation}\label{eqn.f=j'hr}
(\mu f)_\ell(s)
=\mu_\ell(s\omega_\ell)f_\ell(s)
=\omega_\ell j_{h_r,\ell}'(s\omega_\ell),
\qquad \ell=1,\ldots,k,
\end{equation}
where $\mu_\ell$ is as in Lemma~\ref{lem.jump.multiplier}.
Under Assumption~\ref{assumption.taylor.series.descend},
Lemma~\ref{lem.jump.multiplier}(iii) gives
$f,\mu f\in\mathcal F_{t_0}^k$.

Applying Lemma~\ref{lem.cut.representation} to $Q=F_r$
and substituting $\xi=s\omega_\ell$ gives
\begin{equation}\label{eqn.B3.L.omega.f}
(B_{3j}(t\omega))_{j=1}^k
=(\mathcal L_\omega f)(t).
\end{equation}
The first two components of $X_r$ are the real parts of
$w^m+h_r(w)$ and $-iw^m+ih_r(w)$.
Since $\rho_v^m=\Phi_v$ on $\partial D^+$, the harmonic
extensions of $\operatorname{Re}(\rho_v^m)$ and
$\operatorname{Re}(-i\rho_v^m)$ are
$\operatorname{Re}\Phi_v$ and
$\operatorname{Re}(-i\Phi_v)$, whose $z$-derivatives
vanish at every $c_j(v)$. Applying
Lemma~\ref{lem.cut.representation} to $Q=h_r$ and $Q=ih_r$
therefore gives
\begin{equation}\label{eqn.B12.L.omega.mu.f}
\begin{aligned}
(B_{1j}(t\omega))_{j=1}^k
&=(\mathcal L_\omega(\mu f))(t),\\
(B_{2j}(t\omega))_{j=1}^k
&=(\mathcal L_\omega(i\mu f))(t).
\end{aligned}
\end{equation}

These identities reduce the comparison of $I_h$ and $I_F$
to a weighted multiplier estimate for $\mathcal L_\omega$.
We establish this estimate, together with injectivity,
in the following proposition.
\begin{proposition}[Weighted multiplier estimate and injectivity]
\label{prop.weighted.multiplier}

Fix $U\Subset\mathcal U$. There exist $t_*>0$, $N_0\ge1$,
and $C>0$ such that the following holds for every
$0<t_0\le t_*$, $\omega\in\overline U$, $N\ge N_0$,
and $p>0$.

The operator $\mathcal L_\omega$ is injective on
$\mathcal F_{t_0}^k$. Moreover, if
$\mu\in C^\infty([0,t_0];\mathbb C^k)$ satisfies
\[
\max_{1\le\ell\le k}\sup_{0<s\le t_0}
\bigl(|\mu_\ell(s)|+s|\mu_\ell'(s)|\bigr)\le\delta,
\]
then, 
for every $f\in\mathcal F_{t_0}^k$
\[
\|\mathcal L_\omega(\mu f)\|_{N,p}
+
\|\mathcal L_\omega(i\mu f)\|_{N,p}
\le C\delta\|\mathcal L_\omega f\|_{N,p}.
\]
\end{proposition}

We start by defining the Abel transform
$\mathcal A:\mathcal F_{t_0}^k\to\mathcal F_{t_0}^k$ by
\begin{equation}\label{eqn.abel.transform}
(\mathcal A f)_\ell(t)
=
\int_0^t\frac{f_\ell(s)}{\sqrt{t-s}}\,ds,
\qquad \ell=1,\ldots,k.
\end{equation}
Its inversion formula and weighted estimates are established
in Appendix~\ref{appendix.abel.transform}.

We show that the principal part of $\mathcal L_\omega$
is the composition of the Abel transform with an invertible
diagonal multiplication operator.

\begin{lemma}\label{lem.cut.operator.decomposition}
After decreasing $t_0$ if necessary, for every
$\omega\in\overline U$ there is a diagonal matrix
\[
\mathcal M_\omega
=\operatorname{diag}(\beta_1(\omega),\ldots,\beta_k(\omega)),
\qquad
0<c_0\le |\beta_j(\omega)|\le C_0,
\]
such that
\[
\mathcal L_\omega f
=
\mathcal M_\omega \mathcal A f+\mathcal E_\omega \mathcal Af,
\qquad f\in\mathcal F_{t_0}^k,
\]
where $\mathcal E_\omega$ is real-linear and satisfies
\[
|\mathcal E_\omega b(t)|
\le\frac Ct\int_0^t|b(\tau)|\,d\tau,
\qquad 0<t\le t_0.
\]
The constants are independent of $\omega$.
\end{lemma}

\begin{proof}
Fix $v=t\omega$, set $\lambda=t^{1/m}$. In order to get
estimates independent of $t$, we consider the following
rescaling:
\[
z=\lambda\zeta,\qquad
\xi=t\eta,\qquad
\gamma_j=\frac{c_j(v)}{\lambda},\qquad
\widehat s_j=\frac{s_j(v)}{\lambda^{(m-2)/2}}.
\]
Since
\[
\widehat s_j^2
=
\mathcal B_{\lambda,\alpha(\lambda,\omega)}''
\bigl(\gamma_j(\lambda,\alpha(\lambda,\omega))\bigr),
\]
the functions $\widehat s_j$ depend smoothly on
$(\lambda,\omega)$, including at $\lambda=0$, with
consistent square-root choices. Indeed, the right-hand
side is smooth and remains nonzero because the scaled
critical points are simple.

Define
\[
\widehat K_{j,\pm}(\zeta;\lambda,\omega)
:=t^{1/2}C_j(v)K_{j,\pm}(\lambda\zeta;v),
\qquad
\widehat D_{j\ell,\pm}(\eta;\lambda,\omega)
:=t^{1/2}C_j(v)D_{j\ell,\pm}(t\eta;v).
\]
Direct calculation gives
\begin{equation}\label{eqn.hat.Kj.pm}
\begin{aligned}
\widehat K_{j,+}(\zeta;\lambda,\omega)
&=
\frac{\gamma_j^{-2}-\lambda^2}{4\pi i\,\widehat s_j}
\frac{\zeta\gamma_j}
{(\zeta-\gamma_j)(1-\lambda^2\zeta\gamma_j)},\\
\widehat K_{j,-}(\zeta;\lambda,\omega)
&=
\frac{\gamma_j^{-2}-\lambda^2}{4\pi i\,\widehat s_j}
\frac{\zeta\overline{\gamma_j}}
{(\zeta-\overline{\gamma_j})
 (1-\lambda^2\zeta\overline{\gamma_j})}.
\end{aligned}
\end{equation}
These formulas depend smoothly on $(\lambda,\omega)$,
including at $\lambda=0$, away from their poles.

Near $\zeta=\gamma_j$, write
\[
\widehat K_{j,+}(\zeta;\lambda,\omega)
=
\frac{1}{4\pi i\,\widehat s_j(\zeta-\gamma_j)}
+\Theta_{j,1}(\zeta;\lambda,\omega),
\]
where $\Theta_{j,1}$ is holomorphic in $\zeta$.
For $j\ne\ell$, $\widehat K_{j,+}$ is holomorphic near
$\zeta=\gamma_\ell$. Every $\widehat K_{j,-}$ is holomorphic
near each $\gamma_\ell$, including $\gamma_j$.

By \eqref{eqn.zeta.square.root.parametrization} and
\eqref{eqn.relation.z.zeta}, for the local holomorphic
coordinate $H$ in \eqref{eqn.local.quadratic.coordinate},
\[
\zeta_{\ell,a}(\eta;\lambda,\omega)
=H^{-1}\!\left(\pm\sqrt{\eta-\omega_\ell}\right),
\qquad a=1,2.
\]Here we regard $\zeta_{\ell,a}$ as a function of $\eta$,
whereas in \eqref{eqn.zeta.square.root.parametrization}
it is parametrized by $s$, with $\eta=s\omega_\ell$.
Set $q=(\eta-\omega_\ell)^{1/2}$, choosing its sign so that
$\zeta_{\ell,1}(\eta;\lambda,\omega)=H^{-1}(q)$. Taylor expansion gives
\[
\begin{aligned}
\zeta_{\ell,1}-\gamma_\ell
&=d_{\ell,1}q+d_{\ell,2}q^2+O(q^3),\\
\zeta_{\ell,2}-\gamma_\ell
&=-d_{\ell,1}q+d_{\ell,2}q^2+O(q^3),
\end{aligned}
\]
where
\[
d_{\ell,1}=(H^{-1})'(0),\qquad
d_{\ell,2}=\frac12(H^{-1})''(0),\qquad
d_{\ell,1}^2
=\frac{2}{\mathcal B_{\lambda,\alpha(\lambda,\omega)}''
(\gamma_\ell)}.
\]
Since $\zeta_{\ell,2}$ is obtained from $\zeta_{\ell,1}$
by replacing $q$ with $-q$, substituting their expansions
into the principal part of the kernel gives
\[
\frac{1}{4\pi i\,\widehat s_\ell}
\left(
\frac1{\zeta_{\ell,2}-\gamma_\ell}
-\frac1{\zeta_{\ell,1}-\gamma_\ell}
\right)
=
-\frac{1}{2\pi i\,\widehat s_\ell d_{\ell,1}}q^{-1}
+q\,\Theta_{\ell,2}(q^2;\lambda,\omega),
\]
where $\Theta_{\ell,2}$ is holomorphic in its first variable.
By the same argument, the three differences
\[
\begin{gathered}
\Theta_{\ell,1}(\zeta_{\ell,2};\lambda,\omega)
-\Theta_{\ell,1}(\zeta_{\ell,1};\lambda,\omega),\\
\widehat D_{j\ell,-}(\eta;\lambda,\omega)
=
\widehat K_{j,-}(\zeta_{\ell,2};\lambda,\omega)
-\widehat K_{j,-}(\zeta_{\ell,1};\lambda,\omega),\\
\widehat D_{j\ell,+}(\eta;\lambda,\omega)
=
\widehat K_{j,+}(\zeta_{\ell,2};\lambda,\omega)
-\widehat K_{j,+}(\zeta_{\ell,1};\lambda,\omega),
\qquad j\ne\ell,
\end{gathered}
\]
are each $q$ times a holomorphic function of $q^2$.

We therefore obtain the decomposition
\[
\begin{aligned}
\widehat D_{j\ell,+}(\eta;\lambda,\omega)
&=
\frac{\sigma_j\delta_{j\ell}}{2\pi i\sqrt2}
(\eta-\omega_\ell)^{-1/2}
+\widehat R_{j\ell}(\eta;\lambda,\omega),\\
\widehat D_{j\ell,-}(\eta;\lambda,\omega)
&=\widehat S_{j\ell}(\eta;\lambda,\omega),
\end{aligned}
\]
where
\[
\sigma_j=-\frac{\sqrt2}{\widehat s_jd_{j,1}}\in\{-1,1\},
\]
as follows from $\widehat s_j^2=2/d_{j,1}^2
=\mathcal B_{\lambda,\alpha(\lambda,\omega)}''(\gamma_j)$. Since $\widehat s_j$ and $d_{j,1}$ depend continuously on $v$, the sign
$\sigma_j\in\{-1,1\}$ is independent of $v\in\mathcal C$.
Near $\eta=\omega_\ell$, each of $\widehat R_{j\ell}$
and $\widehat S_{j\ell}$ is $q$ times a holomorphic function
of $q^2$, where $q=(\eta-\omega_\ell)^{1/2}$.

Since the formula in \eqref{eqn.hat.Kj.pm} and $H^{-1}$ in
\eqref{eqn.local.quadratic.coordinate} extend smoothly
to $\lambda=0$, after shrinking $U$ and decreasing $t_0$, we obtain
\begin{equation}\label{eqn.scaled.remainder.bounds}
\begin{aligned}
|\widehat R_{j\ell}|+|\widehat S_{j\ell}|
&\le C|\eta-\omega_\ell|^{1/2},\\
|\partial_\eta\widehat R_{j\ell}|
+|\partial_\eta\widehat S_{j\ell}|
&\le C|\eta-\omega_\ell|^{-1/2}
\end{aligned}
\end{equation}
for $\eta=s\omega_\ell$, $1-\varepsilon<s<1$,
uniformly in $(\lambda,\omega)$.

For $0\le s\le1-\varepsilon$, differentiating
\eqref{eqn.B.lambda.alpha=s.omega} gives $\partial_\eta\zeta_{\ell,a}
=1/
\mathcal B_{\lambda,\alpha(\lambda,\omega)}'
(\zeta_{\ell,a})$.
On this interval, we have
$|\mathcal B_{\lambda,\alpha(\lambda,\omega)}'
(\zeta_{\ell,a})|\ge c>0$, and $\zeta_{\ell,a}$ remains
uniformly bounded away from $\gamma_j$ and
$\overline{\gamma_j}$. Hence, for sufficiently small $t_0$,
\eqref{eqn.hat.Kj.pm} gives
\[
|\widehat D_{j\ell,\pm}|
+|\partial_\eta\widehat D_{j\ell,\pm}|\le C,
\]
and consequently for $0\le s\le1-\varepsilon$
\begin{equation}\label{eqn.scaled.remainder.away.bounds}
|\widehat R_{j\ell}|+|\widehat S_{j\ell}|
+|\partial_\eta\widehat R_{j\ell}|
+|\partial_\eta\widehat S_{j\ell}|\le C.
\end{equation}
Combining 
\eqref{eqn.scaled.remainder.away.bounds} with
\eqref{eqn.scaled.remainder.bounds}, we get that
\eqref{eqn.scaled.remainder.bounds} holds for
$\eta=s\omega_\ell$, $0\le s<1$.

Finally, define the unscaled remainders by
\[
R_{j\ell}(\xi;v)
=t^{-1/2}\widehat R_{j\ell}(\xi/t;\lambda,\omega),
\qquad
S_{j\ell}(\xi;v)
=t^{-1/2}\widehat S_{j\ell}(\xi/t;\lambda,\omega).
\]
Then
\begin{equation}\label{eqn.decomposition.of.Dj.ell.pm}
\begin{aligned}
C_j(v)D_{j\ell,+}(\xi;v)
&=
\frac{\sigma_j\delta_{j\ell}}{2\pi i\sqrt2}
(\xi-v_\ell)^{-1/2}+R_{j\ell}(\xi;v),\\
C_j(v)D_{j\ell,-}(\xi;v)
&=S_{j\ell}(\xi;v).
\end{aligned}
\end{equation}
Since $\partial_\xi=t^{-1}\partial_\eta$ and
$|\eta-\omega_\ell|=t^{-1}|\xi-v_\ell|$, scaling \eqref{eqn.scaled.remainder.bounds} back yields
\begin{equation}\label{eqn.remainder.kernel.bounds}
\begin{aligned}
|R_{j\ell}(\xi;v)|+|S_{j\ell}(\xi;v)|
&\le Ct^{-1}|\xi-v_\ell|^{1/2},\\
|\partial_\xi R_{j\ell}(\xi;v)|
+|\partial_\xi S_{j\ell}(\xi;v)|
&\le Ct^{-1}|\xi-v_\ell|^{-1/2}.
\end{aligned}
\end{equation}
Here $C$ is independent of $t$ and $\omega$.

Along $\xi=s\omega_\ell$, we have
$\xi-v_\ell=-\omega_\ell(t-s)$. Define
\[
\beta_j(\omega)
=
\frac{\sigma_j}{2\pi i\sqrt2}(-\omega_j)^{-1/2},
\qquad
\mathcal M_\omega
=
\operatorname{diag}(\beta_1(\omega),\ldots,\beta_k(\omega)).
\]
Then
\[
0<c_0\le|\beta_j(\omega)|\le C_0
\]
uniformly for $\omega\in\overline U$. By \eqref{eqn.L.omega.f.definition} and \eqref{eqn.decomposition.of.Dj.ell.pm}
\[
\begin{aligned}
(\mathcal L_\omega f)_j(t)
&=\beta_j(\omega)(\mathcal Af_j)(t)
+\sum_{\ell=1}^k\int_0^t
R_{j\ell}(s\omega_\ell;t\omega)f_\ell(s)\,ds\\
&\quad+\frac{C_j(t\omega)}{\overline{C_j(t\omega)}}
\sum_{\ell=1}^k\int_0^t
\overline{S_{j\ell}(s\omega_\ell;t\omega)}
\,\overline{f_\ell(s)}\,ds.
\end{aligned}
\]
By Lemma~\ref{lem.abel.transform.inversion}, the Abel transform is
invertible on $\mathcal F_{t_0}^k$. For
$b\in\mathcal F_{t_0}^k$, define
\[
\begin{aligned}
(\mathcal E_\omega b)_j(t)
:=\sum_{\ell=1}^k\int_0^t
\bigg[
&R_{j\ell}(s\omega_\ell;t\omega)
(\mathcal A^{-1}b)_\ell(s)\\
&+\frac{C_j(t\omega)}{\overline{C_j(t\omega)}}
\overline{S_{j\ell}(s\omega_\ell;t\omega)}
\,\overline{(\mathcal A^{-1}b)_\ell(s)}
\bigg]\,ds.
\end{aligned}
\]
It follows that
\[
\mathcal L_\omega f
=\mathcal M_\omega\mathcal Af
+\mathcal E_\omega\mathcal Af.
\]

We now estimate $\mathcal E_\omega b$. By \eqref{eqn.remainder.kernel.bounds}, each term in $\mathcal E_\omega b$ has a kernel
$Q(t,s)$ satisfying
\[
|Q(t,s)|\le Ct^{-1}\sqrt{t-s},
\qquad
|\partial_sQ(t,s)|
\le Ct^{-1}(t-s)^{-1/2}.
\]
By Lemma~\ref{lem.abel.transform.inversion},
$\mathcal A^{-1}b=\pi^{-1}(\mathcal Ab)'$.
Integration by parts gives
\[
\begin{aligned}
\int_0^tQ(t,s)(\mathcal A^{-1}b)(s)\,ds
&=\frac1\pi\int_0^tQ(t,s)(\mathcal Ab)'(s)\,ds\\
&=-\frac1\pi\int_0^t
\partial_sQ(t,s)(\mathcal Ab)(s)\,ds.
\end{aligned}
\]
The endpoint terms vanish because $Q(t,s)\to0$ as
$s\to t$ and $\mathcal Ab$ vanishes to infinite order
at zero. Using the derivative bound and Fubini's theorem,
we obtain
\[
\begin{aligned}
\left|
\int_0^tQ(t,s)(\mathcal A^{-1}b)(s)\,ds
\right|
&\le\frac Ct\int_0^t|b(\tau)|
\left(
\int_\tau^t
\frac{ds}{\sqrt{t-s}\sqrt{s-\tau}}
\right)d\tau\\
&\le\frac Ct\int_0^t|b(\tau)|\,d\tau.
\end{aligned}
\]
Summing the terms we get
\[
|\mathcal E_\omega b(t)|
\le\frac Ct\int_0^t|b(\tau)|\,d\tau.\qedhere
\]
\end{proof}

The decomposition in Lemma~\ref{lem.cut.operator.decomposition}
and the weighted Hardy estimate in Lemma~\ref{lem:weighted-hardy}
show that $\mathcal E_\omega$ has small operator norm
for large $N$, which gives the following.

\begin{corollary}\label{cor.abel.comparison}
There exist $N_0>0$ and constants $c,C>0$ such that
\[
c\|\mathcal A f\|_{N,p}
\le\|\mathcal L_\omega f\|_{N,p}
\le C\|\mathcal A f\|_{N,p}
\]
for every $\omega\in\overline U$, $N\ge N_0$, $p>0$,
and $f\in\mathcal F_{t_0}^k$.
The constants are independent of $\omega$, $N$, and $p$. In particular, $\mathcal L_\omega$ is injective on
$\mathcal F_{t_0}^k$.
\end{corollary}

\begin{proof}
Set $b=\mathcal Af$. By
Lemma~\ref{lem.cut.operator.decomposition} and
Lemma~\ref{lem:weighted-hardy} with $\rho=1$ and $\sigma=0$,
\[
\|\mathcal E_\omega b\|_{N,p}
\le \frac{C_1}{N+2}\|b\|_{N,p},
\]
uniformly in $\omega$ and $p$. Hence
\[
\left(c_0-\frac{C_1}{N+2}\right)\|b\|_{N,p}
\le \|\mathcal L_\omega f\|_{N,p}
\le
\left(C_0+\frac{C_1}{N+2}\right)\|b\|_{N,p}.
\]
Choosing $N_0$ sufficiently large proves the two-sided bounds.
Injectivity follows from the lower bound and the
injectivity of the Abel transform from Lemma~\ref{lem.abel.transform.inversion}.
\end{proof}

\begin{proof}[Proof of Proposition~\ref{prop.weighted.multiplier}]
Increase $N_0$ if necessary so that Corollary~\ref{cor.abel.comparison}
applies. Then $\mathcal L_\omega$ is injective and
\[
\|\mathcal L_\omega(\mu f)\|_{N,p}
+
\|\mathcal L_\omega(i\mu f)\|_{N,p}
\le C\left(
\|\mathcal A(\mu f)\|_{N,p}
+
\|\mathcal A(i\mu f)\|_{N,p}
\right).
\]
Since $\mathcal A$ is complex-linear,
$\mathcal A(i\mu f)=i\mathcal A(\mu f)$.
Lemma~\ref{lem.abel.multiplier} and another application
of Corollary~\ref{cor.abel.comparison} therefore give
\[
\begin{aligned}
\|\mathcal L_\omega(\mu f)\|_{N,p}
+
\|\mathcal L_\omega(i\mu f)\|_{N,p}
&\le C\|\mathcal A(\mu f)\|_{N,p}\\
&\le C\delta\|\mathcal Af\|_{N,p}\\
&\le C\delta\|\mathcal L_\omega f\|_{N,p},
\end{aligned}
\]
where $C$ is independent of $\omega$, $N$, $p$,
$\delta$, $\mu$, and $f$.
\end{proof}

\section{The estimate \texorpdfstring{$I_h\le C\delta_r^2I_F$}{Ih <= C delta-r squared IF}}\label{sec:second-estimate}
\begin{proof}[Proof of Proposition~\ref{prop.weighted.estimates}(ii)]
For each $\omega\in\overline U$, let
$f,\mu f:[0,t_0]\to\mathbb C^k$ be as in
\eqref{eqn.f=j'Fr} and \eqref{eqn.f=j'hr}, respectively. By Lemma~\ref{lem.jump.multiplier} and Proposition~\ref{prop.weighted.multiplier}, for sufficiently large $N$,
\[
\|\mathcal L_\omega(\mu f)\|_{N,p}
+\|\mathcal L_\omega(i\mu f)\|_{N,p}
\le C\delta_r\|\mathcal L_\omega f\|_{N,p},
\]
uniformly for $\omega\in\overline U$. Recall that
\[
W(t\omega)
=t^{-4q}\left[1-(t/t_0)^p\right]^4g(\omega)^4,
\qquad p=2q-2k+2.
\] We set $N=4q-2k+1$. Using
\eqref{eqn.B3.L.omega.f},
\eqref{eqn.B12.L.omega.mu.f} and $\kappa_j(t\omega)\asymp t^{-1}$, we obtain
\[
\begin{aligned}
I_h
&=\int_U\int_0^{t_0}
W(t\omega)\sum_{j=1}^k\kappa_j(t\omega)
\bigl(|B_{1j}(t\omega)|^2+|B_{2j}(t\omega)|^2\bigr)
t^{2k-1}\,dt\,d\omega\\
&\le C\int_U g(\omega)^4
\left(
\|\mathcal L_\omega(\mu f)\|_{N,p}^2
+\|\mathcal L_\omega(i\mu f)\|_{N,p}^2
\right)\,d\omega\\
&\le C\delta_r^2\int_U g(\omega)^4
\|\mathcal L_\omega f\|_{N,p}^2\,d\omega\\
&\le C\delta_r^2\int_U\int_0^{t_0}
W(t\omega)\sum_{j=1}^k\kappa_j(t\omega)
|B_{3j}(t\omega)|^2t^{2k-1}\,dt\,d\omega\\
&=C\delta_r^2I_F.
\end{aligned}
\]
\end{proof}
\section{Factorization through the power map}\label{sec:factorization}

\begin{proof}[Proof of Theorem \ref{thm.local.factorization}]
Proposition~\ref{prop.weighted.estimates} gives
$I_F=I_h=0$ for $r$ sufficiently small. Since $W>0$
in $\mathcal C_U$ and $\kappa_j>0$, we obtain
\[
B_{1j}(v)=B_{2j}(v)=B_{3j}(v)=0
\]
for every $v\in\mathcal C_U$ and $1\le j\le k$.
By \eqref{eqn.B3.L.omega.f},
\eqref{eqn.B12.L.omega.mu.f}, and injectivity of
$\mathcal L_\omega$ from Proposition~\ref{prop.weighted.multiplier}, we obtain $f=\mu f=0$ for each
$\omega\in U$. Hence $j_{F_r,\ell}'=j_{h_r,\ell}'=0$.
By Lemma~\ref{lem.jump.multiplier}(i), both jumps tend to zero as $\xi\to0$, so
\[
j_{F_r,\ell}=j_{h_r,\ell}=0.
\]
We prove the factorization for $F_r$; the argument
for $h_r$ is identical.

By Lemma~\ref{lem.cut.side.limits}(iii)
\[
w_{k,+}(\xi)=e^{2\pi i/m}w_{k,-}(\xi),
\qquad
\xi\in\Gamma_k(v).
\]
Fix $\omega\in U$. The fact that $j_{F_r,k}=0$ gives
\[
F_r(e^{2\pi i/m}w)=F_r(w)
\qquad
\text{for }w=w_{k,-}(s\omega_k),\quad 0<s<t_0.
\]
These points form a segment inside the open set
\[
E=\left\{
w:0<|w|<1,\quad
0<\arg w<\pi-\frac{2\pi}{m}
\right\}.
\]
Since $F_r(e^{2\pi i/m}w)-F_r(w)$ is holomorphic in $E$
and vanishes along this segment, it vanishes throughout $E$.
Hence
\[
F_r(e^{2\pi i/m}w)=F_r(w),
\qquad w\in E.
\]
Thus
\[
\widetilde F_r(\xi):=F_r(w),
\qquad w^m=\xi,\quad w\in D^+,
\]
is well defined and holomorphic on $0<|\xi|<1$.
Since $\widetilde F_r(\xi)\to F_r(0)=0$ as $\xi\to0$,
it extends holomorphically across zero, with
$\widetilde F_r(0)=0$.

Finally, undo the scaling by setting
\[
\widetilde F(\xi)
=r^m\widetilde F_r(\xi/r^m),
\qquad
\widetilde h(\xi)
=r^m\widetilde h_r(\xi/r^m),
\qquad |\xi|<r^m.
\]
Then
\[
F(w)=\widetilde F(w^m),
\qquad
h(w)=\widetilde h(w^m),
\qquad w\in D_r^+,
\]
which proves the theorem with $\varepsilon=r$.
\end{proof}

\appendix

\section{The Abel transform}
\label{appendix.abel.transform}
Throughout this appendix, $\mathcal F_{t_0}^k$ denotes the
function space defined in Definition~\ref{def.Lomega.|f|Np.Ft0k}.
We recall the Abel transform 
$\mathcal A:\mathcal F_{t_0}^k\to\mathcal F_{t_0}^k$ introduced in \eqref{eqn.abel.transform}:
\[
(\mathcal A f)_\ell(t)
=
\int_0^t\frac{f_\ell(s)}{\sqrt{t-s}}\,ds,
\qquad \ell=1,\ldots,k.
\]

\begin{lemma}\label{lem.abel.transform.inversion}
The Abel transform is a linear bijection on $\mathcal F_{t_0}^k$,
and
\[
\mathcal A^2f(t)=\pi\int_0^t f(s)\,ds,
\qquad
\mathcal A^{-1}f=\frac1\pi(\mathcal A f)'.
\]
\end{lemma}

\begin{proof}
We first check that $\mathcal A$ maps $\mathcal F_{t_0}^k$
into itself. Changing variables gives
\[
\mathcal Af(t)=\int_0^t\frac{f(t-u)}{\sqrt u}\,du.
\]
Since $f^{(q)}(0)=0$ for every $q\ge0$, repeated
differentiation yields
\begin{equation}\label{eqn.(Af)'=Af'}
(\mathcal Af)^{(q)}(t)
=
\int_0^t\frac{f^{(q)}(s)}{\sqrt{t-s}}\,ds.
\end{equation}
For every $M,q\ge0$, we have $|f^{(q)}(s)|\le C_{M,q}s^M$,
and hence
\[
|(\mathcal Af)^{(q)}(t)|
\le C_{M,q}\int_0^t\frac{s^M}{\sqrt{t-s}}\,ds
\le 2C_{M,q}t^{M+1/2}.
\]
Thus $\mathcal Af$ is smooth and vanishes to infinite order
at zero.

By Fubini's theorem,
\begin{equation}\label{eqn.A^2f}
\begin{aligned}
\mathcal A^2f(t)
&=
\int_0^t\int_0^s
\frac{f(\tau)}{\sqrt{t-s}\sqrt{s-\tau}}\,d\tau\,ds\\
&=
\int_0^t f(\tau)
\left(\int_\tau^t
\frac{ds}{\sqrt{t-s}\sqrt{s-\tau}}\right)d\tau\\
&=\pi\int_0^t f(\tau)\,d\tau.
\end{aligned}
\end{equation}

Finally, by \eqref{eqn.(Af)'=Af'} and \eqref{eqn.A^2f}
\[
\frac1\pi(\mathcal A(\mathcal Af))'=f,
\qquad
\mathcal A\left(\frac1\pi(\mathcal Af)'\right)
=\frac1\pi(\mathcal A^2f)'=f.
\]
This proves the inverse formula and bijectivity.
\end{proof}
We next establish a weighted Hardy estimate for the norm
introduced in Definition~\ref{def.Lomega.|f|Np.Ft0k}, which we recall:
\[
\|f\|_{N,p}^2
=
\int_0^{t_0}
|f(t)|^2t^{-N-1}
\left[1-(t/t_0)^p\right]^4\,dt.
\]
\begin{lemma}[Weighted Hardy estimate]\label{lem:weighted-hardy}
Let $N,p,t_0>0$, and let $\rho,\sigma\in\mathbb R$ satisfy
$\rho+\sigma\le1$ and $\sigma<1+N/2$.
Suppose $g,h:(0,t_0)\to\mathbb C$ are measurable,
$\|h\|_{N,p}<\infty$, and, for some $C\ge0$,
\[
|g(t)|\le C\,t^{-\rho}
\int_0^t u^{-\sigma}|h(u)|\,du
\qquad\text{for almost every }t\in(0,t_0).
\]
Then, with the same constant $C$,
\[
\|g\|_{N,p}
\le
\frac{2C\,t_0^{1-\rho-\sigma}}{N+2-2\sigma}
\|h\|_{N,p}.
\]
\end{lemma}

\begin{proof}
For $0<a<1$, the substitution $s=at$ gives
\[
\begin{aligned}
\|h(a\,\cdot)\|_{N,p}^2
&=a^N\int_0^{at_0}|h(s)|^2s^{-N-1}
\left[1-(s/(at_0))^p\right]^4\,ds\\
&\le a^N\|h\|_{N,p}^2.
\end{aligned}
\]
Moreover,
\[
t^{-\rho}\int_0^t u^{-\sigma}|h(u)|\,du
=t^{1-\rho-\sigma}\int_0^1a^{-\sigma}|h(at)|\,da.
\]
Since $\rho+\sigma\le1$, Minkowski's integral inequality
therefore yields
\[
\begin{aligned}
\|g\|_{N,p}
&\le C\,t_0^{1-\rho-\sigma}
\int_0^1a^{-\sigma}\|h(a\,\cdot)\|_{N,p}\,da\\
&\le C\,t_0^{1-\rho-\sigma}\|h\|_{N,p}
\int_0^1a^{N/2-\sigma}\,da\\
&=\frac{2C\,t_0^{1-\rho-\sigma}}{N+2-2\sigma}
\|h\|_{N,p}.
\end{aligned}
\]
The last integral is finite because $\sigma<1+N/2$.
\end{proof}
Finally, we establish a general multiplier estimate for the
Abel transform, which applies to the operator in~\eqref{eqn.f=j'hr}.
For $\mu,f:(0,t_0)\to\mathbb C^k$, let $\mu f$ denote their
componentwise product:
\[
(\mu f)_\ell(s)=\mu_\ell(s)f_\ell(s),
\qquad \ell=1,\ldots,k.
\]

\begin{lemma}\label{lem.abel.multiplier}

Suppose $\mu\in C^1((0,t_0];\mathbb C^k)$ satisfies
\[
|\mu_\ell(s)|+s|\mu_\ell'(s)|\le\delta,
\qquad 0<s\le t_0,\quad \ell=1,\ldots,k.
\]
Then there exists an absolute constant $C>0$ such that for any $N,p>0$
\[
\|\mathcal A(\mu f)\|_{N,p}
\le C\delta\|\mathcal Af\|_{N,p},
\qquad f\in\mathcal F_{t_0}^k.
\]
\end{lemma}

\begin{proof}
It suffices to prove the estimate for $k=1$.
Set $b=\mathcal Af$. By Lemma~\ref{lem.abel.transform.inversion},
$f=\frac 1\pi(\mathcal Ab)'$. Integration by parts therefore gives
\[
\begin{aligned}
\mathcal A(\mu f)(t)-\mu(t)\mathcal Af(t)
&=\int_0^t
\frac{\mu(s)-\mu(t)}{\sqrt{t-s}}f(s)\,ds\\
&=\frac1\pi\int_0^t
\frac{\mu(s)-\mu(t)}{\sqrt{t-s}}
(\mathcal Ab)'(s)\,ds\\
&=-\frac1\pi\int_0^t
\partial_s\left(
\frac{\mu(s)-\mu(t)}{\sqrt{t-s}}
\right)(\mathcal Ab)(s)\,ds,
\end{aligned}
\]
where the boundary terms vanish because $\mathcal Ab$ vanishes
to infinite order at zero and
$\mu(s)-\mu(t)=O(t-s)$ as $s\uparrow t$ for fixed $t>0$.

The assumption on $\mu$ gives
\[
|\mu(s)-\mu(t)|
\le\delta\log(t/s)
\le\delta\frac{t-s}{s},
\qquad 0<s<t,
\]
and hence
\[
\left|
\partial_s\left(
\frac{\mu(s)-\mu(t)}{\sqrt{t-s}}
\right)
\right|
\le
\frac{|\mu'(s)|}{\sqrt{t-s}}
+\frac{|\mu(s)-\mu(t)|}{2(t-s)^{3/2}}\le\frac{C\delta}{s\sqrt{t-s}}.
\]
Substituting the integral formula for $\mathcal Ab$ and
applying Fubini's theorem, we obtain
\[
\begin{aligned}
|\mathcal A(\mu f)(t)-\mu(t)\mathcal Af(t)|
&\le C\delta\int_0^t
\frac1{s\sqrt{t-s}}
\int_0^s\frac{|b(u)|}{\sqrt{s-u}}\,du\,ds\\
&=C\delta\int_0^t|b(u)|
\left(\int_u^t
\frac{ds}{s\sqrt{t-s}\sqrt{s-u}}\right)du\\
&\le C\delta\int_0^t\frac{|b(u)|}{\sqrt{tu}}\,du.
\end{aligned}
\]
Applying Lemma~\ref{lem:weighted-hardy} with
$\rho=\sigma=\tfrac12$ and using $|\mu b|\le\delta|b|$,
we obtain
\[
\|\mathcal A(\mu f)\|_{N,p}
\le
\delta\left(1+\frac{C}{N+1}\right)\|b\|_{N,p}
\le C\delta\|\mathcal Af\|_{N,p}.
\]
\end{proof}

\printbibliography

@article{Alt1972,
  author  = {Alt, Hans Wilhelm},
  title   = {Verzweigungspunkte von {H}-{Fl{\"a}chen}. {I}},
  journal = {Mathematische Zeitschrift},
  volume  = {127},
  pages   = {333--362},
  year    = {1972},
  doi     = {10.1007/BF01111392}
}

@article{Alt1973,
  author  = {Alt, Hans Wilhelm},
  title   = {Verzweigungspunkte von {H}-{Fl{\"a}chen}. {II}},
  journal = {Mathematische Annalen},
  volume  = {201},
  pages   = {33--55},
  year    = {1973},
  doi     = {10.1007/BF01432935}
}

@article{perez_stable_straight_line,
  author = {P{\'e}rez, Joaqu{\'i}n},
  title = {Stable embedded minimal surfaces bounded by a straight line},
  journal = {Calculus of Variations and Partial Differential Equations},
  volume = {29},
  pages = {267--279},
  year = {2007},
  doi = {10.1007/s00526-006-0069-2},
  url = {https://www.ugr.es/~jperez/papers/halfEnneper.pdf}
}

@incollection{gulliver_s_example,
  author    = {Gulliver, II, Robert D.},
  title     = {A Minimal Surface with an Atypical Boundary Branch Point},
  booktitle = {Differential Geometry: A Symposium in Honor of Manfredo P. do Carmo},
  editor    = {Lawson, Jr., H. Blaine and Tenenblat, Keti},
  publisher = {Longman},
  address   = {Harlow},
  pages     = {211--228},
  year      = {1991}
}

@article{douglas_1931_plateau,
  author = {Douglas, Jesse},
  title = {Solution of the problem of Plateau},
  journal = {Transactions of the American Mathematical Society},
  volume = {33}, number = {1}, pages = {263--321}, year = {1931},
  doi = {10.1090/S0002-9947-1931-1501590-9}
}

@article{gulliver_1973_regularity,
  author = {Gulliver, II, Robert D.},
  title = {Regularity of minimizing surfaces of prescribed mean curvature},
  journal = {Annals of Mathematics},
  volume = {97}, number = {2}, pages = {275--305}, year = {1973},
  doi = {10.2307/1970848}
}

@article{kinderlehrer_1969_boundary_regularity,
  author = {Kinderlehrer, David},
  title = {The boundary regularity of minimal surfaces},
  journal = {Annali della Scuola Normale Superiore di Pisa, Classe di Scienze},
  series = {3},
  volume = {23},
  number = {4},
  year = {1969},
  pages = {711--744},
  url = {https://www.numdam.org/item/ASNSP_1969_3_23_4_711_0.pdf}
}

@article{gulliver_osserman_royden_1973,
  author = {Gulliver, II, Robert D. and Osserman, Robert and Royden, H. L.},
  title = {A Theory of Branched Immersions of Surfaces},
  journal = {American Journal of Mathematics},
  volume = {95},
  number = {4},
  pages = {750--812},
  year = {1973},
  doi = {10.2307/2373697}
}

@article{rado_1930_plateau,
  author = {Rad{\'o}, Tibor},
  title = {On {Plateau}'s Problem},
  journal = {Annals of Mathematics},
  volume = {31},
  number = {3},
  pages = {457--469},
  year = {1930},
  doi = {10.2307/1968237}
}

@article{osserman_1970_regularity,
  author = {Osserman, Robert},
  title = {A proof of the regularity everywhere of the classical solution to {Plateau}'s problem},
  journal = {Annals of Mathematics},
  volume = {91},
  number = {3},
  pages = {550--569},
  year = {1970},
  doi = {10.2307/1970637}
}

@incollection{white_1996_half_enneper,
  author = {White, Brian},
  title = {Half of {Enneper}'s surface minimizes area},
  booktitle = {Geometric Analysis and the Calculus of Variations for Stefan Hildebrandt},
  editor = {Jost, J{\"u}rgen},
  publisher = {International Press},
  pages = {361--368},
  year = {1996}
}

@article{Gulliver1977,
  author  = {Gulliver, II, Robert D.},
  title   = {Branched immersions of surfaces and reduction of
             topological type. {II}},
  journal = {Mathematische Annalen},
  volume  = {230},
  number  = {1},
  pages   = {25--48},
  year    = {1977},
  doi     = {10.1007/BF01420574}
}

@article{BohmeTromba1981,
  author  = {B{\"o}hme, Reinhold and Tromba, Anthony J.},
  title   = {The index theorem for classical minimal surfaces},
  journal = {Annals of Mathematics},
  volume  = {113},
  number  = {3},
  pages   = {447--499},
  year    = {1981},
  doi     = {10.2307/2006993}
}

@article{MeeksYau1982Topology,
  author  = {Meeks, III, William H. and Yau, Shing-Tung},
  title   = {The classical {Plateau} problem and the topology of
             three-dimensional manifolds. The embedding of the
             solution given by {Douglas--Morrey} and an analytic
             proof of {Dehn}'s lemma},
  journal = {Topology},
  volume  = {21},
  number  = {4},
  pages   = {409--442},
  year    = {1982},
  doi     = {10.1016/0040-9383(82)90021-0}
}

@article{MeeksYau1982Uniqueness,
  author  = {Meeks, III, William H. and Yau, Shing-Tung},
  title   = {The existence of embedded minimal surfaces and
             the problem of uniqueness},
  journal = {Mathematische Zeitschrift},
  volume  = {179},
  number  = {2},
  pages   = {151--168},
  year    = {1982},
  doi     = {10.1007/BF01214308}
}

@article{MicallefWhite1995,
  author  = {Micallef, Mario J. and White, Brian},
  title   = {The structure of branch points in minimal surfaces
             and in pseudoholomorphic curves},
  journal = {Annals of Mathematics},
  volume  = {141},
  number  = {1},
  pages   = {35--85},
  year    = {1995},
  doi     = {10.2307/2118627}
}

@incollection{Sauvigny1996,
  author    = {Sauvigny, Friedrich},
  title     = {Uniqueness of {Plateau}'s problem for certain contours
               with a one-to-one, nonconvex projection onto a plane},
  booktitle = {Geometric Analysis and the Calculus of Variations},
  editor    = {Jost, J{\"u}rgen},
  publisher = {International Press},
  address   = {Cambridge, MA},
  pages     = {297--314},
  year      = {1996}
}

@article{Wienholtz1998,
  author  = {Wienholtz, Daniel},
  title   = {A method to exclude branch points of minimal surfaces},
  journal = {Calculus of Variations and Partial Differential Equations},
  volume  = {7},
  number  = {3},
  pages   = {219--247},
  year    = {1998},
  doi     = {10.1007/s005260050107}
}

@article{EkholmWhiteWienholtz2002,
  author  = {Ekholm, Tobias and White, Brian and Wienholtz, Daniel},
  title   = {Embeddedness of minimal surfaces with total boundary
             curvature at most {$4\pi$}},
  journal = {Annals of Mathematics},
  volume  = {155},
  number  = {1},
  pages   = {209--234},
  year    = {2002},
  doi     = {10.2307/3062155}
}

@article{BergnerJakob2011,
  author  = {Bergner, Matthias and Jakob, Ruben},
  title   = {Exclusion of boundary branch points for minimal surfaces},
  journal = {Analysis},
  volume  = {31},
  number  = {2},
  pages   = {181--190},
  year    = {2011},
  doi     = {10.1524/anly.2011.1052}
}

@article{Tromba2011,
  author  = {Tromba, Anthony J.},
  title   = {On the nonexistence of boundary branch points for minimal
             surfaces spanning smooth contours {II}},
  journal = {Journal of Fixed Point Theory and Applications},
  volume  = {10},
  number  = {2},
  pages   = {253--277},
  year    = {2011},
  doi     = {10.1007/s11784-011-0067-7}
}

@article{GulliverLesley1973,
  author  = {Gulliver, II, Robert D. and Lesley, Frank David},
  title   = {On boundary branch points of minimizing surfaces},
  journal = {Archive for Rational Mechanics and Analysis},
  volume  = {52},
  number  = {1},
  pages   = {20--25},
  year    = {1973},
  doi     = {10.1007/BF00249089}
}

@article{white1997,
  author  = {White, Brian},
  title   = {Classical area minimizing surfaces with real-analytic
             boundaries},
  journal = {Acta Mathematica},
  volume  = {179},
  pages   = {295--305},
  year    = {1997},
  doi     = {10.1007/BF02392746}
}

@article{HildebrandtTromba2009,
  author  = {Hildebrandt, Stefan and Tromba, Anthony J.},
  title   = {On the branch point index of minimal surfaces},
  journal = {Archiv der Mathematik},
  volume  = {92},
  number  = {5},
  pages   = {493--500},
  year    = {2009},
  doi     = {10.1007/s00013-009-3146-x}
}

@misc{Chodosh2025MinimalSurfaces,
  author       = {Chodosh, Otis},
  title        = {Introduction to Minimal Surfaces},
  year         = {2025},
  howpublished = {Lecture notes for Math 286,
                  Stanford University, Winter 2025},
  note         = {Version dated September 15, 2025},
  url          = {https://web.stanford.edu/~ochodosh/Math286-min-surf.pdf}
}

@article{nitsche_1969_boundary,
  author  = {Nitsche, Johannes C. C.},
  title   = {The boundary behavior of minimal surfaces.
             {Kellogg}'s theorem and branch points on the boundary},
  journal = {Inventiones Mathematicae},
  volume  = {8},
  pages   = {313--333},
  year    = {1969},
  doi     = {10.1007/BF01404636}
}

@article{hildebrandt_1966_boundary,
  author  = {Hildebrandt, Stefan},
  title   = {{\"U}ber das {Randverhalten} von {Minimalfl{\"a}chen}},
  journal = {Mathematische Annalen},
  volume  = {165},
  pages   = {1--18},
  year    = {1966},
  doi     = {10.1007/BF01351660}
}

@article{hildebrandt_1969_boundary,
  author  = {Hildebrandt, Stefan},
  title   = {Boundary behavior of minimal surfaces},
  journal = {Archive for Rational Mechanics and Analysis},
  volume  = {35},
  pages   = {47--82},
  year    = {1969},
  doi     = {10.1007/BF00248494}
}

@article{heinz_tomi_1969_boundary,
  author  = {Heinz, Erhard and Tomi, Friedrich},
  title   = {Zu einem {Satz} von {Hildebrandt} {\"u}ber das
             {Randverhalten} von {Minimalfl{\"a}chen}},
  journal = {Mathematische Zeitschrift},
  volume  = {111},
  pages   = {372--386},
  year    = {1969},
  url     = {https://eudml.org/doc/171212}
}

@article{warschawski_1970_boundary,
  author  = {Warschawski, Stefan E.},
  title   = {Boundary derivatives of minimal surfaces},
  journal = {Archive for Rational Mechanics and Analysis},
  volume  = {38},
  pages   = {241--256},
  year    = {1970},
  doi     = {10.1007/BF00281522}
}

@article{lesley_1971_boundary,
  author  = {Lesley, Frank David},
  title   = {Differentiability of minimal surfaces at the boundary},
  journal = {Pacific Journal of Mathematics},
  volume  = {37},
  number  = {1},
  pages   = {123--139},
  year    = {1971},
  doi     = {10.2140/pjm.1971.37.123}
}

@book{DierkesHildebrandtTromba2010,
  author    = {Dierkes, Ulrich and Hildebrandt, Stefan and Tromba, Anthony J.},
  title     = {Regularity of Minimal Surfaces},
  edition   = {2},
  series    = {Grundlehren der mathematischen Wissenschaften},
  volume    = {340},
  publisher = {Springer},
  address   = {Berlin, Heidelberg},
  year      = {2010},
  isbn      = {978-3-642-11699-5},
  doi       = {10.1007/978-3-642-11700-8}
}

@book{GilbargTrudinger2001,
  author    = {Gilbarg, David and Trudinger, Neil S.},
  title     = {Elliptic Partial Differential Equations of Second Order},
  series    = {Classics in Mathematics},
  publisher = {Springer},
  address   = {Berlin, Heidelberg},
  year      = {2001},
  note      = {Reprint of the 1998 edition},
  doi       = {10.1007/978-3-642-61798-0}
}

@book{osserman_1986_survey,
  author    = {Osserman, Robert},
  title     = {A Survey of Minimal Surfaces},
  edition   = {2},
  publisher = {Dover Publications},
  address   = {New York},
  year      = {1986},
  isbn      = {978-0-486-64998-6}
}

@misc{gao_2026_boundary_branch_points,
  author        = {Gao, Rui},
  title         = {Boundary branch points of {Douglas--Rad{\'o}}
                   disks in {$\mathbb{R}^3$}},
  year          = {2026},
  eprint        = {2611.41708},
  archivePrefix = {arXiv},
  primaryClass  = {math.DG},
  doi           = {10.48550/arXiv.2611.41708},
  url           = {https://arxiv.org/abs/2611.41708}
}

@unpublished{liu2026seekmath,
  title  = {{SEEK-MATH}: Engineering Long-Term Mathematical Research with Humans and {AI}},
  author = {Liu, Mingshuo and Peng, Xiangwei and Wang, Tianhao and Wang, Xiaokang and Zhuang, Xu and Lei, Lihua and Tian, Lu},
  note   = {Manuscript in preparation},
  year   = {2026}
}
\end{document}